\documentclass[12pt,oneside,letterpaper]{amsart}

\RequirePackage{amsmath,amssymb,amsthm}
\RequirePackage{mathrsfs}
\RequirePackage{xcolor}

\providecommand{\CD}{}

\newcommand{\QQ}{\mathbb{Q}}
\newcommand{\RR}{\mathbb{R}}

\newcommand{\supp}{\mathrm{supp}}

\newcommand{\barint}{\mbox{$ave \int$}}
\def\barint_#1{\mathchoice
	{\mathop{\vrule width 6pt
			height 3 pt depth -2.5pt
			\kern -8.8pt
			\intop}\nolimits_{#1}}%
	{\mathop{\vrule width 5pt height
			3 pt depth -2.6pt
			\kern -6.5pt
			\intop}\nolimits_{#1}}%
	{\mathop{\vrule width 5pt height
			3 pt depth -2.6pt
			\kern -6pt
			\intop}\nolimits_{#1}}%
	{\mathop{\vrule width 5pt height
			3 pt depth -2.6pt
			\kern -6pt \intop}\nolimits_{#1}}}

\newcommand{\BC}{{\mathbb {C}}}

\newcommand{\BP}{{\mathbb {P}}}

\newcommand{\BZ}{{\mathbb {Z}}}

\newcommand{\CA}{{\mathcal {A}}}

\renewcommand{\CD}{{\mathcal{D}}}
\newcommand{\CE}{{\mathcal {E}}}

\newcommand{\CH}{{\mathcal {H}}}
\newcommand{\CI}{{\mathcal {I}}}

\newcommand{\CL}{{\mathcal {L}}}

\newcommand{\CN}{{\mathcal {N}}}
\newcommand{\CO}{{\mathcal {O}}}
\newcommand{\CP}{{\mathcal {P}}}
\newcommand{\CQ}{{\mathcal {Q}}}

\newcommand{\CX}{{\mathcal {X}}}
\newcommand{\CY}{{\mathcal {Y}}}
\newcommand{\CZ}{{\mathcal {Z}}}

\newcommand{\Ch}{{\mathrm{Ch}}}

\renewcommand{\div}{{\mathrm{div}}}

\newcommand{\End}{{\mathrm{End}}}

\renewcommand{\Im}{{\mathrm{Im}}}

\newcommand{\ord}{{\mathrm{ord}}}
\newcommand{\ol}{\overline}

\newcommand{\rank}{{\mathrm{rank}}}

\newcommand{\Pic}{\mathrm{Pic}}

	\newcommand{\Spec}{{\mathrm{Spec \,}}}

	\newcommand{\wt}{\widetilde}

	\newcommand{\norm}[1]{\|{#1}\|}

	\newcommand{\incl}{\hookrightarrow}

	\newcommand{\id}{{\mathrm{id}}}

\usepackage[margin=1in]{geometry}
\usepackage[new]{old-arrows}
\usepackage{needspace}
\usepackage{xurl}
\usepackage[hidelinks]{hyperref}
\hypersetup{pdftitle={Adelic intersection theory},pdfauthor={Jiahui Gao},bookmarksdepth=2}

\makeatletter
\renewcommand{\l@subsection}{\@tocline{2}{0pt}{3pc}{5pc}{}}
\makeatother
\numberwithin{equation}{subsection}

\newtheorem{thm}{Theorem}[subsection]
\newtheorem{lem}[thm]{Lemma}
\newtheorem{lemma}[thm]{Lemma}
\newtheorem{proposition}[thm]{Proposition}
\newtheorem{corollary}[thm]{Corollary}
\theoremstyle{definition}
\newtheorem{definition}[thm]{Definition}
\newtheorem{example}[thm]{Example}
\newtheorem{remark}[thm]{Remark}

\def\inlineformula$$#1$${\ensuremath{#1}}

\title{Adelic intersection theory}
\author{Jiahui Gao}
\date{}

\begin{document}
\begin{abstract}
In this paper, we develop an intersection theory of adelic cycles.
We first define adelic cycles by completing the space of vertical cycles with respect to a norm induced by intersection with horizontal cycles.
We then define nef adelic cycles using the Chern classes of globally generated vector bundles and integrable adelic cycles as differences of two nef adelic cycles.
Finally, we define an intersection pairing between integrable adelic cycles and arbitrary adelic cycles.
Modulo rational equivalence, integrable adelic cycles form a ring under this pairing, and all adelic cycles form a module over this ring.
\end{abstract}
\maketitle
\vspace{-0.7\baselineskip}
\begingroup
\footnotesize
\setlength{\baselineskip}{11.25pt}
\tableofcontents
\endgroup
\vspace{-1.75\baselineskip}

\section*{Introduction}
For regular arithmetic varieties over the ring of integers of a number field, Gillet and Soul\'e developed an intersection theory on arithmetic Chow groups~\cite{GilletSoule1990ArithmeticIntersection}.
Shou-Wu Zhang extended the resulting intersection numbers to integrable adelic line bundles~\cite{ZhangSmallPoints}.
In this paper, our aim is to extend this theory to adelic cycles of arbitrary codimension.

\begingroup
\makeatletter
\let\@tocwrite\@gobbletwo
\makeatother
\subsection*{Adelic cycles}
Let \inlineformula$$X$$ be a smooth projective variety of dimension \inlineformula$$n$$ with an ample line bundle \inlineformula$$H$$.
At each place, two lifts of the same algebraic cycle on \inlineformula$$X$$ differ by a vertical cycle.
At a finite place we intersect a vertical model cycle with the closure of a nonzero effective cycle \inlineformula$$W$$ on \inlineformula$$X$$.
At infinity we integrate a smooth form over \inlineformula$$W$$ instead.
We divide the absolute value of the result by \inlineformula$$\deg_H(W)$$.
The supremum over all \inlineformula$$W$$ of complementary dimension defines a seminorm (see \eqref{eq:vertical supremum norm} and \eqref{eq:arch cycle integration norm}).
We factor out its kernel and complete.
Adding elements of this completion to a fixed lift gives all adelic lifts.

For example, two Green functions for a divisor on a smooth complex projective variety differ by a smooth function \inlineformula$$f$$.
Taking points for \inlineformula$$W$$ gives the sup norm of \inlineformula$$f$$.
After completion the difference can be any continuous function.

Over a number field we require compatibility with signed conjugation at infinity.
Outside a finite set \inlineformula$$S$$ containing the infinite places, the lifts must come from one cycle on a model (Definition~\ref{def:global vertical cycles}).

\subsection*{Nef and integrable cycles}
To motivate our theory, we consider the intersection of two smooth vertical divisors $(0,f)$ and $(0,g)$ on a smooth projective complex curve $X$.
Their intersection number \inlineformula$$\int_X g\,dd^cf$$ may stay constant and nonzero even if $f$ and $g$ tend uniformly to zero (Section~\ref{subsec:arch real places}).
If the total variation of \inlineformula$$dd^cf$$ is bounded, the intersection number tends to zero with \inlineformula$$\|g\|_\infty$$.

In higher codimension we use Chern classes of globally generated vector bundles to impose a condition on the first factor.
On a model, we call a cycle positive if its class in the Chow group is a nonnegative rational linear combination of products of these classes.
On a complex variety, the same definition applies to the curvature form, with the Chern classes represented by the Chern forms for quotient metrics.
In either case the closure of the images of positive cycles for the adelic norm is the nef cone (Definitions~\ref{def:arch full positivity} and~\ref{def:total positive integrable cycles}).
Differences of nef cycles are called integrable.
Over a number field we impose these conditions at each place (Definitions~\ref{def:global integrable cycles} and~\ref{def:global positive cycles}).

\subsection*{Intersection theory}
Let \inlineformula$$Z\in Z^p(X)$$ and \inlineformula$$W\in Z^q(X)$$ be two algebraic cycles on a smooth projective variety, where \inlineformula$$p,q\ge1$$ and \inlineformula$$p+q\le n+1$$.
Suppose that they intersect properly.
Fix an integrable adelic cycle \inlineformula$$\widehat Z$$ over \inlineformula$$Z$$.
For any adelic cycle \inlineformula$$\widehat W$$ over \inlineformula$$W$$, we define their intersection as an adelic cycle over \inlineformula$$Z\cdot W$$.
We prove further that if \inlineformula$$\widehat W$$ is integrable, so is the intersection.
Thus we have
$$\widehat Z^p(X)_{\mathrm{int}}\underset{\mathrm{proper}}{\times}\widehat Z^q(X)_{\mathrm{ad}}\longrightarrow\widehat Z^{p+q}(X)_{\mathrm{ad}},\qquad \widehat Z^p(X)_{\mathrm{int}}\underset{\mathrm{proper}}{\times}\widehat Z^q(X)_{\mathrm{int}}\longrightarrow\widehat Z^{p+q}(X)_{\mathrm{int}}.$$
The intersection product is commutative and \inlineformula$$\QQ$$-bilinear whenever defined.
Suppose three cycles intersect properly in pairs and all together, with total codimension at most \inlineformula$$n+1$$.
We prove associativity as soon as two of the adelic lifts are integrable.

For \inlineformula$$X$$ connected over \inlineformula$$\BC$$, the construction amounts to extending the Green product of Gillet and Soul\'e (Theorem~\ref{prop:arch positivity proper product}).
In this case we also prove that the product of two nef cycles is nef.
At a finite place we use intersection with supports, since the closures of two properly intersecting cycles may have excess intersection in the special fibre.
In Theorem~\ref{prop:integrable intersection with fixed generic cycles} we take \inlineformula$$X$$ integral over the fraction field of an excellent discrete valuation ring.
We assume that each model has a regular projective refinement and fix a polarized strictly semistable regular model as in Section~\ref{sec:setting}.

Let \inlineformula$$X$$ be geometrically integral over a number field \inlineformula$$K$$ as in Section~\ref{sec:global vertical cycles}.
The two adelic cycles may be given by different models.
By Lemma~\ref{lem:global product common model} we may enlarge \inlineformula$$S$$ so that the closures of \inlineformula$$Z,W$$ are defined on a common model and meet properly there.
Their intersection gives the required local products outside \inlineformula$$S$$.
Hence the formula in Theorem~\ref{prop:global proper intersection}
$$(\widehat Z\cdot\widehat W)_v=\widehat Z_v\cdot\widehat W_v\qquad\text{at every place }v$$
defines an adelic cycle.
Of particular interest is the case \inlineformula$$p+q=n+1$$.
Then \inlineformula$$Z$$ and \inlineformula$$W$$ are disjoint on the generic fibre, so that the intersection of their adelic lifts is vertical.
Its arithmetic degree is the intersection number of Corollary~\ref{cor:global complementary intersection}.

For fixed \inlineformula$$Z,W$$, only the vertical components of the lifts vary.
Locally we prove joint continuity for the norms
$$(\|\cdot\|_{\mathrm{int}},\|\cdot\|_{\lambda})\longrightarrow\|\cdot\|_{\lambda},\qquad \lambda=\mathrm{ad},\mathrm{int},\ \text{respectively}.$$
Over \inlineformula$$K$$, we take the weighted norms of Section~\ref{subsec:global Chow groups} on differences of lifts.
The first pairing is jointly continuous, as is its degree when \inlineformula$$p+q=n+1$$.
In both assertions \inlineformula$$S$$ may vary (Lemma~\ref{lem:global uniform curvature and continuity}).
For the second pairing we prove joint continuity with both cycles fixed outside \inlineformula$$S$$, using the decomposition norms at \inlineformula$$v\in S$$.

\subsection*{Adelic Chow groups and tautological Chern classes}
Chow's moving lemma allows us to replace \inlineformula$$W$$ by a rationally equivalent cycle meeting \inlineformula$$Z$$ properly.
If \inlineformula$$\widehat Z$$ is integrable, we prove that the product modulo rational equivalence depends only on the two Chow classes.
In particular, \inlineformula$$\widehat\Ch^*(X)_{\mathrm{int}}$$ is a commutative graded \inlineformula$$\QQ$$-algebra over which \inlineformula$$\widehat\Ch^*(X)_{\mathrm{ad}}$$ is a graded module.
We may extend scalars to \inlineformula$$\RR$$.

Finally, let \inlineformula$$\overline E$$ be an integrable adelic vector bundle on \inlineformula$$X$$ over a number field.
To a Segre monomial we associate a product of tautological divisors on a fibre power of \inlineformula$$\BP_X(E)$$.
On each model we push this product forward to the base, and on \inlineformula$$X$$ we take the limit in the adelic norm.
The \inlineformula$$i$$-th tautological Chern class \inlineformula$$\widehat c_i(\overline E)\in\widehat\Ch^i(X)_{\mathrm{ad}}$$ is defined by an alternating sum of these limits (Definition~\ref{def:adelic vector Chern classes}).
In Theorem~\ref{thm:adelic vector Chern classes} we prove that neither the approximations nor the choice of the exceptional set affects this class.

\subsection*{Notation and conventions}
For \inlineformula$$\widehat Z$$ an adelic cycle, we write \inlineformula$$Z=j_{\mathrm{ad}}^*\widehat Z$$ for its algebraic cycle with rational coefficients and \inlineformula$$[\widehat Z]$$ for its Chow class.
The subscripts \inlineformula$$\mathrm{nef}$$ and \inlineformula$$\mathrm{int}$$ refer to nef and integrable cycles, respectively.

We write \inlineformula$$\|Z\|$$ for the mass with respect to \inlineformula$$H$$ and \inlineformula$$\|\cdot\|_*$$ for the dual norm.
We denote the adelic and decomposition norms by \inlineformula$$\|\cdot\|_{\mathrm{ad}}$$ and \inlineformula$$\|\cdot\|_{\mathrm{int}}$$, respectively, and use the same notation for their quotient seminorms.

The subscript \inlineformula$$s$$ denotes the vertical part.
Locally we have
$$\widehat Z_s^p(X)\xrightarrow{\ \Phi_p\ }\widehat Z_s^p(X)_{\mathrm{ad}}\xrightarrow[\sim]{\ i_{*,\mathrm{ad}}\ }\ker j_{\mathrm{ad}}^*,$$
where \inlineformula$$\Phi_p$$ is the completion map with kernel \inlineformula$$K_s^p(X)$$.
Over a number field \inlineformula$$\ker j_{\mathrm{ad}}^*$$ consists of finitely supported families of local vertical classes.
Its completion for the weighted norm \eqref{eq:global weighted vertical norm} is denoted by \inlineformula$$\widehat Z_s^p(X)_{\mathrm{ad}}$$.

Locally, replacing \inlineformula$$\widehat W$$ by \inlineformula$$\widehat W+i_{*,\mathrm{ad}}u$$ changes its product with an integrable \inlineformula$$\widehat Z$$ by \inlineformula$$i_{*,\mathrm{ad}}\bigl(\omega(\widehat Z)u\bigr)$$.
Here the curvature of \inlineformula$$\widehat Z$$ is the bounded real linear operator
$$\omega(\widehat Z)=\omega([\widehat Z])\colon\widehat Z_s^q(X)_{\mathrm{ad}}\longrightarrow\widehat Z_s^{p+q}(X)_{\mathrm{ad}}.$$
We use \inlineformula$$\|\cdot\|_{\mathrm{op}}$$ for the operator norm with respect to the adelic norms.

At infinity \inlineformula$$\omega(\widehat Z)u=\widehat Z*u$$ (Definition~\ref{def:arch curvature by star product}).
For a smooth pair \inlineformula$$\widehat Z=(Z,g)$$ the operator extends wedge multiplication by \inlineformula$$\delta_Z+dd^cg$$.
We also write \inlineformula$$\omega(\widehat Z)$$ for the curvature current of any adelic cycle (Proposition~\ref{prop:arch quotient norm completion}).
On a regular model \inlineformula$$\CX$$ with special fibre inclusion \inlineformula$$i$$, a cycle \inlineformula$$b$$ gives \inlineformula$$\omega(q_\CX(b))=T_{[b]}$$, acting on \inlineformula$$\Ch_*(\CX_s)$$ by intersection with \inlineformula$$i^*[b]$$ (Definition~\ref{def:intersection with an integrable class}).
Globally \inlineformula$$(\omega(\widehat Z)u)_v=\omega(\widehat Z_v)u_v$$ at each place \inlineformula$$v$$ (Proposition~\ref{thm:global integrable vertical pairing}).

We set cycle products equal to zero if \inlineformula$$p=0$$, \inlineformula$$q=0$$ or \inlineformula$$p+q>n+1$$.
The Chow groups vanish above degree \inlineformula$$n+1$$.
In degree zero they equal \inlineformula$$\QQ$$ and act by scalars.
We put \inlineformula$$M_\RR=M\otimes_\QQ\RR$$ for a rational Chow group \inlineformula$$M$$.
The vertical completions are real vector spaces, zero outside degrees \inlineformula$$1,\ldots,n+1$$.
\par\endgroup

\medskip
{\noindent\textbf{Declaration of AI use.}
During the preparation of this manuscript, the author used OpenAI Codex to assist with literature searches and mathematical discussion.
The author takes full responsibility for the final text and its mathematical content.\par}

\section{Archimedean theory}\label{sec:archimedean theory}

Throughout this section \inlineformula$$X$$ is a connected smooth projective variety of dimension \inlineformula$$n\ge1$$ over \inlineformula$$\BC$$.
We denote by \inlineformula$$Z^p(X)$$ the free \inlineformula$$\QQ$$-vector space on the integral subvarieties of codimension \inlineformula$$p$$ and by \inlineformula$$\Ch^p(X)_\QQ$$ its quotient modulo rational equivalence.

Fix \inlineformula$$Z\in Z^p(X)$$ and choose a Green current for it.
Modulo \inlineformula$$\Im\partial+\Im\bar\partial$$, any other Green current for the same cycle differs from the given one by a smooth form.
We define adelic lifts of the cycle by completing these classes of forms with respect to integration over cycles.
In Theorem~\ref{prop:arch positivity proper product} we define the product of two such lifts when their cycles meet properly and one lift is integrable.

\subsection{Green currents and adelic cycles}\label{subsec:arch GS comparison}\label{subsec:arch cycle completion}

Let \inlineformula$$A^{r,s}(X)$$ and \inlineformula$$D^{r,s}(X)$$ denote the spaces of smooth forms and currents of bidegree \inlineformula$$(r,s)$$ on \inlineformula$$X$$, respectively.
Both vanish if either index is negative.
Following Gillet and Soul\'e~\cite{GilletSoule1990ArithmeticIntersection}, we put
$$\widetilde A^{r,s}(X):=\frac{A^{r,s}(X)}{\partial A^{r-1,s}(X)+\bar\partial A^{r,s-1}(X)},$$
$$\widetilde D^{r,s}(X):=\frac{D^{r,s}(X)}{\partial D^{r-1,s}(X)+\bar\partial D^{r,s-1}(X)}.$$
We write square brackets for classes in either quotient.
When \inlineformula$$r=s$$, each invariant class has a real representative obtained by averaging any representative with its complex conjugate.
We put
$$\widehat Z_s^p(X):=\widetilde A^{p-1,p-1}(X)_\RR,\qquad1\le p\le n+1.$$
Here we use the real structure of Gillet and Soul\'e for the complex arithmetic ring.

We use the Gillet--Soul\'e normalization
$$d^c=\frac{i}{4\pi}(\bar\partial-\partial),\qquad dd^c=\frac{i}{2\pi}\partial\bar\partial.$$
For \inlineformula$$Z\in Z^p(X)$$, let \inlineformula$$\delta_Z\in D^{p,p}(X)_\RR$$ be the current of integration over \inlineformula$$Z$$~\cite{Soule1992Lectures}.
We say that \inlineformula$$g\in\widetilde D^{p-1,p-1}(X)_\RR$$ is a Green current class for \inlineformula$$Z$$ if it satisfies the Green equation
$$\omega(Z,g):=\delta_Z+dd^cg\in A^{p,p}(X)_\RR.$$
It is well known that the cohomology class of \inlineformula$$Z$$ is represented by the closed form \inlineformula$$\omega(Z,g)$$.
The group of arithmetic cycle pairs is defined by
$$\widehat Z^p(X):=\{(Z,g)\mid Z\in Z^p(X),\ g\text{ satisfies the Green equation}\}.$$
Here we retain the cycles before passing to rational equivalence.
We call \inlineformula$$(Z,g)$$ a \emph{smooth pair} when its curvature is smooth, even though \inlineformula$$g$$ may be singular.
We have two natural maps
$$i_*:\widehat Z_s^p(X)\longrightarrow\widehat Z^p(X),\qquad i_*([\eta]):=(0,[\eta]),$$
$$j^*:\widehat Z^p(X)\longrightarrow Z^p(X),\qquad j^*(Z,g):=Z.$$
In particular, \inlineformula$$\omega(i_*[\eta])=dd^c\eta$$.

\begin{proposition}\label{prop:arch smooth cycle sequence}
The following sequence of rational vector spaces is exact.
$$0\longrightarrow\widehat Z_s^p(X)\xrightarrow{i_*}\widehat Z^p(X)\xrightarrow{j^*}Z^p(X)\longrightarrow0.$$
\end{proposition}

\begin{proof}
Given \inlineformula$$Z\in Z^p(X)$$, choose a smooth real form \inlineformula$$h$$ of type \inlineformula$$(p,p)$$ representing its cohomology class.
Since \inlineformula$$X$$ is compact K\"ahler, the \inlineformula$$dd^c$$ lemma \cite[Theorem~1.2.1]{GilletSoule1990ArithmeticIntersection} gives a real current \inlineformula$$g$$ such that \inlineformula$$h-\delta_Z=dd^cg$$.
Thus \inlineformula$$(Z,g)$$ is a lift of \inlineformula$$Z$$.

If \inlineformula$$Z=0$$, then \inlineformula$$dd^cg$$ is smooth, so \inlineformula$$g$$ has a smooth representative by \cite[Theorem~1.2.2(i)]{GilletSoule1990ArithmeticIntersection}.
Hence \inlineformula$$\ker j^*=\Im i_*$$.
The injectivity of \inlineformula$$i_*$$ follows from \inlineformula$$\widetilde A^{p-1,p-1}(X)_\RR\incl\widetilde D^{p-1,p-1}(X)_\RR$$ \cite[Theorem~1.2.2(ii)]{GilletSoule1990ArithmeticIntersection}.
\end{proof}

Let \inlineformula$$W\subseteq X$$ be an integral subvariety of codimension \inlineformula$$p-1$$ and let \inlineformula$$f\in K(W)^\times$$.
The principal arithmetic cycle associated with \inlineformula$$f$$ is defined by
\begin{equation}\label{eq:arch principal cycle}
\widehat{\div}_W(f)=\bigl(\div_W(f),-(\iota_W)_*\log|f|^2\bigr),\qquad\iota_W:W\hookrightarrow X.
\end{equation}
On a resolution of \inlineformula$$W$$ the function \inlineformula$$\log|f|^2$$ is locally integrable.
Its direct image on \inlineformula$$X$$ is denoted by \inlineformula$$(\iota_W)_*\log|f|^2$$.
By the Poincar\'e--Lelong formula, \inlineformula$$\omega(\widehat{\div}_W(f))=0$$.

Dividing \inlineformula$$\widehat Z^p(X)$$ by the rational span of the principal cycles gives the arithmetic Chow group \inlineformula$$\widehat\Ch^p(X)_\QQ$$~\cite{GilletSoule1990ArithmeticIntersection}.
The homomorphisms \inlineformula$$i_*$$ and \inlineformula$$j^*$$ induce the maps \inlineformula$$a$$ and \inlineformula$$\zeta$$ in the exact sequence
$$\Ch^{p,p-1}(X)_\QQ\xrightarrow{\rho}\widehat Z_s^p(X)\xrightarrow{a}\widehat\Ch^p(X)_\QQ\xrightarrow{\zeta}\Ch^p(X)_\QQ\longrightarrow0.$$
Here \inlineformula$$\rho$$ is the regulator on families of rational functions with total divisor zero, modulo tame symbols.

Let \inlineformula$$\widehat Z=(Z,g)\in\widehat Z^p(X)$$ and \inlineformula$$\widehat W=(W,h)\in\widehat Z^q(X)$$, and suppose that \inlineformula$$Z$$ and \inlineformula$$W$$ meet properly.
We may then represent \inlineformula$$g$$ and \inlineformula$$h$$ by Green forms of logarithmic type~\cite[\S1.3.2, Theorem~1.3.5, and Lemma~1.2.4]{GilletSoule1990ArithmeticIntersection}.
For these representatives the Green product is
$$g*h=g\wedge\delta_W+\omega(Z,g)\wedge h.$$
The class of \inlineformula$$g*h$$ is independent of the choice of these representatives~\cite[Corollary~2.2.11]{GilletSoule1990ArithmeticIntersection}.
By \cite[Theorem~2.1.4(i)]{GilletSoule1990ArithmeticIntersection},
$$\widehat Z\cdot\widehat W=(Z\cdot W,g*h),\qquad \omega(\widehat Z\cdot\widehat W)=\omega(\widehat Z)\wedge\omega(\widehat W).$$
The induced product on arithmetic Chow groups is commutative and associative~\cite{GilletSoule1990ArithmeticIntersection}.

When \inlineformula$$\widehat W=i_*[\eta]$$, the formula of~\cite[\S2.1.3]{GilletSoule1990ArithmeticIntersection} gives \inlineformula$$g*\eta=\omega(\widehat Z)\wedge\eta$$, since \inlineformula$$\delta_0=0$$.
Passing to Chow groups and using \inlineformula$$\omega(i_*[\eta])=dd^c\eta$$, we obtain~\cite[\S4.2.11]{GilletSoule1990ArithmeticIntersection}
\begin{equation}\label{eq:arch inserted form products}
a([\eta])\,[\widehat Z]=a([\eta\wedge\omega(\widehat Z)]),\qquad a([\eta])a([\xi])=a([dd^c\eta\wedge\xi]).
\end{equation}

Fix a polarization \inlineformula$$H$$ on \inlineformula$$X$$ and a K\"ahler form \inlineformula$$\kappa$$ representing \inlineformula$$c_1(H)$$.
We take harmonic representatives with respect to \inlineformula$$\kappa$$.

\begin{definition}[Mass norm]\label{def:arch mass norm}
For an integral subvariety \inlineformula$$W\subseteq X$$, put \inlineformula$$\deg_H(W):=\int_W\kappa^{\dim W}$$.
We extend the degree by linearity to cycles of each dimension.
The mass norm of a rational cycle \inlineformula$$Z=\sum_i b_i[W_i]$$ with distinct integral components is defined by
$$\|Z\|:=\sum_i|b_i|\deg_H(W_i).$$
\end{definition}

A class in \inlineformula$$\widehat Z_s^p(X)$$ of codimension \inlineformula$$p$$ has a representative of bidegree \inlineformula$$(p-1,p-1)$$, which we can integrate over cycles of dimension \inlineformula$$p-1$$.
For \inlineformula$$1\le p\le n+1$$, let \inlineformula$$\CE^{n+1-p}(X)$$ denote the set of nonzero effective cycles of this dimension.
Let \inlineformula$$B(\CE^{n+1-p}(X),\RR)$$ denote the space of bounded \inlineformula$$\QQ$$-linear functionals on \inlineformula$$Z^{n+1-p}(X)$$.
We equip it with the dual mass norm \inlineformula$$\|\cdot\|_*$$.

\begin{definition}\label{def:arch cycle integration norm}
Integration defines a real linear map
$$\Phi_p:\widehat Z_s^p(X)\longrightarrow B(\CE^{n+1-p}(X),\RR),\qquad \Phi_p[\eta](w):=\int_w\eta=\delta_w(\eta),\quad w\in Z^{n+1-p}(X).$$
The cycle integration seminorm is
\begin{equation}\label{eq:arch cycle integration norm}
\|[\eta]\|_{\mathrm{ad}}:=\|\Phi_p[\eta]\|_*=\sup_{0\ne w\in Z^{n+1-p}(X)}\frac{|\int_w\eta|}{\|w\|}=\sup_{W\in\CE^{n+1-p}(X)}\frac{\bigl|\int_W\eta\bigr|}{\deg_H(W)}.
\end{equation}
\end{definition}

Let \inlineformula$$W$$ be integral of dimension \inlineformula$$p-1$$.
Stokes' theorem on a resolution of \inlineformula$$W$$ shows that \inlineformula$$\int_W\eta$$ depends only on \inlineformula$$[\eta]$$.
Since the Grassmann bundle of complex \inlineformula$$(p-1)$$-planes in \inlineformula$$T_X$$ is compact, we have \inlineformula$$|\eta|\le C_\eta\kappa^{p-1}$$ on all such planes.
Integrating over \inlineformula$$W$$ gives \inlineformula$$|\int_W\eta|\le C_\eta\deg_H(W)$$.

For \inlineformula$$0\ne w=\sum_i b_i[W_i]\in Z^{n+1-p}(X)$$, the triangle inequality gives
$$\frac{|\int_w\eta|}{\|w\|}\le\max_i\frac{|\int_{W_i}\eta|}{\deg_H(W_i)}.$$
As the mass of an effective cycle is its degree, this proves \eqref{eq:arch cycle integration norm}.

\begin{definition}[Vertical adelic cycles]\label{def:arch vertical completion}
The seminorm in \eqref{eq:arch cycle integration norm} has kernel
$$K_s^p(X):=\ker\Phi_p=\left\{[\eta]\in\widehat Z_s^p(X):\int_w\eta=0\text{ for every }w\in Z^{n+1-p}(X)\right\}.$$
We define the group \inlineformula$$\widehat Z_s^p(X)_{\mathrm{ad}}$$ of vertical adelic cycles to be the completion of \inlineformula$$\widehat Z_s^p(X)/K_s^p(X)$$.
By \eqref{eq:arch cycle integration norm}, the map \inlineformula$$\Phi_p$$ is isometric on the quotient \inlineformula$$\widehat Z_s^p(X)/K_s^p(X)$$.
Hence
$$\widehat Z_s^p(X)_{\mathrm{ad}}=\overline{\Im\Phi_p}^{\,\|\cdot\|_*}\subseteq B(\CE^{n+1-p}(X),\RR),\qquad \|v\|_{\mathrm{ad}}:=\|v\|_*.$$
We also denote by \inlineformula$$\Phi_p$$ the composite of the quotient map and the isometric inclusion
$$\widehat Z_s^p(X)\longrightarrow\widehat Z_s^p(X)/K_s^p(X)\incl\widehat Z_s^p(X)_{\mathrm{ad}},\qquad u\longmapsto u+K_s^p(X)\longmapsto\Phi_p(u).$$
Thus \inlineformula$$\Im\Phi_p$$ is dense in \inlineformula$$\widehat Z_s^p(X)_{\mathrm{ad}}$$.
\end{definition}

Let \inlineformula$$\kappa'$$ be the K\"ahler form of another polarization.
Since \inlineformula$$X$$ is compact, we have \inlineformula$$c\kappa\le\kappa'\le C\kappa$$ for some \inlineformula$$c,C>0$$.
It follows that the ratio of the two degrees of \inlineformula$$W$$ lies between \inlineformula$$c^{p-1}$$ and \inlineformula$$C^{p-1}$$.
The two polarizations therefore give equivalent seminorms in \eqref{eq:arch cycle integration norm}.

In the exact sequence of Proposition~\ref{prop:arch smooth cycle sequence} we complete the vertical term and leave \inlineformula$$Z^p(X)$$ unchanged.

\begin{definition}[Adelic cycles]\label{def:arch total cycle pushout}
Let \inlineformula$$\Delta_p$$ be the homomorphism
$$\Delta_p:\widehat Z_s^p(X)\longrightarrow\widehat Z_s^p(X)_{\mathrm{ad}}\oplus_{\QQ}\widehat Z^p(X),\qquad u\longmapsto(\Phi_p(u),-i_*(u)).$$
We define the group of adelic cycles as the pushout of \inlineformula$$i_*$$ along \inlineformula$$\Phi_p$$, that is,
$$\widehat Z^p(X)_{\mathrm{ad}}:=\bigl(\widehat Z_s^p(X)_{\mathrm{ad}}\oplus_{\QQ}\widehat Z^p(X)\bigr)\big/\Im\Delta_p.$$
We denote the class of \inlineformula$$(v,\widehat Z)$$ modulo \inlineformula$$\Im\Delta_p$$ by \inlineformula$$[v,\widehat Z]$$.
For \inlineformula$$\widehat Z=(Z,g)$$ we put
$$\begin{array}{rcll}
i_{*,\mathrm{ad}}:\widehat Z_s^p(X)_{\mathrm{ad}}&\longrightarrow&\widehat Z^p(X)_{\mathrm{ad}},&v\longmapsto[v,0],\\[2pt]
j_{\mathrm{ad}}^*:\widehat Z^p(X)_{\mathrm{ad}}&\longrightarrow&Z^p(X),&[v,\widehat Z]\longmapsto Z.
\end{array}$$
Each smooth pair defines an adelic cycle by the map
$$\widehat Z^p(X)\longrightarrow\widehat Z^p(X)_{\mathrm{ad}},\qquad \widehat Z\longmapsto[0,\widehat Z].$$
We use the same symbol for a smooth pair and its image.
\end{definition}

Since \inlineformula$$j^*i_*=0$$, the map \inlineformula$$j_{\mathrm{ad}}^*$$ is well defined.
The relation \inlineformula$$[\Phi_p(u),-i_*u]=0$$ identifies \inlineformula$$[0,i_*u]$$ with \inlineformula$$i_{*,\mathrm{ad}}\Phi_p(u)$$.

\begin{proposition}\label{prop:arch continuous cycle sequence}
The pushout fits into the exact sequence
\begin{equation}\label{eq:arch period pushout exact sequence}
0\longrightarrow\widehat Z_s^p(X)_{\mathrm{ad}}\xrightarrow{i_{*,\mathrm{ad}}}
\widehat Z^p(X)_{\mathrm{ad}}\xrightarrow{j_{\mathrm{ad}}^*} Z^p(X)\longrightarrow0.
\end{equation}
Moreover,
$$\ker\!\left(\widehat Z^p(X)\longrightarrow\widehat Z^p(X)_{\mathrm{ad}}\right)=i_*(\ker\Phi_p)=i_*K_s^p(X).$$
\end{proposition}

\begin{proof}
If \inlineformula$$[v,0]=0$$, then \inlineformula$$(v,0)=(\Phi_p(u),-i_*u)$$.
Since \inlineformula$$i_*$$ is injective, we get \inlineformula$$u=0$$ and hence \inlineformula$$v=0$$.
By Proposition~\ref{prop:arch smooth cycle sequence}, the equality \inlineformula$$j_{\mathrm{ad}}^*[0,\widehat Z]=j^*\widehat Z$$ proves surjectivity.
Furthermore, \inlineformula$$j_{\mathrm{ad}}^*[v,\widehat Z]=0$$ if and only if \inlineformula$$\widehat Z=i_*u$$, in which case
$$[v,\widehat Z]=[v,i_*u]=i_{*,\mathrm{ad}}\bigl(v+\Phi_p(u)\bigr).$$
Taking \inlineformula$$v=0$$ gives \inlineformula$$[0,i_*u]=0\iff\Phi_p(u)=0$$.
\end{proof}

To split \eqref{eq:arch period pushout exact sequence}, let \inlineformula$$h_Z$$ be the harmonic representative of the class of \inlineformula$$Z$$.
For each integral cycle \inlineformula$$Z$$ the \inlineformula$$dd^c$$ lemma gives a real Green current \inlineformula$$g_Z$$ such that \inlineformula$$dd^cg_Z=h_Z-\delta_Z$$.
Extending this choice by \inlineformula$$\QQ$$-linearity, we obtain a section
$$s:Z^p(X)\longrightarrow\widehat Z^p(X),\qquad s(Z)=(Z,g_Z),\qquad j^*\circ s=\mathrm{id}_{Z^p(X)},\qquad \omega(s(Z))=h_Z.$$

On conjugate complex fibres we make conjugate choices of polarizations, metrics and sections.
At a real place let \inlineformula$$J$$ be signed conjugation as in Section~\ref{subsec:arch real places}.
We take \inlineformula$$H$$ over \inlineformula$$\RR$$ and average the local weights of its metric with their conjugates.
Then \inlineformula$$J\kappa=\kappa$$.
Since \inlineformula$$Jh_Z=h_{JZ}$$, replacing \inlineformula$$s$$ by \inlineformula$$(s+JsJ)/2$$ gives an equivariant section.
We use this equivariant section to define the adelic norm at a real place.

\begin{definition}\label{def:arch total period norm}
Let \inlineformula$$\widehat Z\in\widehat Z^p(X)_{\mathrm{ad}}$$ and put \inlineformula$$Z=j_{\mathrm{ad}}^*\widehat Z$$.
The exact sequence \eqref{eq:arch period pushout exact sequence} gives a unique \inlineformula$$v\in\widehat Z_s^p(X)_{\mathrm{ad}}$$ such that \inlineformula$$i_{*,\mathrm{ad}}v=\widehat Z-s(Z)$$.
In the resulting coordinates \inlineformula$$\widehat Z=(v,Z)$$, we put
\begin{equation}\label{eq:arch total period norm}
\widehat Z=i_{*,\mathrm{ad}}(v)+s(Z),\qquad \|\widehat Z\|_{\mathrm{ad}}:=\|v\|_{\mathrm{ad}}+\|Z\|.
\end{equation}
\end{definition}

It follows from \eqref{eq:arch total period norm} that translation by \inlineformula$$s(Z)$$ gives an isometry from \inlineformula$$\widehat Z_s^p(X)_{\mathrm{ad}}$$ onto the fibre over \inlineformula$$Z$$.
In particular, this fibre is complete.
By Definition~\ref{def:arch vertical completion} the smooth pairs with algebraic cycle \inlineformula$$Z$$ are dense in this fibre.

For \inlineformula$$p=1$$, integration over points gives the supremum norm on smooth functions, so \inlineformula$$\widehat Z_s^1(X)_{\mathrm{ad}}=C^0(X,\RR)$$.
For \inlineformula$$p=n+1$$, all adelic cycles are vertical since \inlineformula$$Z^{n+1}(X)=0$$.
Since \inlineformula$$X$$ is the only integral subvariety of dimension \inlineformula$$n$$, we have
$$\int_X v:=v([X]),\qquad \|v\|_{\mathrm{ad}}=\frac{|\int_X v|}{\deg_H(X)},\qquad v\in\widehat Z_s^{n+1}(X)_{\mathrm{ad}}.$$

\subsection{Nef and integrable cycles}\label{subsec:arch positive decompositions}\label{subsec:arch continuous action}

\begin{definition}[The nef cone and integrable adelic cycles]\label{def:arch full positivity}\label{def:arch integrable adelic cycles}
Let \inlineformula$$E$$ be a globally generated algebraic vector bundle on \inlineformula$$X$$.
Choose a finite-dimensional Hermitian space \inlineformula$$V$$ and a surjection \inlineformula$$\phi:V\otimes_{\BC}\CO_X\twoheadrightarrow E$$.
The \emph{quotient metric} on \inlineformula$$E$$ is defined by
$$\|e\|_{E,x}:=\inf\bigl\{\|v\|_V\bigm|v\in V,\ \phi_x(v)=e\bigr\},\qquad x\in X,\quad e\in E_x.$$
If \inlineformula$$\phi_x(v)=e$$, write \inlineformula$$v=v_0+w$$ with \inlineformula$$v_0\perp\ker\phi_x$$ and \inlineformula$$w\in\ker\phi_x$$.
Then \inlineformula$$\phi_x(v_0)=e$$.
Since \inlineformula$$\|v\|_V^2=\|v_0\|_V^2+\|w\|_V^2$$, it follows that \inlineformula$$\|e\|_{E,x}=\|v_0\|_V$$.
Write \inlineformula$$\overline E$$ for \inlineformula$$E$$ endowed with this metric and denote its \inlineformula$$i$$th Chern--Weil form by \inlineformula$$c_i(\overline E)$$.

For \inlineformula$$1\le p\le n+1$$, a smooth pair \inlineformula$$\widehat Z=(Z,g)$$ of codimension \inlineformula$$p$$ is \emph{positive} if its curvature can be written as a finite sum
$$\omega(\widehat Z)=\sum_\nu a_\nu\,c_{r_{\nu,1}}(\overline E_{\nu,1})\wedge\cdots\wedge c_{r_{\nu,\ell_\nu}}(\overline E_{\nu,\ell_\nu}),\qquad a_\nu\in\QQ_{\ge0},\quad r_{\nu,j}\ge1,\quad \sum_jr_{\nu,j}=p,$$
where the \inlineformula$$\overline E_{\nu,j}$$ are globally generated bundles endowed with quotient metrics.
The empty sum is allowed, so all smooth pairs of codimension \inlineformula$$n+1$$ are positive.

The nef cone is defined by taking the closure in the adelic norm,
$$\widehat Z^p(X)_{\mathrm{nef}}:=\overline{\{[0,\widehat Z]:\widehat Z\in\widehat Z^p(X)\text{ is positive}\}}^{\,\|\cdot\|_{\mathrm{ad}}}.$$

A difference of two nef cycles is called an \emph{integrable} adelic cycle.
We put
$$\widehat Z^p(X)_{\mathrm{int}}:=\widehat Z^p(X)_{\mathrm{nef}}-\widehat Z^p(X)_{\mathrm{nef}},\qquad \widehat Z_s^p(X)_{\mathrm{int}}:=i_{*,\mathrm{ad}}^{-1}\bigl(\widehat Z^p(X)_{\mathrm{int}}\bigr).$$
By \eqref{eq:arch period pushout exact sequence}, \inlineformula$$i_{*,\mathrm{ad}}$$ identifies \inlineformula$$\widehat Z_s^p(X)_{\mathrm{int}}$$ with the kernel of \inlineformula$$j_{\mathrm{ad}}^*$$ on integrable cycles.
The decomposition norm and its restriction to the vertical space are defined by
$$\|\widehat Z\|_{\mathrm{int}}:=\inf_{\substack{\widehat Z=\widehat Z_+-\widehat Z_-\\ \widehat Z_\pm\in\widehat Z^p(X)_{\mathrm{nef}}}}\bigl(\|\widehat Z_+\|_{\mathrm{ad}}+\|\widehat Z_-\|_{\mathrm{ad}}\bigr),\qquad \|v\|_{\mathrm{int}}:=\|i_{*,\mathrm{ad}}v\|_{\mathrm{int}}.$$
\end{definition}

Note that positivity is a condition on the curvature alone.
The coefficients of \inlineformula$$Z$$ may therefore have either sign.
In a decomposition \inlineformula$$i_{*,\mathrm{ad}}v=\widehat Z_+-\widehat Z_-$$, neither term need be vertical, but necessarily \inlineformula$$j_{\mathrm{ad}}^*\widehat Z_+=j_{\mathrm{ad}}^*\widehat Z_-$$ in \inlineformula$$Z^p(X)$$.

Subadditivity and rational homogeneity follow by adding and scaling nef decompositions.
The triangle inequality gives \inlineformula$$\|\widehat Z\|_{\mathrm{ad}}\le\|\widehat Z\|_{\mathrm{int}}$$, with equality for nef cycles by taking \inlineformula$$\widehat Z_-=0$$.

In approximating an adelic cycle we shall want to keep its algebraic cycle fixed.
An error \inlineformula$$Z$$ can be removed by subtracting \inlineformula$$s(Z)$$.
We first bound the curvature \inlineformula$$h_Z$$ in terms of \inlineformula$$\|Z\|$$.

\begin{lemma}\label{lem:arch harmonic lift}
Choose a rational basis of the space of algebraic classes in \inlineformula$$H^{2q}(X,\QQ)$$ and let \inlineformula$$h_1,\ldots,h_d$$ be the corresponding harmonic forms.
For \inlineformula$$Z\in Z^q(X)$$, write \inlineformula$$h_Z=\sum_i c_i(Z)h_i$$.
Then
$$\sum_i|c_i(Z)|\le C\|Z\|,\qquad \|h_Z\|_{C^k}\le C_{q,k}\|Z\|\quad(k\ge0).$$
\end{lemma}

\begin{proof}
We may assume \inlineformula$$q\le n$$, since otherwise \inlineformula$$Z=0$$.
The Hodge stars of the \inlineformula$$L^2$$-dual basis are harmonic \inlineformula$$(n-q,n-q)$$ forms \inlineformula$$\psi_i$$ satisfying \inlineformula$$\int_X h_j\wedge\psi_i=\delta_{ij}$$.
By \eqref{eq:arch cycle integration norm},
$$|c_i(Z)|=\left|\int_X h_Z\wedge\psi_i\right|=\left|\int_Z\psi_i\right|\le\|[\psi_i]\|_{\mathrm{ad}}\|Z\|.$$
Summing over \inlineformula$$i$$ gives the first bound.
For the second, use \inlineformula$$\|h_Z\|_{C^k}\le\sum_i|c_i(Z)|\,\|h_i\|_{C^k}$$.
\end{proof}

\begin{proposition}\label{lem:arch full kernel completion}
The image of every smooth pair is a difference of two nef cycles with smooth representatives.
In particular,
$$\frac{\widehat Z^p(X)}{i_*K_s^p(X)}\incl\widehat Z^p(X)_{\mathrm{int}}\subseteq\widehat Z^p(X)_{\mathrm{ad}}.$$
There is an exact sequence
$$0\longrightarrow\widehat Z_s^p(X)_{\mathrm{int}}\xrightarrow{i_{*,\mathrm{ad}}}\widehat Z^p(X)_{\mathrm{int}}\xrightarrow{j_{\mathrm{ad}}^*}Z^p(X)\longrightarrow0.$$
Consequently,
$$\widehat Z^p(X)_{\mathrm{ad}}=\widehat Z^p(X)_{\mathrm{int}}+i_{*,\mathrm{ad}}\bigl(\widehat Z_s^p(X)_{\mathrm{ad}}\bigr).$$
The vertical space \inlineformula$$\widehat Z_s^p(X)_{\mathrm{int}}$$ is a real Banach space with respect to \inlineformula$$\|\cdot\|_{\mathrm{int}}$$, and \inlineformula$$\|v\|_{\mathrm{ad}}\le\|v\|_{\mathrm{int}}$$.
\end{proposition}

\begin{proof}
When \inlineformula$$p=n+1$$ every smooth pair is vertical and positive.
Their images are dense in \inlineformula$$\widehat Z_s^{n+1}(X)_{\mathrm{ad}}$$, so every cycle is nef and the two norms agree.
Suppose \inlineformula$$1\le p\le n$$.
The kernel on smooth pairs is \inlineformula$$i_*K_s^p(X)$$ by Proposition~\ref{prop:arch continuous cycle sequence}.

Consider the algebraic classes in degree \inlineformula$$2p$$.
By the rational Chern character~\cite[Lemma~42.58.1]{StacksProject} and the twisting formula, we may take as a basis Chern monomials in globally generated bundles.
Write \inlineformula$$\omega_i$$ for the corresponding forms with respect to quotient metrics and choose cycles \inlineformula$$P_i$$ representing \inlineformula$$[\omega_i]$$.
By the \inlineformula$$dd^c$$ lemma we can lift \inlineformula$$P_i$$ to a smooth pair \inlineformula$$\widehat P_i$$ with curvature \inlineformula$$\omega_i$$.
For \inlineformula$$D\in Z^p(X)$$ write \inlineformula$$[D]=\sum_i c_i(D)[\omega_i]$$.
Since \inlineformula$$D-\sum_i c_i(D)P_i$$ is homologically trivial, its harmonic lift has zero curvature.
Thus we have
$$\widehat R(D):=s\bigl(D-\textstyle\sum_i c_i(D)P_i\bigr)+\sum_i c_i(D)\widehat P_i,\qquad \omega(\widehat R(D))=\sum_i c_i(D)\omega_i.$$
By Lemma~\ref{lem:arch harmonic lift} we have \inlineformula$$\sum_i|c_i(D)|\le B\|D\|$$ for some positive integer \inlineformula$$B$$ independent of \inlineformula$$D$$.
It follows from \eqref{eq:arch total period norm} that \inlineformula$$\|\widehat R(D)\|_{\mathrm{ad}}\le C\|D\|$$.
Now take \inlineformula$$P$$ rationally equivalent to \inlineformula$$\sum_iP_i$$ and put \inlineformula$$\widehat P=s(P-\sum_iP_i)+\sum_i\widehat P_i$$.
For \inlineformula$$t\in\QQ$$ with \inlineformula$$t\ge B\|D\|$$ we have
\begin{equation}\label{eq:arch positive harmonic correction}
\omega\bigl(t\widehat P\pm\widehat R(D)\bigr)=\sum_i\bigl(t\pm c_i(D)\bigr)\omega_i .
\end{equation}
Both pairs are positive since all the coefficients are nonnegative.
By Chow's moving lemma~\cite[\S11.4]{Fulton1998IntersectionTheory} we can choose \inlineformula$$P$$ to meet properly any given finite family of subvarieties.

Now let \inlineformula$$\widehat Z$$ be any smooth pair over \inlineformula$$Z$$.
The forms \inlineformula$$\omega(\widehat Z)$$ and \inlineformula$$\omega(\widehat R(Z))$$ represent the same class \inlineformula$$[Z]$$.
Their difference is therefore \inlineformula$$dd^c\psi$$ by the \inlineformula$$dd^c$$ lemma.
Using a partition of unity, write
$$\psi=\sum_\nu f_\nu\,dd^c g_{\nu,1}\wedge\cdots\wedge dd^c g_{\nu,p-1}$$
with \inlineformula$$f_\nu,g_{\nu,j}$$ smooth and real.
Indeed, in each coordinate open set, products of constant real \inlineformula$$(1,1)$$ forms span the constant real \inlineformula$$(p-1,p-1)$$ forms.
A quadratic potential for each \inlineformula$$(1,1)$$ factor, cut off outside a neighbourhood of \inlineformula$$\supp f_\nu$$, gives \inlineformula$$g_{\nu,j}$$.
Since the forms \inlineformula$$dd^c g_{\nu,j}$$ are closed, applying \inlineformula$$dd^c$$ differentiates only the coefficient \inlineformula$$f_\nu$$.
We can now write each factor \inlineformula$$dd^cf$$ as
$$dd^cf=(m\kappa+dd^cf)-m\kappa,$$
where both terms are K\"ahler curvatures on \inlineformula$$H^{\otimes m}$$ for \inlineformula$$m$$ sufficiently large.

Expanding and separating the terms according to sign, we have \inlineformula$$\omega(\widehat Z)=\omega_+-\omega_-$$.
Each \inlineformula$$\omega_\pm$$ is a nonnegative rational sum of Chern monomials as in Definition~\ref{def:arch full positivity} and products of K\"ahler curvatures.

For the remaining terms we use Tian's approximation~\cite[Theorem~A]{Tian1990PolarizedMetrics} of a K\"ahler curvature \inlineformula$$\alpha$$ on a line bundle \inlineformula$$L$$.
For \inlineformula$$m\gg0$$ give \inlineformula$$H^0(X,L^{\otimes m})$$ the \inlineformula$$L^2$$ metric defined by the volume form of \inlineformula$$\alpha$$.
If \inlineformula$$\rho_m$$ is the sum of the squared pointwise norms of an orthonormal basis, the normalized curvature of the quotient metric on \inlineformula$$L^{\otimes m}$$ is
$$\alpha_m=\alpha+dd^c(m^{-1}\log\rho_m).$$
Zelditch's expansion~\cite[Theorem~1]{Zelditch1998Szego} implies that \inlineformula$$m^{-1}\log\rho_m\to0$$ in \inlineformula$$C^\infty$$.

Replace one factor at a time and let \inlineformula$$\theta_m$$ be the product of the others.
Since these factors are closed, \inlineformula$$(\alpha_m-\alpha)\wedge\theta_m=dd^c((m^{-1}\log\rho_m)\theta_m)$$.
Summing the differences, we see that each \inlineformula$$\omega_\pm$$ changes by \inlineformula$$dd^c\eta_m$$ with \inlineformula$$\eta_m\to0$$ smoothly, hence also in the seminorm of Definition~\ref{def:arch cycle integration norm}.
Adding \inlineformula$$\eta_m$$ to the Green current gives positive pairs converging over the same cycle to the given pair of curvature \inlineformula$$\omega_\pm$$.

As \inlineformula$$[\omega_-]$$ is rational and algebraic, we can choose a cycle representing it.
By the \inlineformula$$dd^c$$ lemma this cycle has a smooth lift \inlineformula$$\widehat W$$ of curvature \inlineformula$$\omega_-$$.
In the decomposition \inlineformula$$\widehat Z=(\widehat Z+\widehat W)-\widehat W$$ both terms on the right are therefore nef.

We apply this to the harmonic lift \inlineformula$$s(D)$$.
For \inlineformula$$s(D-\sum_i c_i(D)P_i)$$ the curvature is zero, so the decomposition norm is just the mass of \inlineformula$$D-\sum_i c_i(D)P_i$$.
Adding \inlineformula$$\sum_i c_i(D)s(P_i)$$ and using \inlineformula$$\sum_i|c_i(D)|\le B\|D\|$$, we have
\begin{equation}\label{eq:arch harmonic full lifting}
\|s(D)\|_{\mathrm{int}}\le C_p\|D\|.
\end{equation}
Here one can take \inlineformula$$C_p=1+B\max_i(\|P_i\|+\|s(P_i)\|_{\mathrm{int}})$$.
In particular \inlineformula$$s$$ splits the exact sequence on integrable cycles.
By \eqref{eq:arch period pushout exact sequence} every adelic lift of \inlineformula$$D$$ is the sum of \inlineformula$$s(D)$$ and a vertical class.

We now consider the vertical kernel.
Write \inlineformula$$i_{*,\mathrm{ad}}v=\widehat Z_+-\widehat Z_-$$ with \inlineformula$$\widehat Z_\pm$$ nef over \inlineformula$$Z$$.
For \inlineformula$$\rho\in\RR_{\ge0}$$ choose \inlineformula$$R\in\QQ$$ with \inlineformula$$R>\rho$$.
To multiply the difference by a real number while keeping the cycle rational, consider for rational \inlineformula$$0\le r\le R$$ the two nef cycles
$$\widehat W_\pm(r)=\tfrac12(R\pm r)\widehat Z_++\tfrac12(R\mp r)\widehat Z_-$$
over \inlineformula$$RZ$$.
Since \inlineformula$$\widehat W_\pm(r)-\widehat W_\pm(0)=\pm\tfrac r2 i_{*,\mathrm{ad}}v$$, both have limits in this complete fibre as \inlineformula$$r\to\rho$$.
The limits are nef and their difference is \inlineformula$$i_{*,\mathrm{ad}}(\rho v)$$.
In particular,
$$\|\rho v\|_{\mathrm{int}}\le R\bigl(\|\widehat Z_+\|_{\mathrm{ad}}+\|\widehat Z_-\|_{\mathrm{ad}}\bigr).$$
Taking the infimum over \inlineformula$$R$$ and the decompositions, we have \inlineformula$$\|\rho v\|_{\mathrm{int}}\le\rho\|v\|_{\mathrm{int}}$$.
If \inlineformula$$\rho>0$$, apply this inequality to \inlineformula$$\rho v$$ and \inlineformula$$1/\rho$$ to get equality.
For negative scalars interchange the two terms.

Finally, suppose \inlineformula$$\sum_j\|v_j\|_{\mathrm{int}}<\infty$$ and choose nef decompositions
$$i_{*,\mathrm{ad}}v_j=\widehat Z_{j,+}-\widehat Z_{j,-},\qquad \|\widehat Z_{j,+}\|_{\mathrm{ad}}+\|\widehat Z_{j,-}\|_{\mathrm{ad}}\le\|v_j\|_{\mathrm{int}}+2^{-j}.$$
For each \inlineformula$$j$$ the two terms lie over a common cycle \inlineformula$$Z_j$$, but the sum of the \inlineformula$$Z_j$$ need not be a rational cycle.
We therefore add the same nef cycle to both terms so as to replace the \inlineformula$$Z_j$$ by multiples of \inlineformula$$P$$.
Take \inlineformula$$t_j=B\|Z_j\|$$.
By \eqref{eq:arch positive harmonic correction} the cycles
$$\widehat W_{j,\pm}:=\widehat Z_{j,\pm}+t_j\widehat P-\widehat R(Z_j)$$
are nef over \inlineformula$$t_jP$$ with difference \inlineformula$$i_{*,\mathrm{ad}}v_j$$.
Their adelic norms are summable since \inlineformula$$\|Z_j\|\le\|\widehat Z_{j,\pm}\|_{\mathrm{ad}}$$ and \inlineformula$$\|\widehat R(Z_j)\|_{\mathrm{ad}}\le C\|Z_j\|$$.
For \inlineformula$$N\ge0$$ take \inlineformula$$r_N\in\QQ$$ such that \inlineformula$$r_N>\sum_{j>N}t_j$$ and \inlineformula$$r_N\to0$$.
Adding the same multiple of the fixed nef lift to both partial sums, we have for \inlineformula$$M>N$$ two sequences
$$\sum_{N<j\le M}\widehat W_{j,\pm}+\biggl(r_N-\sum_{N<j\le M}t_j\biggr)\widehat P$$
in the fibre over \inlineformula$$r_NP$$.
They are Cauchy in the adelic norm by absolute convergence.
Since the fibre is complete and the nef cone is closed, their limits give a nef decomposition of the tail \inlineformula$$\sum_{j>N}v_j$$.
Hence
$$\biggl\|\sum_{j>N}v_j\biggr\|_{\mathrm{int}}\le\sum_{j>N}\bigl(\|\widehat W_{j,+}\|_{\mathrm{ad}}+\|\widehat W_{j,-}\|_{\mathrm{ad}}\bigr)+2r_N\|\widehat P\|_{\mathrm{ad}}.$$
For \inlineformula$$N=0$$ the sum is integrable, and as \inlineformula$$N\to\infty$$ the right hand side tends to zero.
\end{proof}

\begin{definition}\label{def:arch adelic Chow}
Denote by \inlineformula$$\widehat R^p(X)$$ the subspace of \inlineformula$$\widehat Z^p(X)_{\mathrm{ad}}$$ spanned over the rationals by the principal pairs \eqref{eq:arch principal cycle}.
Since their curvatures vanish, \inlineformula$$\widehat R^p(X)\subseteq\widehat Z^p(X)_{\mathrm{int}}$$.
For \inlineformula$$\lambda\in\{\mathrm{int},\mathrm{ad}\}$$ we define
$$\widehat\Ch^p(X)_\lambda:=\widehat Z^p(X)_\lambda/\widehat R^p(X),\qquad 1\le p\le n+1.$$
\end{definition}

Let \inlineformula$$\widehat Z$$ be nef of codimension \inlineformula$$p$$ and choose smooth positive pairs \inlineformula$$\widehat Z_j$$ converging to \inlineformula$$\widehat Z$$ in the adelic norm.
For a smooth real \inlineformula$$(q-1,q-1)$$ form \inlineformula$$\eta$$, the formula for the Green product in Section~\ref{subsec:arch GS comparison} suggests the definition
$$\widehat Z*\Phi_q[\eta]:=\lim_{j\to\infty}\Phi_{p+q}[\omega(\widehat Z_j)\wedge\eta].$$
We must show that this limit exists and is independent of the approximating pairs.

\begin{proposition}\label{prop:arch sharp scalar pairing}
Let \inlineformula$$p,q\ge1$$ with \inlineformula$$p+q\le n+1$$.
The vertical \inlineformula$$*$$-product extends to a continuous pairing
$$\widehat Z^p(X)_{\mathrm{int}}\times\widehat Z_s^q(X)_{\mathrm{ad}}\longrightarrow\widehat Z_s^{p+q}(X)_{\mathrm{ad}},\qquad(\widehat Z,v)\longmapsto \widehat Z*v.$$
This pairing is \inlineformula$$\QQ$$-linear in the first variable and \inlineformula$$\RR$$-linear in the second, and
$$\|\widehat Z*v\|_{\mathrm{ad}}\le C_{p,q,X,H}\|\widehat Z\|_{\mathrm{int}}\|v\|_{\mathrm{ad}}.$$
For \inlineformula$$p+q=n+1$$ the local pairing satisfies the sharp bound
\begin{equation}\label{eq:arch sharp local pairing}
\langle \widehat Z,v\rangle:=\int_X \widehat Z*v,\qquad |\langle\widehat Z,v\rangle|\le\|\widehat Z\|_{\mathrm{int}}\|v\|_{\mathrm{ad}}.
\end{equation}
\end{proposition}

For every effective \inlineformula$$(q-1)$$-cycle \inlineformula$$D$$, \eqref{eq:arch cycle integration norm} gives
$$\left|\int_D\eta\right|\le\deg_H(D)\,\|\Phi_q[\eta]\|_{\mathrm{ad}}.$$
To apply this inequality to a Chern monomial, we use the quotient metrics in Definition~\ref{def:arch full positivity}.
The corresponding Chern forms come from Grassmannians, where they are averages of currents of integration over unitary translates of Schubert varieties.

\begin{lemma}\label{lem:arch mixed degree estimate}
Let \inlineformula$$p,q\ge1$$ and \inlineformula$$p+q\le n+1$$.
Let \inlineformula$$\widehat Z=(Z,g)$$ be a smooth positive pair of codimension \inlineformula$$p$$.
For every integral subvariety \inlineformula$$W\subseteq X$$ of dimension \inlineformula$$p+q-1$$ and smooth real \inlineformula$$(q-1,q-1)$$ form \inlineformula$$\eta$$,
\begin{equation}\label{eq:arch chern periods}
\left|\int_W\omega(\widehat Z)\wedge\eta\right|\le\|\Phi_q[\eta]\|_{\mathrm{ad}}\int_W\omega(\widehat Z)\wedge\kappa^{q-1}.
\end{equation}
Moreover,
$$0\le\int_W\omega(\widehat Z)\wedge\kappa^{q-1}\le C_{p,q,X,H}\deg_H(Z)\deg_H(W).$$
\end{lemma}

\begin{proof}
We first prove \eqref{eq:arch chern periods} for a single monomial \inlineformula$$\omega(\widehat Z)=\bigwedge_j c_{r_j}(\overline E_j)$$.
Denote by \inlineformula$$f_j:X\to G_j$$ the morphism to the Grassmannian determined by \inlineformula$$V_j\otimes\CO_X\twoheadrightarrow E_j$$.
Choose a special Schubert variety \inlineformula$$\Sigma_j\subseteq G_j$$ representing the \inlineformula$$r_j$$th Chern class of the universal quotient.
If \inlineformula$$du_j$$ denotes Haar probability measure on \inlineformula$$U(V_j)$$, then
$$c_{r_j}(\overline E_j)=f_j^*\left(\int_{U(V_j)}\delta_{u_j\Sigma_j}\,du_j\right).$$
On \inlineformula$$G_j$$ both the average and the universal Chern form are smooth invariant forms.
They are parallel for the symmetric metric and hence harmonic.
They coincide since they represent the same class~\cite[\S4(b), (4.9)]{Griffiths1978Crofton}.

Let \inlineformula$$\pi:\widetilde W\to W$$ be a resolution and put \inlineformula$$du=\prod_jdu_j$$.
Since \inlineformula$$(u,x)\mapsto(u_j^{-1}f_j(\pi(x)))_j$$ is a submersion, for almost every \inlineformula$$u$$ the map in \inlineformula$$x$$ is transverse to every product of Schubert strata.
The inverse images of \inlineformula$$u_j\Sigma_j$$ thus meet properly.
On pushing their intersection forward to \inlineformula$$W$$ we obtain an effective \inlineformula$$(q-1)$$-cycle \inlineformula$$D_u$$, possibly zero.
Pulling back \inlineformula$$\delta_{\prod_j\Sigma_j}$$ by the submersion and integrating in the two orders gives
$$\int_W\omega(\widehat Z)\wedge\eta=\int\!\left(\int_{D_u}\eta\right)du,\qquad \int_W\omega(\widehat Z)\wedge\kappa^{q-1}=\int\deg_H(D_u)\,du.$$
Integration of the bound for \inlineformula$$D_u$$ gives \eqref{eq:arch chern periods}, and the second integral is nonnegative.
Both assertions extend to nonnegative sums.

To bound the degree, take \inlineformula$$W=X$$ and \inlineformula$$q=n+1-p$$ in \eqref{eq:arch chern periods}.
Applying this inequality to the dual forms of Lemma~\ref{lem:arch harmonic lift} in codimension \inlineformula$$p$$ gives
$$|c_i(Z)|=\left|\int_X\omega(\widehat Z)\wedge\psi_i\right|\le\|[\psi_i]\|_{\mathrm{ad}}\deg_H(Z).$$
Since \inlineformula$$\kappa$$ is closed and \inlineformula$$\omega(\widehat Z)$$ represents the class of \inlineformula$$h_Z$$, we have \inlineformula$$\int_W\omega(\widehat Z)\wedge\kappa^{q-1}=\int_W h_Z\wedge\kappa^{q-1}$$.
By \eqref{eq:arch cycle integration norm},
$$\int_W h_Z\wedge\kappa^{q-1}\le\sum_i |c_i(Z)|\,\|[h_i\wedge\kappa^{q-1}]\|_{\mathrm{ad}}\deg_H(W)\le C_{p,q,X,H}\deg_H(Z)\deg_H(W).$$
\end{proof}

We divide \eqref{eq:arch chern periods} by \inlineformula$$\deg_H(W)$$ and take the supremum over \inlineformula$$W$$.
Since \inlineformula$$\deg_H(Z)\le\|Z\|\le\|\widehat Z\|_{\mathrm{ad}}$$, we obtain for any smooth positive pair
\begin{equation}\label{eq:arch uniform period cap}
\bigl\|\Phi_{p+q}[\omega(\widehat Z)\wedge\eta]\bigr\|_{\mathrm{ad}}\le C_{p,q,X,H}\,\|\widehat Z\|_{\mathrm{ad}}\,\|\Phi_q[\eta]\|_{\mathrm{ad}}.
\end{equation}

\Needspace{10\baselineskip}
Write \inlineformula$$\widehat Z_j=s(Z_j)+i_*[\theta_j]$$, where \inlineformula$$Z_j=j^*\widehat Z_j$$ and \inlineformula$$\theta_j$$ is smooth.
Then \inlineformula$$\omega(\widehat Z_j)=h_{Z_j}+dd^c\theta_j$$.
Integration by parts transfers \inlineformula$$dd^c$$ from \inlineformula$$\theta_j$$ to \inlineformula$$\eta$$.
It therefore remains to bound multiplication by \inlineformula$$h_{Z_j}$$ and by \inlineformula$$dd^c\eta$$.

\begin{lemma}\label{lem:arch fixed curvature estimate}
Let \inlineformula$$p,q\ge1$$ with \inlineformula$$p+q\le n+1$$.
Let \inlineformula$$\omega$$ be a smooth closed real \inlineformula$$(p,p)$$ form whose cohomology class is rational and algebraic.
For every smooth real \inlineformula$$(q-1,q-1)$$ form \inlineformula$$\eta$$,
$$\|[\omega\wedge\eta]\|_{\mathrm{ad}}\le C_{\omega,q}\|[\eta]\|_{\mathrm{ad}}.$$
If \inlineformula$$\omega=dd^c\psi$$, we may take \inlineformula$$C_{\omega,q}=C_{X,H,p,q}\|\psi\|_{C^2}$$.
\end{lemma}

\begin{proof}
By the proof of Proposition~\ref{lem:arch full kernel completion}, a rational linear combination of Chern monomials represents the class of \inlineformula$$\omega$$.
By the \inlineformula$$dd^c$$ lemma the two forms differ by \inlineformula$$dd^c\psi$$.
In view of Lemma~\ref{lem:arch mixed degree estimate} we need only estimate multiplication by this difference.

Let \inlineformula$$W$$ be an integral subvariety of dimension \inlineformula$$k\ge1$$ and let \inlineformula$$\theta$$ be a smooth real \inlineformula$$(k-1,k-1)$$ form.
For a smooth closed semipositive \inlineformula$$(1,1)$$ form \inlineformula$$\omega_1$$ with rational class, we have
\begin{equation}\label{eq:arch one form periods}
\left|\int_W\omega_1\wedge\theta\right|\le\|[\theta]\|_{\mathrm{ad}}\int_W\omega_1\wedge\kappa^{k-1}.
\end{equation}
If \inlineformula$$\omega_1$$ is K\"ahler, some positive integral multiple of \inlineformula$$\omega_1$$ is the curvature of an ample line bundle.
We approximate this multiple by normalized quotient curvatures as in Proposition~\ref{lem:arch full kernel completion}.
Applying \eqref{eq:arch chern periods} and passing to the limit, we obtain \eqref{eq:arch one form periods} after division by the same integer.
For \inlineformula$$\omega_1$$ semipositive, we apply the inequality to \inlineformula$$\omega_1+\varepsilon\kappa$$ and let \inlineformula$$\varepsilon\in\QQ_{>0}$$ tend to zero.

For \inlineformula$$f\ne0$$ smooth and real, choose \inlineformula$$B=C_X\|f\|_{C^2}$$ so that \inlineformula$$\kappa+B^{-1}dd^cf$$ is positive.
By Stokes' theorem, this form and \inlineformula$$\kappa$$ give the same integral \inlineformula$$\deg_H(W)$$ on the right of \eqref{eq:arch one form periods}.
Subtracting the integrals on the left and applying the triangle inequality gives, by \eqref{eq:arch cycle integration norm},
$$\|[dd^cf\wedge\theta]\|_{\mathrm{ad}}\le 2C_X\|f\|_{C^2}\|[\theta]\|_{\mathrm{ad}}.$$

For a general form \inlineformula$$\psi$$, the partition of unity used in the proof of Proposition~\ref{lem:arch full kernel completion} gives
$$dd^c\psi=\sum_\nu dd^cf_\nu\wedge dd^cg_{\nu,1}\wedge\cdots\wedge dd^cg_{\nu,p-1},\qquad \|f_\nu\|_{C^2}\le C\|\psi\|_{C^2},$$
where the functions \inlineformula$$g_{\nu,j}$$ are fixed.
The desired estimate follows by applying the bound for functions successively in degrees \inlineformula$$k=q,\ldots,q+p-1$$ and summing over \inlineformula$$\nu$$.
\end{proof}

\begin{definition}\label{def:arch vertical star product}
Fix \inlineformula$$p,q\ge1$$ with \inlineformula$$p+q\le n+1$$.
Let \inlineformula$$\widehat Z=(Z,g)\in\widehat Z^p(X)$$ and let \inlineformula$$\eta$$ be a smooth real \inlineformula$$(q-1,q-1)$$ form.
As in Section~\ref{subsec:arch GS comparison}, set
$$\widehat Z*\Phi_q[\eta]:=\Phi_{p+q}[\omega(\widehat Z)\wedge\eta].$$
Lemma~\ref{lem:arch fixed curvature estimate} shows that multiplication by \inlineformula$$\omega(\widehat Z)$$ sends \inlineformula$$K_s^q(X)$$ into \inlineformula$$K_s^{p+q}(X)$$.
The induced operator extends uniquely to a bounded operator on \inlineformula$$\widehat Z_s^q(X)_{\mathrm{ad}}$$.
For this extension we write \inlineformula$$\omega(\widehat Z)v=\widehat Z*v$$.
By Proposition~\ref{prop:arch quotient norm completion}, smooth pairs with the same image in \inlineformula$$\widehat Z^p(X)_{\mathrm{ad}}$$ have the same curvature.
For any form \inlineformula$$\omega$$ as in Lemma~\ref{lem:arch fixed curvature estimate}, we likewise write \inlineformula$$\omega v$$ for the continuous extension of wedge multiplication.
\end{definition}

\Needspace{19\baselineskip}
\begin{proof}[Proof of Proposition~\ref{prop:arch sharp scalar pairing}]
Suppose first that \inlineformula$$\widehat Z=(u,Z)$$ is nef, in the coordinates of Definition~\ref{def:arch total period norm}.
Let \inlineformula$$\widehat Z_j=(u_j,Z_j)$$ be smooth positive pairs converging to \inlineformula$$\widehat Z$$ in the adelic norm.
For a smooth real \inlineformula$$(q-1,q-1)$$ form \inlineformula$$\eta$$ we can transfer the derivatives of the Green current to the form.
Indeed, integrating by parts on a resolution of each integral subvariety of dimension \inlineformula$$p+q-1$$, we have
$$\widehat Z_j*\Phi_q[\eta]=h_{Z_j}\Phi_q[\eta]+(dd^c\eta)u_j\longrightarrow h_Z\Phi_q[\eta]+(dd^c\eta)u.$$
Here \inlineformula$$u_j\to u$$ in the adelic norm and the coefficients of \inlineformula$$h_{Z_j}$$ converge to those of \inlineformula$$h_Z$$ by Lemma~\ref{lem:arch harmonic lift}.
For the harmonic basis forms and \inlineformula$$dd^c\eta$$ we use the boundedness in Lemma~\ref{lem:arch fixed curvature estimate}.
This proves convergence on \inlineformula$$\Im\Phi_q$$ to an operator depending only on \inlineformula$$(u,Z)$$.

As \inlineformula$$\sup_j\|\widehat Z_j\|_{\mathrm{ad}}<\infty$$, the bound in \eqref{eq:arch uniform period cap} is independent of \inlineformula$$j$$.
We thus have strong convergence on \inlineformula$$\widehat Z_s^q(X)_{\mathrm{ad}}$$ by density of \inlineformula$$\Im\Phi_q$$.

For \inlineformula$$\widehat Z=\widehat Z_+-\widehat Z_-$$ define \inlineformula$$\widehat Z*v=\widehat Z_+*v-\widehat Z_-*v$$.
On \inlineformula$$\Im\Phi_q$$ this difference is given by the same formula, which is linear in \inlineformula$$(u,Z)$$.
It is therefore independent of the decomposition on a dense subspace, hence everywhere.
For smooth pairs integration by parts gives back Definition~\ref{def:arch vertical star product}.

For a nef cycle we pass to the limit in \eqref{eq:arch uniform period cap}, and for a difference we take the infimum over its nef decompositions.
When \inlineformula$$p+q=n+1$$ the constant can be taken to be one.
For a smooth positive pair \inlineformula$$\widehat Z=(Z,g)$$, taking \eqref{eq:arch chern periods} with \inlineformula$$W=X$$ and \inlineformula$$q-1=n-p$$ gives
$$\left|\int_X\omega(\widehat Z)\wedge\eta\right|\le\deg_H(Z)\|\Phi_q[\eta]\|_{\mathrm{ad}}\le\|\widehat Z\|_{\mathrm{ad}}\|\Phi_q[\eta]\|_{\mathrm{ad}}.$$
Continuity of integration in top degree extends this inequality to the vertical completion.
Taking limits of positive pairs and then the infimum over nef decompositions proves \eqref{eq:arch sharp local pairing}.

For equality take an effective rational complete intersection \inlineformula$$P_p$$ representing \inlineformula$$c_1(H)^p$$ and set \inlineformula$$v=\Phi_q[\kappa^{q-1}]$$.
The lift \inlineformula$$s(P_p)$$ has curvature \inlineformula$$\kappa^p$$ and hence is nef by the proof of Proposition~\ref{lem:arch full kernel completion}.
Thus \inlineformula$$\|s(P_p)\|_{\mathrm{int}}=\deg_H(P_p)$$, while \inlineformula$$\|v\|_{\mathrm{ad}}=1$$ by \eqref{eq:arch cycle integration norm}, and
$$\langle s(P_p),v\rangle=\int_X\kappa^n=\deg_H(P_p).$$
\end{proof}

Since the principal pairs \eqref{eq:arch principal cycle} have zero curvature, the pairing of Proposition~\ref{prop:arch sharp scalar pairing} factors through \inlineformula$$\widehat\Ch^p(X)_{\mathrm{int}}$$.

\begin{definition}[The curvature map]\label{def:arch curvature by star product}
The curvature map on the complex variety \inlineformula$$X$$ is the composite
$$\widehat Z^*(X)_{\mathrm{int}}\longrightarrow\widehat\Ch^*(X)_{\mathrm{int}}\xrightarrow{\ \omega\ }\End_{\RR}\!\left(\bigoplus_{q=1}^{n+1}\widehat Z_s^q(X)_{\mathrm{ad}}\right).$$
For \inlineformula$$\widehat Z\in\widehat Z^p(X)_{\mathrm{int}}$$ of positive codimension, set
\begin{equation}\label{eq:arch curvature by star product}
\omega([\widehat Z])v=\omega(\widehat Z)v:=\widehat Z*v\in\widehat Z_s^{p+q}(X)_{\mathrm{ad}},\qquad v\in\widehat Z_s^q(X)_{\mathrm{ad}}.
\end{equation}
For a smooth pair \inlineformula$$\widehat Z=(Z,g)$$, the operator \inlineformula$$\omega(\widehat Z)$$ extends wedge multiplication by \inlineformula$$\delta_Z+dd^cg$$ (Definition~\ref{def:arch vertical star product}).
\end{definition}

Taking the infimum over representatives in Proposition~\ref{prop:arch sharp scalar pairing} gives a continuous pairing for the quotient seminorm
$$\widehat\Ch^p(X)_{\mathrm{int}}\times\widehat Z_s^q(X)_{\mathrm{ad}}\longrightarrow\widehat Z_s^{p+q}(X)_{\mathrm{ad}}.$$

\Needspace{24\baselineskip}
\subsection{Intersection with integrable cycles}\label{subsec:arch fixed smooth cap}\label{subsec:arch varying acting class}\label{sec:arch green products}

\begin{thm}\label{prop:arch positivity proper product}\label{cor:arch integrable times adelic}
Let \inlineformula$$p,q\ge1$$ with \inlineformula$$p+q\le n+1$$.
Suppose that the cycles \inlineformula$$Z=j_{\mathrm{ad}}^*\widehat Z$$ and \inlineformula$$W=j_{\mathrm{ad}}^*\widehat W$$ meet properly on \inlineformula$$X$$.
Then the Green product extends to \inlineformula$$\QQ$$-bilinear pairings
$$\widehat Z^p(X)_{\mathrm{int}}\underset{\mathrm{proper}}{\times}\widehat Z^q(X)_{\mathrm{ad}}\longrightarrow\widehat Z^{p+q}(X)_{\mathrm{ad}},\qquad (\widehat Z,\widehat W)\longmapsto\widehat Z\cdot\widehat W,$$
$$\widehat Z^p(X)_{\mathrm{int}}\underset{\mathrm{proper}}{\times}\widehat Z^q(X)_{\mathrm{int}}\longrightarrow\widehat Z^{p+q}(X)_{\mathrm{int}}.$$
In either case \inlineformula$$j_{\mathrm{ad}}^*(\widehat Z\cdot\widehat W)=Z\cdot W$$.
On the fibres over fixed \inlineformula$$Z,W$$ both products are jointly continuous with respect to \inlineformula$$(\|\cdot\|_{\mathrm{int}},\|\cdot\|_\lambda)\to\|\cdot\|_\lambda$$, where \inlineformula$$\lambda=\mathrm{ad}$$ for the first product and \inlineformula$$\lambda=\mathrm{int}$$ for the second.

For the first pairing we put \inlineformula$$\widehat W\cdot\widehat Z:=\widehat Z\cdot\widehat W$$.
The second pairing is commutative and the product of two nef cycles is nef.

For three cycles of total codimension at most \inlineformula$$n+1$$, associativity holds if at least two cycles are integrable and their algebraic cycles meet properly in pairs and as a triple.

Modulo rational equivalence the integrable cycles form a commutative graded \inlineformula$$\QQ$$-algebra, and the adelic Chow groups form a graded module over it.
Both structures extend to \inlineformula$$\RR$$.
The curvature map sends products to compositions.
\end{thm}

Suppose two smooth pairs have the same image in \inlineformula$$\widehat Z^p(X)_{\mathrm{ad}}$$.
By Proposition~\ref{prop:arch continuous cycle sequence} they differ by \inlineformula$$i_*[\eta]$$ with \inlineformula$$[\eta]\in K_s^p(X)$$.
Thus the curvature form depends only on the image if and only if
$$[\eta]\in K_s^p(X)\quad\Longrightarrow\quad dd^c\eta=0.$$

\begin{proposition}\label{prop:arch quotient norm completion}
Let \inlineformula$$1\le p\le n+1$$.
Each class in \inlineformula$$K_s^p(X)$$ has a unique real harmonic representative.
These are precisely the real harmonic \inlineformula$$(p-1,p-1)$$ forms with zero integral over every subvariety of dimension \inlineformula$$p-1$$.

The operator \inlineformula$$dd^c$$ on smooth form classes extends to a map from \inlineformula$$\widehat Z_s^p(X)_{\mathrm{ad}}$$ to the space of real \inlineformula$$(p,p)$$ currents.
The curvature current of an adelic cycle is given by
$$\omega\bigl(i_{*,\mathrm{ad}}v+s(Z)\bigr)=dd^cv+h_Z.$$
For a smooth pair \inlineformula$$\widehat Z=(Z,g)$$, this current is the form \inlineformula$$\delta_Z+dd^cg$$.
For \inlineformula$$p\le n$$, evaluation on any fixed smooth \inlineformula$$(n-p,n-p)$$ form is continuous in the adelic norm.
\end{proposition}

\begin{proof}
For \inlineformula$$p\le n$$ let \inlineformula$$\eta$$ and \inlineformula$$\psi$$ be smooth real forms of bidegrees \inlineformula$$(p-1,p-1)$$ and \inlineformula$$(n-p,n-p)$$, respectively.
By integration by parts and Definition~\ref{def:arch cycle integration norm} in degree \inlineformula$$n+1$$,
$$|\langle dd^c\eta,\psi\rangle|=\left|\int_X\eta\wedge dd^c\psi\right|=\deg_H(X)\,\|[\eta\wedge dd^c\psi]\|_{\mathrm{ad}}.$$
Lemma~\ref{lem:arch fixed curvature estimate} applied to \inlineformula$$dd^c\psi$$ bounds this expression by \inlineformula$$\deg_H(X)C_{X,H,n+1-p,p}\|[\eta]\|_{\mathrm{ad}}\,\|\psi\|_{C^2}$$.
Hence \inlineformula$$dd^c\eta=0$$ if \inlineformula$$[\eta]\in K_s^p(X)$$.
For \inlineformula$$p=n+1$$ this holds since \inlineformula$$\eta$$ has top degree.

Since \inlineformula$$X$$ is compact K\"ahler, every real \inlineformula$$dd^c$$-closed form is congruent to a harmonic form modulo \inlineformula$$\Im\partial+\Im\bar\partial$$ \cite[Theorem~1.2.2(iii)]{GilletSoule1990ArithmeticIntersection}.
To prove uniqueness, suppose that \inlineformula$$h=\partial\alpha+\bar\partial\beta$$ is real and harmonic.
Since \inlineformula$$\star h$$ is closed, Stokes' theorem gives
$$\|h\|_{L^2}^2=\int_X(\partial\alpha+\bar\partial\beta)\wedge\star h=0.$$
The description of \inlineformula$$K_s^p(X)$$ now follows from Definition~\ref{def:arch vertical completion}.

For \inlineformula$$p\le n$$ and \inlineformula$$\Phi_p[\eta_j]\to v$$ in \inlineformula$$\widehat Z_s^p(X)_{\mathrm{ad}}$$, the bound above makes the following limit independent of \inlineformula$$\eta_j$$.
$$\langle dd^cv,\psi\rangle:=\lim_j\langle dd^c\eta_j,\psi\rangle,\qquad |\langle dd^cv,\psi\rangle|\le\deg_H(X)C_{X,H,n+1-p,p}\|v\|_{\mathrm{ad}}\,\|\psi\|_{C^2}.$$
In degree \inlineformula$$n+1$$ put \inlineformula$$dd^cv=0$$.
Since \inlineformula$$\omega(s(Z))=h_Z$$, the formula for smooth pairs is the Green equation in the coordinates of Definition~\ref{def:arch total period norm}.
Continuity follows from the estimate above and Lemma~\ref{lem:arch harmonic lift}.
\end{proof}
For \inlineformula$$\widehat Z\in\widehat Z^p(X)_{\mathrm{int}}$$ with \inlineformula$$1\le p\le n$$, the curvature operator of Definition~\ref{def:arch curvature by star product} determines this current.
Indeed, for any smooth real \inlineformula$$(n-p,n-p)$$ form \inlineformula$$\eta$$, integration by parts as in Proposition~\ref{prop:arch sharp scalar pairing} gives
$$\langle\omega(\widehat Z),\eta\rangle=\int_X\widehat Z*\Phi_{n+1-p}[\eta].$$

Let \inlineformula$$Z\in Z^p(X)$$ and \inlineformula$$W\in Z^q(X)$$, where \inlineformula$$p,q\ge1$$ and \inlineformula$$p+q\le n+1$$.
To estimate the product we shall use a bilinear lift \inlineformula$$\widehat L(Z,W)$$ of the cup product in cohomology.

For \inlineformula$$p+q\le n$$ choose cycles \inlineformula$$P_i,Q_j$$ whose classes form rational bases of the algebraic classes of degrees \inlineformula$$2p,2q$$, respectively.
By Chow's moving lemma we may take each \inlineformula$$Q_j$$ to meet all the \inlineformula$$P_i$$ properly.
Write \inlineformula$$h_Z=\sum_i c_i(Z)h_{P_i}$$ and \inlineformula$$h_W=\sum_j d_j(W)h_{Q_j}$$ as in Lemma~\ref{lem:arch harmonic lift}.
Using the Gillet--Soul\'e product of Section~\ref{subsec:arch GS comparison}, we put
$$\widehat L(Z,W):=\sum_{i,j}c_i(Z)d_j(W)\,s(P_i)\cdot s(Q_j)\in\widehat Z^{p+q}(X).$$
Since the coordinates are \inlineformula$$\QQ$$-linear, \inlineformula$$\widehat L$$ is \inlineformula$$\QQ$$-bilinear.
The formula for the curvature gives \inlineformula$$\omega(\widehat L(Z,W))=\sum_{i,j}c_i(Z)d_j(W)h_{P_i}\wedge h_{Q_j}=h_Z\wedge h_W$$.
Applying the triangle inequality and Lemma~\ref{lem:arch harmonic lift}, we find
$$\|\widehat L(Z,W)\|_{\mathrm{ad}}\le\max_{i,j}\|s(P_i)\cdot s(Q_j)\|_{\mathrm{ad}}\sum_i|c_i(Z)|\sum_j|d_j(W)|\le C\|Z\|\,\|W\|.$$
Both \inlineformula$$\widehat L$$ and \inlineformula$$C$$ may depend on the bases and their representatives.
For \inlineformula$$p+q=n+1$$ we put \inlineformula$$\widehat L(Z,W)=0$$, since \inlineformula$$h_Z\wedge h_W=0$$.

For \inlineformula$$\widehat Z=(u,Z)\in\widehat Z^p(X)_{\mathrm{int}}$$ and \inlineformula$$\widehat W=(v,W)\in\widehat Z^q(X)_{\mathrm{ad}}$$ as in Definition~\ref{def:arch total period norm}, set
$$F(\widehat Z,\widehat W):=\widehat L(Z,W)+i_{*,\mathrm{ad}}\bigl(\omega(\widehat Z)v+h_Wu\bigr).$$

\begin{lemma}\label{thm:arch continuous intersection module}\label{thm:arch integrable star product}
The map \inlineformula$$F$$ is \inlineformula$$\QQ$$-bilinear and sends a pair of nef cycles to a nef cycle.
If \inlineformula$$\widehat W\in\widehat Z^q(X)_\lambda$$ with \inlineformula$$\lambda\in\{\mathrm{ad},\mathrm{int}\}$$, then
\begin{equation}\label{eq:arch inherited kernel estimate}
F(\widehat Z,\widehat W)\in\widehat Z^{p+q}(X)_\lambda,\qquad \|F(\widehat Z,\widehat W)\|_\lambda\le C\|\widehat Z\|_{\mathrm{int}}\|\widehat W\|_\lambda.
\end{equation}
In particular, for \inlineformula$$v\in\widehat Z_s^q(X)_{\mathrm{int}}$$,
$$\widehat Z*v\in\widehat Z_s^{p+q}(X)_{\mathrm{int}},\qquad \|\widehat Z*v\|_{\mathrm{int}}\le C\|\widehat Z\|_{\mathrm{int}}\|v\|_{\mathrm{int}}.$$
\end{lemma}

\begin{proof}
The bilinearity of \inlineformula$$F$$ follows from that of \inlineformula$$\widehat L$$ and the pairing in Proposition~\ref{prop:arch sharp scalar pairing}.
Since \inlineformula$$h_W=\omega(s(W))$$, the same proposition and \eqref{eq:arch harmonic full lifting} give
$$\|\omega(\widehat Z)v\|_{\mathrm{ad}}\le C\|\widehat Z\|_{\mathrm{int}}\|v\|_{\mathrm{ad}},\qquad \|h_Wu\|_{\mathrm{ad}}\le C\|W\|\|u\|_{\mathrm{ad}}.$$
These estimates and the bound for \inlineformula$$\widehat L$$ prove \eqref{eq:arch inherited kernel estimate} when \inlineformula$$\lambda=\mathrm{ad}$$.

To check nefness, consider first two smooth positive pairs.
For \inlineformula$$u=\Phi_p[\eta]$$ and \inlineformula$$v=\Phi_q[\theta]$$ the following pair represents \inlineformula$$F(\widehat Z,\widehat W)$$.
$$\widehat L(Z,W)+i_*[\omega(\widehat Z)\wedge\theta+h_W\wedge\eta].$$
The curvature of this pair is
$$h_Z\wedge h_W+\omega(\widehat Z)\wedge dd^c\theta+h_W\wedge dd^c\eta=\omega(\widehat Z)\wedge\omega(\widehat W).$$
The product of two sums as in Definition~\ref{def:arch full positivity} is again such a sum, so the pair is positive.

If \inlineformula$$\widehat Z,\widehat W$$ are nef, take smooth positive pairs \inlineformula$$\widehat Z_j=(u_j,Z_j)$$ and \inlineformula$$\widehat W_j=(v_j,W_j)$$ converging to them in the adelic norm.
By the proof of Proposition~\ref{prop:arch sharp scalar pairing} the operators \inlineformula$$\omega(\widehat Z_j)$$ are uniformly bounded and tend strongly to \inlineformula$$\omega(\widehat Z)$$.
Thus
$$\omega(\widehat Z_j)v_j-\omega(\widehat Z)v=\omega(\widehat Z_j)(v_j-v)+\bigl(\omega(\widehat Z_j)-\omega(\widehat Z)\bigr)v\longrightarrow0.$$
The estimates for \inlineformula$$\widehat L$$ and \inlineformula$$h_Wu$$ apply to the other two terms.
It follows that \inlineformula$$F(\widehat Z,\widehat W)$$ is a limit of nef cycles, hence nef.

Now write \inlineformula$$\widehat Z=\widehat Z_+-\widehat Z_-$$ and \inlineformula$$\widehat W=\widehat W_+-\widehat W_-$$ as differences of nef cycles.
Each \inlineformula$$F(\widehat Z_\epsilon,\widehat W_\delta)$$ is nef, so we may use the adelic norm on the four terms separately and obtain
$$\|F(\widehat Z,\widehat W)\|_{\mathrm{int}}\le\sum_{\epsilon,\delta=\pm}\|F(\widehat Z_\epsilon,\widehat W_\delta)\|_{\mathrm{ad}}\le C\sum_{\epsilon=\pm}\|\widehat Z_\epsilon\|_{\mathrm{ad}}\sum_{\delta=\pm}\|\widehat W_\delta\|_{\mathrm{ad}}.$$
Taking the infimum over both decompositions proves \eqref{eq:arch inherited kernel estimate} for \inlineformula$$\lambda=\mathrm{int}$$.
For \inlineformula$$\widehat W=i_{*,\mathrm{ad}}v$$ the last assertion follows since \inlineformula$$F(\widehat Z,i_{*,\mathrm{ad}}v)=i_{*,\mathrm{ad}}(\widehat Z*v)$$.
\end{proof}

Even if \inlineformula$$Z$$ meets \inlineformula$$W$$ properly and \inlineformula$$Z_j\to Z$$ in the mass norm, \inlineformula$$Z_j$$ need not meet \inlineformula$$W$$ properly.
We therefore keep \inlineformula$$Z$$ fixed in approximating \inlineformula$$\widehat Z$$.

\begin{lemma}\label{lem:arch approximation fixed cycle}
Let \inlineformula$$\widehat Z\in\widehat Z^p(X)_{\mathrm{int}}$$ and put \inlineformula$$Z=j_{\mathrm{ad}}^*\widehat Z$$.
There are smooth pairs \inlineformula$$\widehat Z_j$$ with \inlineformula$$j^*\widehat Z_j=Z$$ such that
$$\|\widehat Z_j-\widehat Z\|_{\mathrm{ad}}\longrightarrow0,\qquad \sup_j\|\omega(\widehat Z_j)\|_{\mathrm{op}}<\infty\quad\text{in each degree }1\le k\le n+1-p.$$
More generally, consider any sequence of smooth pairs over \inlineformula$$Z$$ converging to \inlineformula$$\widehat Z$$ in the adelic norm.
If their curvature operators are uniformly bounded in degree \inlineformula$$k$$, then
$$\omega(\widehat Z_j)v_\ell\longrightarrow\omega(\widehat Z)v\qquad(j,\ell\to\infty)$$
whenever \inlineformula$$v_\ell\to v$$ in \inlineformula$$\widehat Z_s^k(X)_{\mathrm{ad}}$$.
\end{lemma}

\begin{proof}
Choose a nef decomposition of \inlineformula$$\widehat Z$$ and approximate its two terms by smooth positive pairs.
Their differences \inlineformula$$\widehat M_j$$ satisfy \inlineformula$$\widehat M_j\to\widehat Z$$ in the adelic norm and \inlineformula$$\sup_j\|\widehat M_j\|_{\mathrm{int}}<\infty$$, since the two norms agree on positive pairs.
Put \inlineformula$$Z_j=j^*\widehat M_j$$.
Since \inlineformula$$j^*\circ s=\id$$, we can correct the algebraic cycle by the harmonic section,
$$\widehat Z_j:=\widehat M_j+s(Z-Z_j),\qquad j^*\widehat Z_j=Z_j+(Z-Z_j)=Z.$$
By \eqref{eq:arch harmonic full lifting} and \eqref{eq:arch total period norm},
$$\|s(Z-Z_j)\|_{\mathrm{int}}\le C_p\|Z-Z_j\|\le C_p\|\widehat M_j-\widehat Z\|_{\mathrm{ad}}\longrightarrow0.$$
Thus \inlineformula$$\widehat Z_j\to\widehat Z$$ in the adelic norm, while \inlineformula$$\sup_j\|\widehat Z_j\|_{\mathrm{int}}<\infty$$ gives the required uniform bound by Proposition~\ref{prop:arch sharp scalar pairing}.

For any sequence \inlineformula$$\widehat Z_j=(u_j,Z)$$ as in the second assertion, write \inlineformula$$\widehat Z=(u,Z)$$.
Then \inlineformula$$u_j\to u$$.
As the algebraic cycle is fixed, the harmonic terms cancel.
For a smooth real \inlineformula$$(k-1,k-1)$$ form \inlineformula$$\eta$$ we have, as in Proposition~\ref{prop:arch sharp scalar pairing},
$$\bigl(\omega(\widehat Z_j)-\omega(\widehat Z)\bigr)\Phi_k[\eta]=(dd^c\eta)(u_j-u)\longrightarrow0$$
by Lemma~\ref{lem:arch fixed curvature estimate}.
Since \inlineformula$$\Im\Phi_k$$ is dense, the uniform bound implies strong convergence.
For \inlineformula$$v_\ell\to v$$ we also have
$$\|\omega(\widehat Z_j)(v_\ell-v)\|_{\mathrm{ad}}\le\sup_m\|\omega(\widehat Z_m)\|_{\mathrm{op}}\,\|v_\ell-v\|_{\mathrm{ad}}\longrightarrow0.$$
\end{proof}

\Needspace{10\baselineskip}
For fixed \inlineformula$$Z,W$$, changing either Green current adds only a vertical term by \eqref{eq:arch inserted form products}.

\begin{lemma}\label{lem:global arch total product}
Suppose that \inlineformula$$Z$$ and \inlineformula$$W$$ meet properly.
Choose smooth lifts \inlineformula$$\widehat Z_0,\widehat W_0$$ of these cycles and write
$$\widehat Z=\widehat Z_0+i_{*,\mathrm{ad}}u'\in\widehat Z^p(X)_{\mathrm{int}},\qquad \widehat W=\widehat W_0+i_{*,\mathrm{ad}}v'\in\widehat Z^q(X)_{\mathrm{ad}}.$$
The formula
\begin{equation}\label{eq:arch integrable times adelic}
\widehat Z\cdot\widehat W:=\widehat Z_0\cdot\widehat W_0+i_{*,\mathrm{ad}}\bigl(\omega(\widehat Z)v'+\omega(\widehat W_0)u'\bigr)
\end{equation}
defines a \inlineformula$$\QQ$$-bilinear extension of the Gillet--Soul\'e product over \inlineformula$$Z\cdot W$$.
The product is commutative when both factors are integrable.

Let \inlineformula$$\widehat Z_j,\widehat W_\ell$$ be smooth pairs over \inlineformula$$Z,W$$ converging to \inlineformula$$\widehat Z,\widehat W$$ in the adelic norm.
If the operators \inlineformula$$\omega(\widehat Z_j)$$ are uniformly bounded in degree \inlineformula$$q$$, then
$$\widehat Z_j\cdot\widehat W_\ell\longrightarrow\widehat Z\cdot\widehat W\qquad\text{in }\widehat Z^{p+q}(X)_{\mathrm{ad}}\quad(j,\ell\to\infty).$$
\end{lemma}

\begin{proof}
For the first factor we use Lemma~\ref{lem:arch approximation fixed cycle}.
For the second, density suffices to choose \inlineformula$$\widehat W_\ell=\widehat W_0+i_*[\theta_\ell]$$ with \inlineformula$$\Phi_q[\theta_\ell]\to v'$$.
For any two sequences satisfying the hypotheses, write
$$\widehat Z_j=\widehat Z_0+i_{*,\mathrm{ad}}u_j,\qquad \widehat W_\ell=\widehat W_0+i_{*,\mathrm{ad}}v_\ell.$$
By \eqref{eq:arch total period norm} we have \inlineformula$$u_j\to u'$$ and \inlineformula$$v_\ell\to v'$$.
Varying first the Green current of the first cycle and then that of the second, we have by \cite[Remark~2.1.3(ii) and Corollaries~2.2.9--2.2.11]{GilletSoule1990ArithmeticIntersection}
$$\widehat Z_j\cdot\widehat W_\ell=\widehat Z_0\cdot\widehat W_0+i_{*,\mathrm{ad}}\bigl(\omega(\widehat Z_j)v_\ell+\omega(\widehat W_0)u_j\bigr).$$
By Lemma~\ref{lem:arch approximation fixed cycle} and Definition~\ref{def:arch vertical star product} the right hand side tends to \eqref{eq:arch integrable times adelic} independently of the two sequences.
On the left, the products \inlineformula$$\widehat Z_j\cdot\widehat W_\ell$$ do not involve the lifts \inlineformula$$\widehat Z_0,\widehat W_0$$.
The limit is therefore independent of these lifts as well.

Projecting \eqref{eq:arch integrable times adelic} to algebraic cycles gives \inlineformula$$j_{\mathrm{ad}}^*(\widehat Z\cdot\widehat W)=Z\cdot W$$.
For smooth pairs take constant sequences to recover the Gillet--Soul\'e product.
Choosing the linear section \inlineformula$$s$$ for both lifts gives bilinearity.
If both cycles are integrable, we can apply Lemma~\ref{lem:arch approximation fixed cycle} to both.
Taking limits in \inlineformula$$\widehat Z_j\cdot\widehat W_j=\widehat W_j\cdot\widehat Z_j$$ proves commutativity.
\end{proof}

\begin{lemma}\label{lem:arch closure under proper products}
The product of Lemma~\ref{lem:global arch total product} is nef if both factors are nef, and integrable if both are integrable.
For fixed \inlineformula$$Z,W$$ the product is jointly continuous for
$$(\|\cdot\|_{\mathrm{int}},\|\cdot\|_\lambda)\longrightarrow\|\cdot\|_\lambda,\qquad\lambda\in\{\mathrm{ad},\mathrm{int}\}.$$
\end{lemma}

\begin{proof}
Taking \inlineformula$$s(Z),s(W)$$ as lifts in \eqref{eq:arch integrable times adelic}, we obtain
$$\widehat Z\cdot\widehat W=F(\widehat Z,\widehat W)+\bigl(s(Z)\cdot s(W)-\widehat L(Z,W)\bigr).$$
For fixed \inlineformula$$s$$ the only term of \inlineformula$$F$$ depending on the bases or their representatives is \inlineformula$$\widehat L(Z,W)$$.
The two occurrences of this term cancel in \inlineformula$$\widehat Z^{p+q}(X)_{\mathrm{ad}}$$.

The two pairs in parentheses have the same curvature \inlineformula$$h_Z\wedge h_W$$.
Their difference and its negative are therefore nef by Definition~\ref{def:arch full positivity}.
Lemma~\ref{thm:arch continuous intersection module} gives the first two assertions.
For fixed \inlineformula$$Z,W$$ the correction is constant, so \eqref{eq:arch inherited kernel estimate} gives joint continuity.
\end{proof}

\Needspace{12\baselineskip}
Choose smooth lifts \inlineformula$$\widehat Z_0,\widehat W_0$$ of properly intersecting cycles \inlineformula$$Z,W$$.
For \inlineformula$$v\in\widehat Z_s^q(X)_{\mathrm{int}}$$, formula~\eqref{eq:arch integrable times adelic} becomes
\begin{equation}\label{eq:arch smooth total intersection}
\widehat Z_0\cdot\bigl(\widehat W_0+i_{*,\mathrm{ad}}v\bigr)=\widehat Z_0\cdot\widehat W_0+i_{*,\mathrm{ad}}\omega(\widehat Z_0)v.
\end{equation}
The following diagram therefore commutes.
On the right we take the fibres in the integrable spaces of codimensions \inlineformula$$q,p+q$$.
$$
\begin{array}{c@{\quad}c@{\quad}c}
\widehat Z_s^q(X)_{\mathrm{int}}
&\xrightarrow{\quad v\mapsto \widehat W_0+i_{*,\mathrm{ad}}v\quad}&
(j_{\mathrm{ad}}^*)^{-1}(W)\\[3pt]
\Big\downarrow\rlap{\ensuremath{\scriptstyle\,\omega(\widehat Z_0)}}
&&\Big\downarrow\rlap{\ensuremath{\scriptstyle\,\widehat Z_0\cdot(-)}}\\[3pt]
\widehat Z_s^{p+q}(X)_{\mathrm{int}}
&\xrightarrow{\quad u\mapsto \widehat Z_0\cdot\widehat W_0+i_{*,\mathrm{ad}}u\quad}&
(j_{\mathrm{ad}}^*)^{-1}(Z\cdot W).
\end{array}
$$

\phantomsection\label{proof:arch total intersection}
\begin{proof}[Proof of Theorem~\ref{prop:arch positivity proper product}]
The two pairings and their continuity follow from Lemmas~\ref{lem:global arch total product} and~\ref{lem:arch closure under proper products}.

\emph{Associativity.}
Let \inlineformula$$Z,W,U$$ be cycles of codimensions \inlineformula$$p,q,r\ge1$$ with \inlineformula$$p+q+r\le n+1$$.
Suppose they meet properly in pairs and as a triple.
Then \inlineformula$$Z\cdot W$$ meets \inlineformula$$U$$ properly, and \inlineformula$$Z$$ meets \inlineformula$$W\cdot U$$ properly.
Moreover, by \cite[Lemma~43.20.1]{StacksProject},
$$(Z\cdot W)\cdot U=Z\cdot(W\cdot U)\qquad\text{in } Z^{p+q+r}(X).$$

Let \inlineformula$$\widehat Z,\widehat W$$ be integrable lifts and \inlineformula$$\widehat U$$ any adelic lift.
Choose \inlineformula$$\widehat Z_j,\widehat W_j$$ as in Lemma~\ref{lem:arch approximation fixed cycle}.
For the third factor take smooth pairs \inlineformula$$\widehat U_j$$ over \inlineformula$$U$$ converging to \inlineformula$$\widehat U$$ in the adelic norm.

By Lemmas~\ref{lem:global arch total product} and~\ref{lem:arch closure under proper products}, the products \inlineformula$$\widehat Z_j\cdot\widehat W_j$$ lie over \inlineformula$$Z\cdot W$$ and converge to the integrable cycle \inlineformula$$\widehat Z\cdot\widehat W$$.
A second application of Lemma~\ref{lem:global arch total product} requires a uniform bound for the curvature operators of these products in degree \inlineformula$$r$$.
For smooth pairs the curvature of the product is the wedge product of their curvatures.
Definition~\ref{def:arch vertical star product} and density therefore give
$$\omega(\widehat Z_j\cdot\widehat W_j)t=\omega(\widehat Z_j)\bigl(\omega(\widehat W_j)t\bigr),\qquad t\in\widehat Z_s^r(X)_{\mathrm{ad}}.$$
Lemma~\ref{lem:arch approximation fixed cycle} bounds the two operators on the right uniformly in degrees \inlineformula$$q+r$$ and \inlineformula$$r$$, respectively.
Thus we can pass to the limit in \inlineformula$$(\widehat Z_j\cdot\widehat W_j)\cdot\widehat U_j$$.

On the other hand, Lemma~\ref{lem:global arch total product} gives \inlineformula$$\widehat W_j\cdot\widehat U_j\to\widehat W\cdot\widehat U$$ over \inlineformula$$W\cdot U$$.
The uniform bound on \inlineformula$$\omega(\widehat Z_j)$$ in degree \inlineformula$$q+r$$ allows us to apply the lemma to \inlineformula$$\widehat Z_j\cdot(\widehat W_j\cdot\widehat U_j)$$.
Passing to the limit in the associativity formula for Green products~\cite[Theorem~2.2.14]{GilletSoule1990ArithmeticIntersection} gives
$$(\widehat Z\cdot\widehat W)\cdot\widehat U=\widehat Z\cdot(\widehat W\cdot\widehat U).$$
Interchanging \inlineformula$$\widehat Z$$ and \inlineformula$$\widehat W$$ gives the remaining equality.
Taking \inlineformula$$\widehat U=i_{*,\mathrm{ad}}v$$ and the zero lift of \inlineformula$$U=0$$ in \eqref{eq:arch integrable times adelic}, we obtain by injectivity of \inlineformula$$i_{*,\mathrm{ad}}$$
$$\omega(\widehat Z\cdot\widehat W)v=\omega(\widehat Z)\bigl(\omega(\widehat W)v\bigr),\qquad v\in\widehat Z_s^r(X)_{\mathrm{ad}}.$$

\emph{Rational equivalence.}
Let \inlineformula$$\mathbf f=\sum_i a_i(D_i,f_i)$$ be a rational \inlineformula$$K_1$$-chain.
Here \inlineformula$$D_i\subseteq X$$ is integral of codimension \inlineformula$$p-1$$, \inlineformula$$f_i\in K(D_i)^\times$$ and \inlineformula$$a_i\in\QQ$$.
Put
$$\widehat R:=\widehat{\div}(\mathbf f)=\sum_i a_i\widehat{\div}_{D_i}(f_i)\in\widehat R^p(X).$$
Let \inlineformula$$\widehat W\in\widehat Z^q(X)_{\mathrm{ad}}$$ and suppose that \inlineformula$$\div(\mathbf f)=\sum_i a_i\div_{D_i}(f_i)$$ meets \inlineformula$$W=j_{\mathrm{ad}}^*\widehat W$$ properly.
We require proper intersection only for the total divisor of \inlineformula$$\mathbf f$$.
Choose a smooth lift \inlineformula$$\widehat W_0$$ of \inlineformula$$W$$.
Since \inlineformula$$\omega(\widehat R)=0$$, it follows from \eqref{eq:arch integrable times adelic} that
$$\widehat R\cdot\widehat W=\widehat R\cdot\widehat W_0\in\widehat R^{p+q}(X).$$
Indeed, after clearing denominators in \inlineformula$$\mathbf f$$ and \inlineformula$$W$$ we apply \cite[\S4.6 and Proposition~4.7]{Gubler2002Moving} to \inlineformula$$X/\BC$$.
The resulting principal pair has the same Green class as \inlineformula$$\widehat R\cdot\widehat W_0$$.
Since both curvatures vanish, applying \inlineformula$$dd^c$$ to this class shows that the principal pair has divisor \inlineformula$$\div(\mathbf f)\cdot W$$.
Since the product is symmetric, the same conclusion holds for a principal relation in the second factor.

\phantomsection\label{proof:arch common moving representative}
Now let \inlineformula$$(\widehat Z,\widehat W)$$ and \inlineformula$$(\widehat Z',\widehat W')$$ represent the same two Chow classes, and suppose that both pairs are in proper position.
By Chow's moving lemma we may replace \inlineformula$$W$$ by a rationally equivalent cycle meeting \inlineformula$$Z$$ and \inlineformula$$Z'$$ properly.
Lifting this rational equivalence by \eqref{eq:arch principal cycle} gives another representative \inlineformula$$\widehat W''$$ of the second class.
Changing one factor at a time, we obtain modulo \inlineformula$$\widehat R^{p+q}(X)$$
$$\widehat Z\cdot\widehat W\equiv\widehat Z\cdot\widehat W''\equiv\widehat Z'\cdot\widehat W''\equiv\widehat Z'\cdot\widehat W'.$$
For bilinearity we move one cycle to meet every summand of the other properly.
For associativity we first put two cycles in proper position.
We then move the third to meet properly all components of the first two and of the intersection of their supports.
The associativity already proved for cycles gives the algebra and module laws, which are preserved by extension of scalars to \inlineformula$$\RR$$.
\end{proof}

\subsection{Vertical products and real places}\label{subsec:arch real places}

Even for vertical cycles we cannot replace the decomposition norm in \eqref{eq:arch sharp local pairing} by the adelic norm.

\begin{example}
Let \inlineformula$$X=\BC/(2\pi\BZ+2\pi i\BZ)$$ be polarized by the origin, with \inlineformula$$\kappa=dx\wedge dy/(4\pi^2)$$ of integral one.
For \inlineformula$$j\ge1$$ put
$$f_j(x+iy)=\frac{\sin(jx)}{j},\qquad v_j=\Phi_1[f_j],\qquad \widehat Z_j=i_{*,\mathrm{ad}}v_j.$$
With the normalization of Section~\ref{subsec:arch GS comparison}, the curvature of \inlineformula$$(0,f_j)$$ is
$$dd^cf_j=-\frac{j}{4\pi}\sin(jx)\,dx\wedge dy=-\pi j\sin(jx)\,\kappa.$$
Proposition~\ref{lem:arch full kernel completion} shows that \inlineformula$$\widehat Z_j$$ is integrable, and \eqref{eq:arch total period norm} gives \inlineformula$$\|\widehat Z_j\|_{\mathrm{ad}}=\|v_j\|_{\mathrm{ad}}=\|f_j\|_\infty=1/j$$.
On the other hand, by Definition~\ref{def:arch vertical star product},
$$\langle\widehat Z_j,v_j\rangle=\int_X f_j\,dd^cf_j=-\frac{1}{4\pi}\int_{[0,2\pi]^2}\sin^2(jx)\,dx\,dy=-\frac{\pi}{2}.$$
Both cycles tend to zero in the adelic norm, whereas their pairing is constant and nonzero.
For the decomposition norm, \eqref{eq:arch sharp local pairing} gives
$$\|\widehat Z_j\|_{\mathrm{int}}\ge\frac{|\langle\widehat Z_j,v_j\rangle|}{\|v_j\|_{\mathrm{ad}}}=\frac{\pi j}{2}\longrightarrow\infty.$$
\end{example}

Let \inlineformula$$\widehat Z,\widehat W$$ be integrable of codimensions \inlineformula$$p,q\ge1$$ and take \inlineformula$$r\ge1$$ with \inlineformula$$p+q+r\le n+1$$.
By Theorem~\ref{prop:arch positivity proper product} their curvature operators commute since their Chow classes commute.
Thus even if the two cycles do not meet properly we have
\begin{equation}\label{eq:arch iterated star product}
\widehat Z*(\widehat W*v)=\widehat W*(\widehat Z*v),\qquad v\in\widehat Z_s^r(X)_{\mathrm{ad}}.
\end{equation}
The two intermediate products are of codimensions \inlineformula$$q+r$$ and \inlineformula$$p+r$$, respectively.
By Lemma~\ref{thm:arch integrable star product} they are integrable whenever \inlineformula$$v$$ is integrable.

At a real place we take the invariant cycles under signed conjugation on the complex fibre.
Let \inlineformula$$F_\infty$$ be complex conjugation and put
$$J\eta=(-1)^r F_\infty^*\eta,\qquad JW=\overline W,$$
where \inlineformula$$\eta$$ is a form or current of bidegree \inlineformula$$(r,r)$$ and \inlineformula$$W$$ is an algebraic cycle \cite{GilletSoule1990ArithmeticIntersection}.

Recall from Section~\ref{subsec:arch cycle completion} that \inlineformula$$J\kappa=\kappa$$.
On an \inlineformula$$r$$-dimensional subvariety \inlineformula$$W$$ the sign of conjugation on orientations is \inlineformula$$(-1)^r$$.
Thus for any smooth \inlineformula$$(r,r)$$ form \inlineformula$$\eta$$ we have
\begin{equation}\label{eq:integral under signed conjugation}
\int_WJ\eta=\int_{JW}\eta,\qquad \deg_H(JW)=\deg_H(W).
\end{equation}
It follows that \inlineformula$$J$$ preserves the mass norm, the integration seminorm and its kernel, and acts isometrically on \inlineformula$$\widehat Z_s^p(X)_{\mathrm{ad}}$$.
For an invariant class it suffices to integrate over invariant cycles, since replacing \inlineformula$$W$$ by \inlineformula$$(W+JW)/2$$ in \eqref{eq:arch cycle integration norm} leaves the quotient unchanged.

Since \inlineformula$$Jdd^c=dd^cJ$$ and \inlineformula$$J\delta_Z=\delta_{JZ}$$, the pair \inlineformula$$J(Z,g)=(JZ,Jg)$$ satisfies the Green equation.
Both \inlineformula$$i_*$$ and \inlineformula$$\Phi_p$$ commute with \inlineformula$$J$$, so conjugation acts on the pushout.
With the equivariant section of Definition~\ref{def:arch total period norm} this action is given by \inlineformula$$J(u,Z)=(Ju,JZ)$$, an isometry for \eqref{eq:arch total period norm}.

Quotient metrics are preserved by conjugation.
Thus \inlineformula$$J$$ carries the Chern forms to those of the conjugate bundles, and \inlineformula$$J$$ preserves positive pairs and nef cycles.
By averaging, an invariant vertical class can be approximated by invariant smooth classes and an invariant nef cycle by invariant positive pairs.

The same averaging applies to nef decompositions.
Indeed, for an invariant cycle \inlineformula$$\widehat Z=\widehat Z_+-\widehat Z_-$$ with nef summands, we have
$$\widehat Z=\tfrac12(\widehat Z_++J\widehat Z_+)-\tfrac12(\widehat Z_-+J\widehat Z_-).$$
Since \inlineformula$$J$$ is an isometry, the adelic norm of neither term increases.
Hence in computing \inlineformula$$\|\widehat Z\|_{\mathrm{int}}$$ we may use only invariant decompositions.
Applying the projector \inlineformula$$(1+J)/2$$ to \eqref{eq:arch period pushout exact sequence} and to the exact sequence of Proposition~\ref{lem:arch full kernel completion} preserves exactness.
The invariant vertical kernel is complete as a closed subspace of the integrable vertical kernel.

Signed conjugation commutes with the wedge product and with the Green product of smooth pairs.
Taking strong limits in Proposition~\ref{prop:arch sharp scalar pairing} and using \eqref{eq:arch integrable times adelic} for cycles meeting properly, we have
$$J(\widehat Z*v)=(J\widehat Z)*(Jv),\qquad J(\widehat Z\cdot\widehat W)=(J\widehat Z)\cdot(J\widehat W).$$
Moreover, \inlineformula$$J\widehat{\div}_D(f)=\widehat{\div}_{JD}(\bar f)$$.
Exactness on taking invariants identifies the invariant Chow group with the invariant cycles modulo invariant principal relations.
We thus have both products and the curvature map at a real place, with Lemma~\ref{thm:arch integrable star product} and \eqref{eq:arch iterated star product} valid in the same degrees.

With \inlineformula$$W=X$$ in \eqref{eq:integral under signed conjugation} we have \inlineformula$$\int_XJw=\int_Xw$$, first for smooth classes of top degree and then by continuity of \inlineformula$$J$$ and integration on the completion.
To attain equality in \eqref{eq:arch sharp local pairing}, it suffices in the proof of Proposition~\ref{prop:arch sharp scalar pairing} to replace \inlineformula$$P_p$$ by \inlineformula$$(P_p+JP_p)/2$$.
The degree and the harmonic representative \inlineformula$$\kappa^p$$ are unchanged, and \inlineformula$$\Phi_q[\kappa^{q-1}]$$ is invariant.
If conjugation permutes the components, we sum over each orbit.

Our local pairing uses the integral over the whole complex fibre.
For a number field \inlineformula$$K$$ and classes of top degree with \inlineformula$$Jw_\sigma=w_{\bar\sigma}$$, the contribution at infinity to the Gillet--Soul\'e arithmetic degree is
$$\frac12\sum_{\sigma:K\hookrightarrow\BC}\int_{X_\sigma}w_\sigma$$
by \cite[\S3.4.3 and Theorem~3.6.1(ii)]{GilletSoule1990ArithmeticIntersection}.
By \eqref{eq:integral under signed conjugation} the two integrals at a complex place are equal.
Thus a complex place contributes the full local pairing, and a real place contributes half of it.

\section{Non-archimedean theory}\label{chap:nonarchimedean theory}

In Section~\ref{sec:archimedean theory} two lifts of an algebraic cycle differ by a class of forms.
At a finite place two lifts of a cycle on the generic fibre differ by a vertical cycle.
We pair this cycle with horizontal closures of complementary dimension.
By Lemma~\ref{lem:model change pairing} the intersection number is unchanged if we pull back the vertical class and take the horizontal closure on the new model.
We use these pairings to complete the direct limit of vertical groups.
Theorem~\ref{prop:integrable intersection with fixed generic cycles} is the analogue of Theorem~\ref{prop:arch positivity proper product} at a finite place.

\subsection{Model intersection theory}\label{sec:setting}

Let \inlineformula$$R$$ be an excellent discrete valuation ring, \inlineformula$$K$$ its fraction field and \inlineformula$$k$$ its residue field.
Let \inlineformula$$\eta$$ and \inlineformula$$s$$ be the generic and closed points of \inlineformula$$\Spec R$$, respectively.
Let \inlineformula$$X$$ be a smooth projective integral variety of dimension \inlineformula$$n$$ over \inlineformula$$K$$.
By a model of \inlineformula$$X$$ we mean a flat projective integral \inlineformula$$R$$-scheme \inlineformula$$\CX$$ together with an identification \inlineformula$$\CX_\eta\simeq X$$.
In particular, \inlineformula$$\dim\CX=n+1$$.
The morphisms of models are the \inlineformula$$R$$-morphisms restricting to the identity on \inlineformula$$X$$.

In~\cite{BlochGilletSoule1995,GilletSoule2000DirectImages} the reduced special fibre of each regular model is a normal crossings divisor.

We assume that every model \inlineformula$$\CX$$ admits a regular model \inlineformula$$\CX'$$ with a projective birational morphism \inlineformula$$\CX'\to\CX$$ inducing the identity on \inlineformula$$X$$.
Fix a strictly semistable regular model \inlineformula$$\CX_0$$.
Then \inlineformula$$(\CX_0)_s$$ is reduced, its components are smooth over \inlineformula$$k$$ and every nonempty intersection of distinct components is smooth of the expected dimension.
For a regular model \inlineformula$$\CX$$, we denote the inclusions of the special and generic fibres by \inlineformula$$i:\CX_s\hookrightarrow\CX$$ and \inlineformula$$j:X\hookrightarrow\CX$$, respectively.

Throughout Section~\ref{chap:nonarchimedean theory}, we fix an ample line bundle \inlineformula$$H\in\Pic(X)$$ and a relatively ample line bundle \inlineformula$$\CH\in\Pic(\CX_0)$$, together with an isomorphism \inlineformula$$\CH_\eta\simeq H^{\otimes e}$$ for some integer \inlineformula$$e>0$$.
All cycles, Chow groups and operational Chow groups have rational coefficients.

We denote by \inlineformula$$Z_p(Y)$$ the group of cycles of dimension \inlineformula$$p$$ on \inlineformula$$Y$$ and by \inlineformula$$\Ch_p(Y)$$ its quotient modulo rational equivalence.
An element of the operational Chow group \inlineformula$$\Ch^q(Y)$$ acts on \inlineformula$$\Ch_*(T)$$ for every separated scheme \inlineformula$$T$$ of finite type over \inlineformula$$Y$$ \cite{Fulton1998IntersectionTheory}.
The action lowers dimension by \inlineformula$$q$$ and commutes with proper pushforward, flat pullback and refined Gysin pullback.
For a regular model \inlineformula$$\CX$$, evaluation on \inlineformula$$[\CX]$$ and \inlineformula$$[X]$$ gives the isomorphisms
\begin{equation}\label{eq:cycle dimension and codimension}
\Ch^q(\CX)\simeq\Ch_{n+1-q}(\CX),\qquad \Ch^q(X)\simeq\Ch_{n-q}(X).
\end{equation}
We give the proof of \eqref{eq:cycle dimension and codimension} for any regular model (cf.~\cite{GilletSoule2000DirectImages}).
Let \inlineformula$$Y$$ be either \inlineformula$$\CX$$ or \inlineformula$$X$$.
Since \inlineformula$$Y$$ is regular and projective over an affine base of dimension at most one, surjectivity follows from the rational Chern character \cite[Lemma~42.58.1]{StacksProject}.

For injectivity, suppose that \inlineformula$$c\in\Ch^q(Y)$$ satisfies \inlineformula$$c\cap[Y]=0$$.
It suffices to show that \inlineformula$$c|_T\cap[T]=0$$ for every integral scheme \inlineformula$$T$$ separated and of finite type over \inlineformula$$Y$$.
By Chow's lemma \cite[Lemma~30.18.1]{StacksProject}, \inlineformula$$T$$ admits a proper birational modification quasi-projective over \inlineformula$$Y$$.
Using proper pushforward, we may therefore assume that \inlineformula$$T$$ is closed in an open subscheme \inlineformula$$U\subseteq\BP^N_Y$$.
Since \inlineformula$$U\to Y$$ is flat, pulling back \inlineformula$$c\cap[Y]=0$$ gives \inlineformula$$c|_U\cap[U]=0$$.

Since \inlineformula$$U$$ is regular and quasi-compact, there is a rational localized Chern character \inlineformula$$b$$ with support in \inlineformula$$T$$ such that \inlineformula$$b\cap[U]=[T]$$ \cite[Proposition~42.57.1]{StacksProject}.
By \cite[Definition~42.50.3 and Lemma~42.52.2]{StacksProject},
$$c|_T\cap[T]=b\cap(c|_U\cap[U])=0.$$
By \eqref{eq:cycle dimension and codimension}, the localization sequence for \inlineformula$$\CX_s$$ takes the form
\begin{equation}\label{eq:Chow localization sequence}
\Ch_p(\CX_s)\xrightarrow{i_*}\Ch^{n+1-p}(\CX)\xrightarrow{j^*}\Ch^{n+1-p}(X)\longrightarrow0.
\end{equation}
Since a horizontal integral subscheme of dimension \inlineformula$$p$$ has generic fibre of dimension \inlineformula$$p-1$$, restriction preserves codimension.

To retain the cycle on \inlineformula$$X$$, we impose rational equivalence only on the special fibre \inlineformula$$\CX_s$$.
Let \inlineformula$$Z^q(X)$$ be the free \inlineformula$$\QQ$$-vector space on integral closed subschemes of codimension \inlineformula$$q$$ in \inlineformula$$X$$.
We define \inlineformula$$Z^q(\CX)$$ as the quotient of the free \inlineformula$$\QQ$$-vector space on integral closed subschemes of codimension \inlineformula$$q$$ in \inlineformula$$\CX$$ by the relations
$$i_*\div_B(f)=0,\qquad B\subseteq\CX_s\text{ integral and closed},\quad\dim B=n+2-q,\quad f\in K(B)^\times.$$
Here \inlineformula$$K(B)$$ denotes the function field of \inlineformula$$B$$.
We regard \inlineformula$$\div_B(f)$$ as a cycle of dimension \inlineformula$$n+1-q$$ on \inlineformula$$\CX_s$$.

Thus \inlineformula$$i_*$$ induces an injection of \inlineformula$$\Ch_{n+1-q}(\CX_s)$$ into \inlineformula$$Z^q(\CX)$$ with image
$$Z_s^q(\CX):=i_*\Ch_{n+1-q}(\CX_s)\subseteq Z^q(\CX).$$
Restriction to \inlineformula$$X$$ gives the exact sequence
\begin{equation}\label{eq:model cycle sequence}
0\longrightarrow Z_s^q(\CX)\incl Z^q(\CX)\xrightarrow{j^*}Z^q(X)\longrightarrow0.
\end{equation}
Indeed, the kernel consists of vertical cycles.
Taking the Zariski closure of each component of \inlineformula$$w$$ defines a section \inlineformula$$w\mapsto\ol w$$ of \inlineformula$$j^*$$.
Thus
$$\ker j^*=Z_s^q(\CX),\qquad j^*\ol w=w\quad\bigl(w\in Z^q(X)\bigr).$$
In terms of dimension, we have
$$i_*:\Ch_p(\CX_s)\xrightarrow{\sim}Z_s^{n+1-p}(\CX).$$

Restricting operational classes to \inlineformula$$\CX_s$$, we obtain
\begin{equation}\label{eq:operational action on special fibre}
\Ch^*(\CX)\xrightarrow{i^*}\Ch^*(\CX_s)\longrightarrow\End_{\QQ}\bigl(\Ch_*(\CX_s)\bigr).
\end{equation}
For \inlineformula$$x\in\Ch^q(\CX)$$ and \inlineformula$$z\in\Ch_p(\CX_s)$$ we write
\begin{equation}\label{eq:Chow action grading}
x\cdot z:=(i^*x)\cap z\in\Ch_{p-q}(\CX_s).
\end{equation}
The product \eqref{eq:Chow action grading} agrees with the intersection product with supports defined in \cite[\S4.1.1]{GilletSoule1990ArithmeticIntersection}.
For \inlineformula$$x=c_1(L)$$ and \inlineformula$$z=[V]$$, take a rational section of \inlineformula$$L$$ generating the stalk at the generic point of \inlineformula$$V$$.
Its divisor meets \inlineformula$$V$$ properly.
Both products are then the class of the divisor of the restricted section on \inlineformula$$V$$.

For general \inlineformula$$x$$, use \eqref{eq:cycle dimension and codimension} and \cite[Lemma~42.58.1]{StacksProject} to write the class as a polynomial in Chern classes.
On successive flag bundles the vector bundles have filtrations with line bundle quotients, so the preceding case applies.
Both products commute with flat pullback, and the pullback on the special fibre is injective by the projective bundle formula \cite[Lemma~42.36.1]{StacksProject}.

For \inlineformula$$w\in Z^q(\CX)$$ let \inlineformula$$[w]\in\Ch^q(\CX)$$ be its ordinary Chow class and put \inlineformula$$z\cdot w=(i^*[w])\cap z$$.
If \inlineformula$$p=q$$, we have a zero cycle class on \inlineformula$$\CX_s$$.
Taking its degree over \inlineformula$$k$$, we get
\begin{equation}\label{eq:pairing on model}
\Ch_p(\CX_s)\times Z^p(\CX)\longrightarrow\QQ,\qquad(z,w)\longmapsto(z\cdot w)_{\CX}:=\deg_k\bigl((i^*[w])\cap z\bigr).
\end{equation}
For vertical cycles the symmetry of the intersection product with supports reads
\begin{equation}\label{eq:symmetry of vertical supported products}
(i^*[i_*z'])\cap z=(i^*[i_*z])\cap z',\qquad z,z'\in\Ch_*(\CX_s).
\end{equation}
Here \inlineformula$$[i_*z]$$ denotes the ordinary Chow class on \inlineformula$$\CX$$.
We regard the values of \eqref{eq:pairing on model} as real numbers when defining the norms.

As in Section~\ref{sec:archimedean theory}, we denote by \inlineformula$$\delta_Z$$ the current associated to \inlineformula$$Z\in Z^q(X)$$ (cf.~\cite{GilletSoule2000DirectImages}).
On a regular model \inlineformula$$\CX$$, its component and its action on \inlineformula$$z\in\Ch_p(\CX_s)$$ are given by
$$(\delta_Z)_\CX:=i^*[\ol Z]\in\Ch^q(\CX_s),\qquad z\cdot\ol Z=(\delta_Z)_\CX\cap z\in\Ch_{p-q}(\CX_s).$$
Suppose \inlineformula$$p=q$$ and let \inlineformula$$\pi:\CX'\to\CX$$ be a morphism of regular models with restriction \inlineformula$$\pi_s:\CX'_s\to\CX_s$$ to the special fibres.
By \eqref{eq:model change supported pairing}, proved in Section~\ref{sec:pullback and limits}, the refined Gysin pullback \inlineformula$$\pi_s^!$$ satisfies
$$\pi_{s,*}\bigl((\delta_Z)_{\CX'}\cap\pi_s^!z\bigr)=(\delta_Z)_\CX\cap z\quad\text{in }\Ch_0(\CX_s).$$
Taking degrees over \inlineformula$$k$$ gives the bilinear pairing
\begin{equation}\label{eq:vertical horizontal pairing}
\Ch_p(\CX_s)\times Z^p(X)\longrightarrow\QQ,\qquad(z,Z)\longmapsto(z\cdot\ol Z)_\CX=\deg_k\bigl((\delta_Z)_\CX\cap z\bigr).
\end{equation}

We want the product on the model to restrict to the intersection cycle on the generic fibre.
For this it suffices to know that, on the intersection of the supports, all relations in the dimension of the product are vertical.

\begin{lemma}\label{lem:cycles from supports}
Let \inlineformula$$T$$ be a closed subscheme of a regular model \inlineformula$$\CX$$.
For \inlineformula$$1\le r\le n+1$$ such that \inlineformula$$\dim T_\eta\le n-r$$, pushforward of cycles induces a map
\begin{equation}\label{eq:cycles from supports}
\Ch_{n+1-r}(T)\longrightarrow Z^r(\CX).
\end{equation}
For \inlineformula$$r=n+1$$ the hypothesis means that \inlineformula$$T_\eta$$ is empty.
\end{lemma}

\begin{proof}
Let \inlineformula$$D\subseteq T$$ be an integral closed subscheme of dimension \inlineformula$$n+2-r$$.
If it dominates the base, then \inlineformula$$\dim D_\eta=n+1-r>\dim T_\eta$$, a contradiction.
Thus the principal divisors giving relations in dimension \inlineformula$$n+1-r$$ are vertical and vanish in \inlineformula$$Z^r(\CX)$$.
\end{proof}

\begin{proposition}\label{prop:intersection on a regular model}
Let \inlineformula$$\CX$$ be a regular model and let \inlineformula$$A\in Z^p(\CX)$$ and \inlineformula$$B\in Z^q(\CX)$$, where \inlineformula$$p,q\ge1$$ and \inlineformula$$r=p+q\le n+1$$.
If \inlineformula$$j^*A$$ and \inlineformula$$j^*B$$ meet properly on \inlineformula$$X$$, we have a well-defined intersection cycle
$$A\cdot B\in Z^r(\CX),\qquad j^*(A\cdot B)=(j^*A)\cdot(j^*B)\quad\text{in }Z^r(X).$$
The product is symmetric and \inlineformula$$\QQ$$-bilinear on cycles meeting properly on the generic fibre.
They need not meet properly on the special fibre.
\end{proposition}

\begin{proof}
Let \inlineformula$$U$$ and \inlineformula$$V$$ be the supports of representatives of \inlineformula$$A$$ and \inlineformula$$B$$, and \inlineformula$$\alpha$$ and \inlineformula$$\beta$$ their Chow classes on \inlineformula$$U$$ and \inlineformula$$V$$.
On \inlineformula$$T=U\cap V$$ consider the product with supports \inlineformula$$\alpha\cdot\beta\in\Ch_{n+1-r}(T)$$ \cite[\S4.1.1]{GilletSoule1990ArithmeticIntersection}.
As \inlineformula$$\dim T_\eta\le n-r$$ by hypothesis, we define \inlineformula$$A\cdot B$$ to be its image under \eqref{eq:cycles from supports}.

Suppose we add a principal divisor on a vertical integral subscheme \inlineformula$$D$$ to the representative of \inlineformula$$A$$.
The two representatives give the same class on \inlineformula$$U\cup D$$.
By enlargement of supports the two products then agree in \inlineformula$$\Ch_{n+1-r}((U\cup D)\cap V)$$.
The equality \inlineformula$$(U\cup D)_\eta=U_\eta$$ allows us to apply Lemma~\ref{lem:cycles from supports} to the enlarged support, so the products agree in \inlineformula$$Z^r(\CX)$$ as well.
This also proves independence of the representative of \inlineformula$$B$$ by symmetry, and bilinearity by taking common supports.

If \inlineformula$$r\le n$$, the bound on \inlineformula$$\dim T_\eta$$ implies \inlineformula$$\Ch_{n-r}(T_\eta)=Z_{n-r}(T_\eta)$$.
Thus the restriction of \inlineformula$$\alpha\cdot\beta$$ is already a cycle with the local intersection multiplicities.
Its image on \inlineformula$$X$$ is \inlineformula$$j^*A\cdot j^*B$$.
If \inlineformula$$r=n+1$$, the generic supports are disjoint and \inlineformula$$A\cdot B$$ is vertical.
\end{proof}

In particular, for \inlineformula$$u\in\Ch_{n+1-p}(\CX_s)$$ the projection formula and \eqref{eq:Chow action grading} give
$$(A+i_*u)\cdot B-A\cdot B=i_*\bigl((i^*[B])\cap u\bigr).$$

\subsection{Direct limits}\label{sec:pullback and limits}

Let \inlineformula$$\pi:\CX'\to\CX$$ be a morphism of regular models and \inlineformula$$\pi_s:\CX'_s\to\CX_s$$ the induced morphism of special fibres.
Write \inlineformula$$i':\CX'_s\hookrightarrow\CX'$$ and \inlineformula$$j':X\hookrightarrow\CX'$$ for the two immersions.
Here \inlineformula$$p$$ denotes the codimension of a cycle on the model.

Since \inlineformula$$\pi$$ is projective, we can write it as a composite
$$\CX'\xrightarrow{\iota}\BP^r_{\CX}\xrightarrow{h}\CX,$$
where \inlineformula$$\iota$$ is a closed immersion and \inlineformula$$h$$ is the projection.
Both \inlineformula$$\CX'$$ and \inlineformula$$\BP^r_{\CX}$$ are regular, so \inlineformula$$\iota$$ is a regular immersion of codimension \inlineformula$$r$$ since \inlineformula$$\dim\CX'=\dim\CX=n+1$$.

For a closed subscheme \inlineformula$$W\subseteq\CX$$, put \inlineformula$$T=\CX'\times_\CX W$$ and denote by \inlineformula$$h_W:\BP^r_W\to W$$ the projection.
The refined Gysin pullback over \inlineformula$$W$$ is defined by
$$\pi_W^!=\iota_W^!\circ h_W^*:\Ch_{n+1-p}(W)\longrightarrow\Ch_{n+1-p}(T).$$
The flat pullback \inlineformula$$h_W^*$$ raises dimension by \inlineformula$$r$$, while the refined Gysin map \inlineformula$$\iota_W^!$$ of \inlineformula$$\iota$$ along \inlineformula$$\BP^r_W\to\BP^r_\CX$$ lowers dimension by \inlineformula$$r$$ \cite[\S\S6.6 and 20.1]{Fulton1998IntersectionTheory}, \cite[Definition~42.59.4]{StacksProject}.

By \cite[Lemmas~42.59.3 and 42.59.6]{StacksProject}, the map \inlineformula$$\pi_W^!$$ is independent of the factorization and functorial in \inlineformula$$\pi$$.
For \inlineformula$$W=\CX_s$$ we write \inlineformula$$\pi_s^!$$.

Since \inlineformula$$\pi_\eta=\id_X$$, we have \inlineformula$$T_\eta=W_\eta$$.
Thus the dimension hypothesis of Lemma~\ref{lem:cycles from supports} holds for \inlineformula$$W$$ if and only if it holds for \inlineformula$$T$$.

\begin{proposition}\label{prop:model cycle pullback}
Refined Gysin pullback with supports induces a canonical homomorphism
\begin{equation}\label{eq:partial model pullback}
\pi^*:Z^p(\CX)\longrightarrow Z^p(\CX').
\end{equation}
We have \inlineformula$$j'^*\pi^*=j^*$$ and
\begin{equation}\label{eq:vertical part of partial pullback}
\pi^*i_*z=i'_*\pi_s^!z,\qquad \pi_s^!:\Ch_{n+1-p}(\CX_s)\longrightarrow \Ch_{n+1-p}(\CX'_s).
\end{equation}
In particular, \inlineformula$$\pi^*$$ restricts to
$$\pi^*:Z_s^p(\CX)\longrightarrow Z_s^p(\CX').$$
These pullbacks are functorial and compatible with intersection.
More precisely, for \inlineformula$$A,B$$ as in Proposition~\ref{prop:intersection on a regular model}, we have
$$\pi^*(A\cdot B)=\pi^*A\cdot\pi^*B\quad\text{in }Z^{p+q}(\CX').$$
\end{proposition}

\begin{proof}
Let \inlineformula$$W\subseteq\CX$$ be an integral closed subscheme of dimension \inlineformula$$n+1-p$$.
For \inlineformula$$T=\pi^{-1}W$$ we have
$$T_\eta=W_\eta,\qquad\dim T_\eta\le n-p,\qquad\pi_W^![W]\in\Ch_{n+1-p}(T).$$
Applying \eqref{eq:cycles from supports} on \inlineformula$$\CX'$$ to \inlineformula$$\pi_W^![W]$$, we obtain a cycle which we denote by \inlineformula$$\pi^*[W]$$.
We extend this definition by linearity.

If \inlineformula$$W$$ is vertical, compatibility of refined Gysin pullback with proper pushforward gives
$$\pi^*i_*[W]=i'_*\pi_s^![W].$$
In particular, for \inlineformula$$B\subseteq\CX_s$$ integral of dimension \inlineformula$$n+2-p$$ and \inlineformula$$f\in K(B)^\times$$,
$$\pi^*i_*\div_B(f)=i'_*\pi_s^!\bigl([\div_B(f)]\bigr)=0,$$
since \inlineformula$$[\div_B(f)]=0$$ in \inlineformula$$\Ch_{n+1-p}(\CX_s)$$.
Hence \eqref{eq:partial model pullback} is well defined and satisfies \eqref{eq:vertical part of partial pullback}.

Since the two models are flat over \inlineformula$$R$$, the square of special fibres is Tor independent.
Hence \inlineformula$$\iota_s$$ is a regular immersion and its normal bundle is the restriction of the normal bundle of \inlineformula$$\iota$$.
There is no excess term, i.e., \inlineformula$$\pi_s^!$$ coincides with the Gysin pullback of \inlineformula$$\pi_s$$ \cite[Lemma~42.59.10]{StacksProject}.

On the generic fibre \inlineformula$$\pi$$ is the identity.
If \inlineformula$$W$$ is horizontal, \inlineformula$$\pi_W^![W]$$ restricts to \inlineformula$$[W_\eta]$$ in the group of top-dimensional cycles on \inlineformula$$W_\eta$$.
If \inlineformula$$W$$ is vertical, it restricts to zero.
This proves \inlineformula$$j'^*\pi^*=j^*$$.

For \inlineformula$$T$$ as in Lemma~\ref{lem:cycles from supports}, the map \eqref{eq:cycles from supports} intertwines \inlineformula$$\pi_T^!$$ and \inlineformula$$\pi^*$$.
On each integral \inlineformula$$W\subseteq T$$ of dimension \inlineformula$$n+1-p$$ this is compatibility with pushforward from \inlineformula$$W$$.
Hence \inlineformula$$\pi^*$$ is functorial since \inlineformula$$\pi_T^!$$ is.

For the product, we need the equality before forgetting supports.
Let \inlineformula$$U,V,T=U\cap V$$ and \inlineformula$$\alpha,\beta$$ be as in Proposition~\ref{prop:intersection on a regular model}.
On the graded groups for the \inlineformula$$\gamma$$-filtration of rational \inlineformula$$K$$-theory with supports, \inlineformula$$\alpha\cdot\beta$$ is induced by the derived tensor product \cite[\S4.1.1]{GilletSoule1990ArithmeticIntersection}.

The projection \inlineformula$$h$$ is flat and \inlineformula$$\iota$$ is a regular immersion of regular schemes flat over the excellent discrete valuation ring \inlineformula$$R$$.
In this case the refined Gysin map is induced by derived pullback \cite[Theorem~4.4.1(vi) and its proof]{GilletSoule1990ArithmeticIntersection}.
Since derived pullback commutes with derived tensor product, we have
$$\pi_T^!(\alpha\cdot\beta)=\pi_U^!\alpha\cdot\pi_V^!\beta\quad\text{in }\Ch_{n+1-p-q}(\pi^{-1}T).$$
The images under \eqref{eq:cycles from supports} on \inlineformula$$\CX'$$ are the required model cycles.
\end{proof}

For the ordinary Chow classes the pullback \eqref{eq:partial model pullback} satisfies
\begin{equation}\label{eq:ordinary class of partial pullback}
[\pi^*b]=\pi^*[b]\in\Ch^p(\CX'),\qquad \pi^*[\CX]=[\CX'].
\end{equation}
In fact, pushing the refined Gysin class forward to \inlineformula$$\CX'$$ gives the operational pullback of \inlineformula$$[b]$$ under \eqref{eq:cycle dimension and codimension}.
The second equality is the case of the identity base change in \cite[Lemma~42.59.8]{StacksProject}, since both models are regular and equidimensional.

For the direct limit, let \inlineformula$$\CX$$ run over regular projective models with a morphism
$$\rho_\CX:\CX\longrightarrow\CX_0.$$
We choose one representative of each isomorphism class.
A morphism \inlineformula$$\pi:\CX'\to\CX$$ with \inlineformula$$\rho_{\CX'}=\rho_\CX\circ\pi$$ induces the transition map
$$\pi^*:Z^p(\CX)\longrightarrow Z^p(\CX').$$
On the special fibre the maps on Chow groups and operational Chow groups are respectively
$$\pi_s^!:\Ch_q(\CX_s)\longrightarrow\Ch_q(\CX'_s),\qquad\pi_s^*:\Ch^p(\CX_s)\longrightarrow\Ch^p(\CX'_s).$$
These models form a directed system under domination.
Indeed, the closure of the diagonal copy of \inlineformula$$X$$ in the fibre product of two models is dominated by a regular projective model.
The two maps from this model to \inlineformula$$\CX_0$$ agree on the dense generic fibre, hence everywhere by separatedness of \inlineformula$$\CX_0$$.
Applying this construction to any regular model and \inlineformula$$\CX_0$$ shows that the system is cofinal among all regular models.
The direct limits are thus independent of \inlineformula$$\CX_0$$.

In the direct limit
$$\varinjlim_\CX\Ch^p(\CX_s)$$
with transition maps \inlineformula$$\pi_s^*$$, equality of two classes means equality of their pullbacks on the special fibre of some common refinement.

By Proposition~\ref{prop:model cycle pullback}, the sequences \eqref{eq:model cycle sequence} form a commutative diagram with exact rows
\begin{equation}\label{eq:model exact sequence under pullback}
\begin{array}{ccccccccc}
0&\longrightarrow&Z_s^p(\CX)&\incl&Z^p(\CX)&\xrightarrow{j^*}&Z^p(X)&\longrightarrow&0\\
&&\big\downarrow{\scriptstyle\pi^*}&&\big\downarrow{\scriptstyle\pi^*}&&\big\Vert&&\\
0&\longrightarrow&Z_s^p(\CX')&\incl&Z^p(\CX')&\xrightarrow{j'^*}&Z^p(X)&\longrightarrow&0.
\end{array}
\end{equation}
Under the identifications given by \inlineformula$$i_*$$ and \inlineformula$$i'_*$$, the left vertical arrow is the Gysin map \inlineformula$$\pi_s^!$$ of \eqref{eq:vertical part of partial pullback}.

Put
$$\widehat Z_s^p(X):=\varinjlim_\CX Z_s^p(\CX),\qquad\widehat Z^p(X):=\varinjlim_\CX Z^p(\CX).$$

\begin{proposition}\label{prop:direct limit exact sequence}
The inclusion of vertical cycles and restriction to the generic fibre give an exact sequence
\begin{equation}\label{eq:direct limit model sequence}
0\longrightarrow\widehat Z_s^p(X)\xrightarrow{i_*}\widehat Z^p(X)\xrightarrow{j^*}Z^p(X)\longrightarrow0.
\end{equation}
\end{proposition}

\begin{proof}
The group \inlineformula$$Z^p(X)$$ is constant in \eqref{eq:model exact sequence under pullback}, and filtered direct limits preserve exactness.
\end{proof}

\begin{proposition}\label{prop:proper intersection in the model direct limit}
Let \inlineformula$$\widehat Z\in\widehat Z^p(X)$$ and \inlineformula$$\widehat W\in\widehat Z^q(X)$$ with \inlineformula$$p,q\ge1$$ and \inlineformula$$p+q\le n+1$$.
Suppose the cycles \inlineformula$$Z=j^*\widehat Z$$ and \inlineformula$$W=j^*\widehat W$$ meet properly on \inlineformula$$X$$.
Then their lifts have a well-defined product
$$\widehat Z\cdot\widehat W\in\widehat Z^{p+q}(X),\qquad j^*(\widehat Z\cdot\widehat W)=Z\cdot W\quad\text{in }Z^{p+q}(X).$$
On such pairs the product is symmetric and \inlineformula$$\QQ$$-bilinear.
\end{proposition}

\begin{proof}
Take \inlineformula$$A,B$$ representing \inlineformula$$\widehat Z,\widehat W$$ on the same regular model \inlineformula$$\CX$$.
By Proposition~\ref{prop:intersection on a regular model} we have a cycle \inlineformula$$A\cdot B$$ modulo vertical rational equivalence restricting to \inlineformula$$Z\cdot W$$.
We take for \inlineformula$$\widehat Z\cdot\widehat W$$ the image of \inlineformula$$A\cdot B$$ in \inlineformula$$\widehat Z^{p+q}(X)$$.

For any refinement \inlineformula$$\pi:\CX'\to\CX$$, Proposition~\ref{prop:model cycle pullback} gives
$$\pi^*(A\cdot B)=\pi^*A\cdot\pi^*B.$$
Thus replacing either representative has no effect on the product, as one sees on a common refinement.
On the same model we have symmetry and bilinearity.
\end{proof}

\begin{remark}\label{rem:closure and model pullback}
Let \inlineformula$$\pi:\CX'\to\BP^1_R$$ be the blowup at the closed point of an \inlineformula$$R$$-section \inlineformula$$D$$.
The closure of \inlineformula$$D_\eta$$ on \inlineformula$$\CX'$$ is the strict transform \inlineformula$$D'$$, while \inlineformula$$\pi^*[D]=[D']+[E]$$, where \inlineformula$$E$$ is the exceptional divisor.
For this reason we define compatible sections of \inlineformula$$j^*$$ by taking closures on \inlineformula$$\CX_0$$ and pulling them back to the models dominating \inlineformula$$\CX_0$$.
\end{remark}

For \inlineformula$$b\in Z^p(\CX)$$ and every integer \inlineformula$$q$$, \eqref{eq:Chow action grading} gives
$$\Ch_q(\CX_s)\longrightarrow \Ch_{q-p}(\CX_s),\qquad z\longmapsto(i^*[b])\cap z.$$
For any morphism \inlineformula$$\pi:\CX'\to\CX$$ of regular models, we have
\begin{equation}\label{eq:cap pullback compatibility}
\pi_s^!\bigl((i^*[b])\cap z\bigr)=(i'^*[\pi^*b])\cap\pi_s^!z\quad\text{in }\Ch_{q-p}(\CX'_s).
\end{equation}
Indeed, \inlineformula$$i'^*[\pi^*b]=\pi_s^*i^*[b]$$ by \eqref{eq:ordinary class of partial pullback}, and operational classes commute with refined Gysin pullback \cite[Lemma~42.59.7]{StacksProject}.

For \inlineformula$$w\in Z^p(X)$$ let \inlineformula$$\ol w$$ and \inlineformula$$\ol w'$$ denote its closures on \inlineformula$$\CX$$ and \inlineformula$$\CX'$$, respectively.
Since \inlineformula$$\pi$$ maps the closure of each component of \inlineformula$$w$$ birationally onto its closure on \inlineformula$$\CX$$, we have \inlineformula$$\pi_*\ol w'=\ol w$$.
Since proper pushforward preserves rational equivalence on the special fibres, it induces a homomorphism
$$\pi_*:Z^p(\CX')\longrightarrow Z^p(\CX).$$

\begin{lemma}\label{lem:model change pairing}
For \inlineformula$$z\in \Ch_p(\CX_s)$$ and \inlineformula$$\beta\in Z^p(\CX')$$, we have
\begin{equation}\label{eq:model change supported pairing}
\pi_{s,*}\bigl(\pi_s^!z\cdot\beta\bigr)=z\cdot\pi_*\beta\qquad\text{in }\Ch_0(\CX_s).
\end{equation}
In particular, for every \inlineformula$$w\in Z^p(X)$$,
\begin{equation}\label{eq:model change intersection number}
\bigl(\pi_s^!z\cdot\ol w'\bigr)_{\CX'}=(z\cdot\ol w)_{\CX}.
\end{equation}
\end{lemma}

\begin{proof}
Since \inlineformula$$\CX$$ is regular and projective, \cite[Proposition~42.57.1]{StacksProject} gives a localized Chern character with support in \inlineformula$$\CX_s$$ whose component \inlineformula$$c$$ of degree \inlineformula$$n+1-p$$ satisfies
\begin{equation}\label{eq:localized class representing vertical cycle}
c\cap[\CX]=z.
\end{equation}
Let \inlineformula$$c'$$ be the pullback of \inlineformula$$c$$ by \inlineformula$$\pi$$.
Since localized Chern characters commute with Gysin pullback \cite[Lemma~42.59.7]{StacksProject}, \eqref{eq:ordinary class of partial pullback} gives
\begin{equation}\label{eq:pullback of localized vertical class}
\pi_s^!z=c'\cap\pi^*[\CX]=c'\cap[\CX'].
\end{equation}
Commutativity of localized Chern characters with rational intersection classes \cite[Definition~42.50.3 and Lemma~42.52.2]{StacksProject} gives
\begin{equation}\label{eq:localized expression for pulled back intersection}
\pi_s^!z\cdot\beta=(i'^*[\beta])\cap(c'\cap[\CX'])=c'\cap[\beta].
\end{equation}
By \eqref{eq:localized class representing vertical cycle} and the compatibility of \inlineformula$$c$$ with proper pushforward and with \inlineformula$$[\pi_*\beta]$$, we have
\begin{equation}\label{eq:supported model change projection formula}
\pi_{s,*}(c'\cap[\beta])=c\cap\pi_*[\beta]=c\cap[\pi_*\beta]=z\cdot\pi_*\beta.
\end{equation}
We deduce \eqref{eq:model change supported pairing} from \eqref{eq:localized expression for pulled back intersection} and \eqref{eq:supported model change projection formula}.
Taking \inlineformula$$\beta=\ol w'$$ and applying \inlineformula$$\deg_k$$ to \eqref{eq:model change supported pairing}, we obtain \eqref{eq:model change intersection number}, since \inlineformula$$\pi_\eta=\id_X$$ implies
$$\pi_*\ol w'=\ol w.$$
\end{proof}

For \inlineformula$$b\in Z^p(\CX)$$ and \inlineformula$$z\in\Ch_p(\CX_s)$$, one also has
\begin{equation}\label{eq:both factors numerical pullback}
\bigl(\pi_s^!z\cdot\pi^*b\bigr)_{\CX'}=(z\cdot b)_{\CX}.
\end{equation}
Indeed, given \inlineformula$$\gamma\in\Ch_a(\CX_s)$$, write \inlineformula$$\gamma=c\cap[\CX]$$ as in \eqref{eq:localized class representing vertical cycle}, where \inlineformula$$c$$ has degree \inlineformula$$n+1-a$$.
Since \inlineformula$$\pi_*[\CX']=[\CX]$$, pushing forward \eqref{eq:pullback of localized vertical class} with \inlineformula$$p=a$$ gives
$$\pi_{s,*}\pi_s^!\gamma=c\cap\pi_*[\CX']=c\cap[\CX]=\gamma.$$
In degree zero, \inlineformula$$\pi_s^!$$ therefore preserves degrees.
Taking \inlineformula$$\gamma=(i^*[b])\cap z$$ in this equality and using \eqref{eq:cap pullback compatibility} gives \eqref{eq:both factors numerical pullback}.

\subsection{Adelic cycles, norms and the nef cone}\label{sec:norms and completion}

Recall from \eqref{eq:vertical horizontal pairing} and \eqref{eq:model change intersection number} that \inlineformula$$z\in\Ch_p(\CX_s)$$ gives the same linear form \inlineformula$$w\mapsto(z\cdot\ol w)_\CX$$ on \inlineformula$$Z^p(X)$$ after pullback to any refinement.
To complete the vertical term of \eqref{eq:direct limit model sequence} we need a bound for this form in terms of the mass of \inlineformula$$w$$ with respect to \inlineformula$$H$$.
We suppress \inlineformula$$H$$ since the norms for any two ample polarizations are equivalent (Remark~\ref{rem:polarization independence}).

For \inlineformula$$0\le p\le n$$, denote by \inlineformula$$\CE^p(X)$$ the set of nonzero effective cycles in \inlineformula$$Z^p(X)$$.
If \inlineformula$$W\subseteq X$$ is integral of codimension \inlineformula$$p$$, let
$$\deg_H(W):=\deg_K\bigl(c_1(H)^{n-p}\cap[W]\bigr).$$
Extend the degree by linearity.
For \inlineformula$$w=\sum_i a_i[W_i]$$ with distinct integral components, put
\begin{equation}\label{eq:generic cycle mass norm}
\norm{w}:=\sum_i|a_i|\deg_H(W_i).
\end{equation}
The ampleness of \inlineformula$$H$$ implies \inlineformula$$\deg_H(W_i)>0$$ for every component, so
$$\norm{w}=0\quad\Longleftrightarrow\quad a_i=0\text{ for every }i\quad\Longleftrightarrow\quad w=0.$$
The triangle inequality and homogeneity follow term by term.
We call \eqref{eq:generic cycle mass norm} the mass norm.
In particular \inlineformula$$\norm{w}=\deg_H(w)$$ if \inlineformula$$w$$ is effective.

\begin{definition}\label{def:vertical pairing quotient}
We first divide out the left kernel of \eqref{eq:vertical horizontal pairing},
\begin{equation}\label{eq:vertical left kernel}
K_{V,p}(\CX):=\{z\in \Ch_p(\CX_s)\mid(z\cdot\ol w)_{\CX}=0\text{ for every }w\in Z^p(X)\}.
\end{equation}
Put \inlineformula$$V_p(\CX):=\Ch_p(\CX_s)/K_{V,p}(\CX)$$.
For \inlineformula$$z\in\Ch_p(\CX_s)$$ and \inlineformula$$w\in\CE^p(X)$$ write
\begin{equation}\label{eq:normalized vertical function}
f_{z,H}(w):=\frac{(z\cdot\ol w)_{\CX}}{\deg_H(w)}.
\end{equation}
\end{definition}

A vertical cycle of codimension \inlineformula$$q$$ on \inlineformula$$\CX$$ has dimension \inlineformula$$n+1-q$$ on \inlineformula$$\CX_s$$.
In the notation of \eqref{eq:model cycle sequence}, put
$$K_s^q(\CX):=i_*K_{V,n+1-q}(\CX)\subseteq Z_s^q(\CX),\qquad1\le q\le n+1.$$
$$Z_s^q(\CX)/K_s^q(\CX)\simeq V_{n+1-q}(\CX).$$

Since integral cycles generate \inlineformula$$Z^p(X)$$ and have positive degree, we have
$$f_{z,H}=0\quad\Longleftrightarrow\quad(z\cdot\ol w)_{\CX}=0\text{ for every }w\in Z^p(X)\quad\Longleftrightarrow\quad z\in K_{V,p}(\CX).$$
It follows that \eqref{eq:vertical horizontal pairing} induces a pairing
$$V_p(\CX)\times Z^p(X)\longrightarrow\QQ,\qquad([z],w)\longmapsto(z\cdot\ol w)_{\CX}$$
which is nondegenerate on the left.
By definition, \inlineformula$$K_{V,p}(\CX)$$ is independent of the choice of \inlineformula$$H$$.

To bound \inlineformula$$f_{z,H}$$ in \eqref{eq:normalized vertical function}, we first work on \inlineformula$$\CX_0$$, where \inlineformula$$\CH$$ extends \inlineformula$$H^{\otimes e}$$.

\begin{lem}\label{lem:bounded vertical intersections}
For every \inlineformula$$z\in\Ch_p((\CX_0)_s)$$ there exists \inlineformula$$C_z>0$$ such that
$$|(z\cdot\ol w)_{\CX_0}|\le C_z\deg_H(w)$$
for all \inlineformula$$w\in\CE^p(X)$$.
In particular, \inlineformula$$f_{z,H}$$ is bounded on \inlineformula$$\CE^p(X)$$.
\end{lem}

\begin{proof}
By linearity in \inlineformula$$z$$, we may assume that \inlineformula$$z=[V]$$ for some integral closed subscheme \inlineformula$$V\subseteq(\CX_0)_s$$ of dimension \inlineformula$$p$$.
Choose a projective regular alteration \inlineformula$$\tau:V'\to V$$ of degree \inlineformula$$\delta>0$$ \cite[Theorem~4.1]{deJong1996Alterations}.
The morphism \inlineformula$$V'\xrightarrow{\tau}V\hookrightarrow\CX_0$$ and a projective embedding \inlineformula$$V'\hookrightarrow\BP_k^r$$ give a closed immersion
$$\iota:V'\hookrightarrow\CX_0\times_R\BP_R^r.$$
Since the source and target are regular, \inlineformula$$\iota$$ is a regular immersion of codimension \inlineformula$$n+r+1-p$$.
We denote its normal bundle by \inlineformula$$\CN$$.
Let \inlineformula$$\operatorname{pr}_1$$ and \inlineformula$$\operatorname{pr}_2$$ be the two projections and put
$$\CA:=\operatorname{pr}_1^*\CH\otimes\operatorname{pr}_2^*\CO_{\BP_R^r}(1).$$

Let \inlineformula$$\CI_{V'}$$ denote the ideal sheaf of \inlineformula$$\iota(V')$$.
Since \inlineformula$$\CA$$ is ample, \inlineformula$$\CA^{\otimes m}$$ and \inlineformula$$\CI_{V'}\otimes\CA^{\otimes m}$$ are globally generated for all sufficiently large \inlineformula$$m$$.
We may choose \inlineformula$$m>0$$ so that, in addition,
\begin{equation}\label{eq:fixed Chern class estimate}
|\deg_k(c_j(\CN)\cap\gamma)|\le\deg_k(c_1(\CA^{\otimes m}|_{V'})^j\cap\gamma)
\end{equation}
for all \inlineformula$$0\le j\le n+r-p$$ and all effective rational cycles \inlineformula$$\gamma$$ of dimension \inlineformula$$j$$ on \inlineformula$$V'$$.

Indeed, extend scalars to an algebraic closure of \inlineformula$$k$$ and consider each reduced irreducible component of \inlineformula$$V'$$ separately.
On effective classes, the degree with respect to \inlineformula$$\CA$$ agrees with a norm on the space of numerical cycle classes \cite[Corollary~3.16]{FulgerLehmann2017PositiveCones}.
Since this space is finite dimensional, the linear form \inlineformula$$\gamma\mapsto\deg(c_j(\CN)\cap\gamma)$$ is bounded for this norm.
There are only finitely many bounds.
We may therefore arrange that for every \inlineformula$$j>0$$ the power \inlineformula$$m^j$$ exceeds the corresponding bound on every component.
Degrees are unchanged by extension of the ground field.
For \inlineformula$$j=0$$ we have equality in \eqref{eq:fixed Chern class estimate}.

Suppose first that \inlineformula$$w=[U]$$, where \inlineformula$$U\subseteq X$$ is integral of codimension \inlineformula$$p$$.
Let \inlineformula$$\ol U$$ denote its closure in \inlineformula$$\CX_0$$.
Then \inlineformula$$W=\ol U\times_R\BP_R^r$$ is integral, flat and projective over \inlineformula$$R$$, of dimension \inlineformula$$n+r+1-p$$.
Since \inlineformula$$\CH_\eta\simeq H^{\otimes e}$$, the binomial expansion of \inlineformula$$c_1(\CA_\eta)^{n+r-p}$$ gives
\begin{equation}\label{eq:product degree formula}
\deg_{\CA_\eta}(W_\eta)=\binom{n+r-p}{r}e^{n-p}\deg_H(w).
\end{equation}
To intersect \inlineformula$$W$$ with \inlineformula$$V'$$, let \inlineformula$$b:\wt W\to W$$ be the blowup of the ideal \inlineformula$$\CI_{V'}\CO_W$$, with exceptional Cartier divisor \inlineformula$$E$$.
Since a uniformizer \inlineformula$$t$$ of \inlineformula$$R$$ belongs to \inlineformula$$\CI_{V'}$$, the blowup is an isomorphism over \inlineformula$$\eta$$.
In particular, \inlineformula$$\wt W$$ is integral and projective over \inlineformula$$R$$, and is flat since it dominates \inlineformula$$\Spec R$$.
The inclusion \inlineformula$$(t)\CO_{\wt W}\subseteq\CO_{\wt W}(-E)$$ gives
\begin{equation}\label{eq:exceptional divisor bound}
0\le E\le\wt W_s=\div(t).
\end{equation}

Put
$$h:=c_1(b^*\CA^{\otimes m}),\qquad \ell:=c_1(b^*\CA^{\otimes m}\otimes\CO_{\wt W}(-E)).$$
By our choice of \inlineformula$$m$$, the first line bundle is globally generated.
So is the second, being a quotient of \inlineformula$$b^*(\CI_{V'}\otimes\CA^{\otimes m})$$.
Thus all mixed degrees of \inlineformula$$h$$ and \inlineformula$$\ell$$ on effective cycles in the special fibre are nonnegative.
The two line bundles agree on the generic fibre, and we have
\begin{equation}\label{eq:blowup Chern class identities}
c_1(\CO_{\wt W}(E))=h-\ell,\qquad h_\eta=\ell_\eta=m c_1(\CA_\eta).
\end{equation}

The restriction of \inlineformula$$b$$ to \inlineformula$$E$$ induces a morphism \inlineformula$$g:E\to V'$$.
Since \inlineformula$$\operatorname{pr}_1^*[\ol U]=[W]$$ and \inlineformula$$\tau_*[V']=\delta[V]$$, the projection formula gives
$$\deg_k(\iota^![W])=\delta(z\cdot\ol w)_{\CX_0}.$$
Applying the formula for the Segre class of the normal cone \cite[Corollary~4.2.2, Proposition~6.1(a), and \S20.1]{Fulton1998IntersectionTheory}, we obtain
\begin{equation}\label{eq:Segre intersection formula}
\delta(z\cdot\ol w)_{\CX_0}=\sum_{j=0}^{n+r-p}(-1)^{n+r-p-j}\deg_k\bigl(g^*c_j(\CN)(h-\ell)^{n+r-p-j}\cap[E]\bigr).
\end{equation}

Let \inlineformula$$a+b+j=n+r-p$$ with \inlineformula$$a,b,j\ge0$$.
The class \inlineformula$$g_*(h^a\ell^b\cap[E])$$ has an effective representative over an algebraic closure of \inlineformula$$k$$.
Indeed, we may intersect \inlineformula$$E$$ successively with general divisors of the two globally generated line bundles and push the resulting cycle forward by \inlineformula$$g$$.
As \inlineformula$$h|_E=g^*c_1(\CA^{\otimes m}|_{V'})$$, the projection formula and \eqref{eq:fixed Chern class estimate} give
$$|\deg_k(g^*c_j(\CN)h^a\ell^b\cap[E])|\le\deg_k(h^{a+j}\ell^b\cap[E]).$$
Expanding \inlineformula$$(h-\ell)^{n+r-p-j}$$ in \eqref{eq:Segre intersection formula}, we obtain
\begin{equation}\label{eq:mixed intersection estimate}
\delta|(z\cdot\ol w)_{\CX_0}|\le\sum_{j=0}^{n+r-p}\deg_k\bigl(h^j(h+\ell)^{n+r-p-j}\cap[E]\bigr).
\end{equation}
Since all mixed degrees are nonnegative, the binomial expansion of \inlineformula$$(h+(h+\ell))^{n+r-p}$$ gives
\begin{equation}\label{eq:exceptional intersection estimate}
\delta|(z\cdot\ol w)_{\CX_0}|\le\deg_k\bigl((2h+\ell)^{n+r-p}\cap[E]\bigr).
\end{equation}
By \eqref{eq:exceptional divisor bound}, \inlineformula$$\wt W_s-E$$ is effective, so we may replace the exceptional divisor in the bound by the whole special fibre.
Since \inlineformula$$\wt W$$ is flat and projective, its two fibres have the same mixed degrees.
Using \eqref{eq:blowup Chern class identities}, we get
\begin{equation}\label{eq:exceptional specialization estimate}
\deg_k\bigl((2h+\ell)^{n+r-p}\cap[E]\bigr)\le\deg_k\bigl((2h+\ell)^{n+r-p}\cap[\wt W_s]\bigr)=(3m)^{n+r-p}\deg_{\CA_\eta}(W_\eta).
\end{equation}
Substituting \eqref{eq:exceptional specialization estimate} and \eqref{eq:product degree formula} into \eqref{eq:exceptional intersection estimate}, we have
\begin{equation}\label{eq:prime vertical intersection bound}
|(z\cdot\ol w)_{\CX_0}|\le\frac{e^{n-p}}{\delta}\binom{n+r-p}{r}(3m)^{n+r-p}\deg_H(w).
\end{equation}
We chose \inlineformula$$m$$ using only \inlineformula$$V'$$ and its embedding.
The same constant therefore works for every \inlineformula$$w$$, first integral and then effective by additivity.

For general \inlineformula$$z=\sum_i a_i[V_i]$$ with \inlineformula$$V_i\subseteq(\CX_0)_s$$ integral of dimension \inlineformula$$p$$, take \inlineformula$$C_i$$ as in \eqref{eq:prime vertical intersection bound} for \inlineformula$$[V_i]$$.
Then
$$|(z\cdot\ol w)_{\CX_0}|\le\sum_i|a_i|\,|\bigl([V_i]\cdot\ol w\bigr)_{\CX_0}|\le\left(\sum_i|a_i|C_i\right)\deg_H(w).$$
We can take any \inlineformula$$C_z>\sum_i|a_i|C_i$$.
\end{proof}

The relatively ample bundle on another model may give a different polarization on \inlineformula$$X$$.

\begin{lemma}\label{lem:comparison of ample degrees}
For any ample line bundle \inlineformula$$A$$ on \inlineformula$$X$$ we can find an integer \inlineformula$$a>0$$ such that
\begin{equation}\label{eq:comparison of generic ample degrees}
\deg_A(w)\le a^{n-p}\deg_H(w)\qquad(w\in\CE^p(X)).
\end{equation}
In particular, Lemma~\ref{lem:bounded vertical intersections} holds on any regular projective model with the same degree function \inlineformula$$\deg_H$$.
The constant may depend on the model and on \inlineformula$$z$$.
\end{lemma}

\begin{proof}
Take \inlineformula$$a>0$$ large enough that \inlineformula$$H^{\otimes a}\otimes A^{-1}$$ is globally generated.
For \inlineformula$$p<n$$, the identity
$$c_1(H^{\otimes a})^{n-p}-c_1(A)^{n-p}=c_1(H^{\otimes a}\otimes A^{-1})\sum_{j=0}^{n-p-1}c_1(H^{\otimes a})^{n-p-1-j}c_1(A)^j$$
expresses the difference as a sum of products of nef classes.
Intersecting with \inlineformula$$w$$ gives \inlineformula$$a^{n-p}\deg_H(w)-\deg_A(w)\ge0$$.
If \inlineformula$$p=n$$ we have equality, since both sides are the degree of \inlineformula$$w$$.

Now choose a relatively ample line bundle \inlineformula$$\CA$$ on \inlineformula$$\CX$$ and let \inlineformula$$A=\CA_\eta$$.
The proof of Lemma~\ref{lem:bounded vertical intersections} requires only regularity and relative ampleness.
Taking \inlineformula$$e=1$$ and substituting \inlineformula$$\CA,A$$ for \inlineformula$$\CH,H$$ in that proof, we have by \eqref{eq:comparison of generic ample degrees}
$$|(z\cdot\ol w)_\CX|\le C_z\deg_A(w)\le C_za^{n-p}\deg_H(w).$$
\end{proof}

Lemmas~\ref{lem:bounded vertical intersections} and~\ref{lem:comparison of ample degrees} show that the pairing with \inlineformula$$z$$ is bounded on effective cycles of degree one.

\begin{definition}\label{def:bounded vertical classes}
Let \inlineformula$$B(\CE^p(X),\RR)$$ be the space of \inlineformula$$\QQ$$-linear forms \inlineformula$$\lambda:Z^p(X)\to\RR$$ of finite norm
\begin{equation}\label{eq:bounded linear functional norm}
\|\lambda\|_*:=\sup_{w\in\CE^p(X)}\frac{|\lambda(w)|}{\deg_H(w)}.
\end{equation}
We define the adelic norm of \inlineformula$$[z]\in V_p(\CX)$$ by
\begin{equation}\label{eq:vertical supremum norm}
\norm{[z]}_{\mathrm{ad}}:=\sup_{w\in\CE^p(X)}|f_{z,H}(w)|.
\end{equation}
\end{definition}

Changing representatives leaves the supremum unchanged, since by \eqref{eq:vertical left kernel}
$$k\in K_{V,p}(\CX)\quad\Longrightarrow\quad f_{z+k,H}=f_{z,H}.$$
It vanishes precisely on the kernel,
$$\norm{[z]}_{\mathrm{ad}}=0\quad\Longleftrightarrow\quad z\in K_{V,p}(\CX)\quad\Longleftrightarrow\quad[z]=0.$$
Since \inlineformula$$f_{z,H}(w)$$ is linear in \inlineformula$$z$$, the supremum defines a norm on the quotient.
In \eqref{eq:bounded linear functional norm} we can dispense with effectivity by using the mass in the denominator.

\begin{lemma}\label{lem:Banach space of linear functionals}
With respect to the mass norm \eqref{eq:generic cycle mass norm}, a form \inlineformula$$\lambda\in B(\CE^p(X),\RR)$$ has operator norm
\begin{equation}\label{eq:operator norm on cycles}
\|\lambda\|_*=\sup_{0\ne w\in Z^p(X)}\frac{|\lambda(w)|}{\norm{w}}.
\end{equation}
With this norm \inlineformula$$B(\CE^p(X),\RR)$$ is a real Banach space.
\end{lemma}

\begin{proof}
Let \inlineformula$$W$$ vary among the integral closed subschemes of codimension \inlineformula$$p$$ in \inlineformula$$X$$.
For \inlineformula$$w=\sum_W a_W[W]$$,
$$|\lambda(w)|\le\sum_W|a_W|\,|\lambda([W])|\le\norm{w}\sup_W\frac{|\lambda([W])|}{\deg_H(W)}.$$
It suffices, then, to take both suprema \eqref{eq:bounded linear functional norm} and \eqref{eq:operator norm on cycles} over \inlineformula$$w=[W]$$.
The cycles \inlineformula$$[W]$$ form a \inlineformula$$\QQ$$-basis of \inlineformula$$Z^p(X)$$.
Consequently \inlineformula$$\lambda\mapsto(\lambda([W])/\deg_H(W))_W$$ identifies \inlineformula$$B(\CE^p(X),\RR)$$ isometrically with the Banach space of bounded real families indexed by \inlineformula$$W$$.
\end{proof}

In particular, \eqref{eq:operator norm on cycles} applies to the intersection pairing \eqref{eq:vertical horizontal pairing}.

\begin{proposition}\label{prop:vertical supremum norm}
The map
\begin{equation}\label{eq:vertical isometric embedding}
\Phi_{p,\CX}:V_p(\CX)\longrightarrow B(\CE^p(X),\RR),\qquad[z]\longmapsto\bigl(w\mapsto(z\cdot\ol w)_{\CX}\bigr)
\end{equation}
is an isometric \inlineformula$$\QQ$$-linear embedding.
For every \inlineformula$$w\in Z^p(X)$$ and \inlineformula$$v=[z]\in V_p(\CX)$$,
\begin{equation}\label{eq:continuous intersection bound}
|(z\cdot\ol w)_{\CX}|\le\norm{v}_{\mathrm{ad}}\norm{w}.
\end{equation}
\end{proposition}

\begin{proof}
By \eqref{eq:vertical left kernel}, the pairing \eqref{eq:vertical horizontal pairing} factors through the quotient.
The resulting map is injective, since
$$\Phi_{p,\CX}([z])=0\quad\Longleftrightarrow\quad z\in K_{V,p}(\CX)\quad\Longleftrightarrow\quad[z]=0.$$
By \eqref{eq:bounded linear functional norm} and \eqref{eq:vertical supremum norm},
$$\|\Phi_{p,\CX}([z])\|_*=\sup_{w\in\CE^p(X)}\frac{|(z\cdot\ol w)_{\CX}|}{\deg_H(w)}=\norm{[z]}_{\mathrm{ad}}<\infty.$$
For arbitrary \inlineformula$$w\in Z^p(X)$$, \eqref{eq:operator norm on cycles} gives
$$|(z\cdot\ol w)_{\CX}|=|\Phi_{p,\CX}([z])(w)|\le\|\Phi_{p,\CX}([z])\|_*\norm{w},$$
which proves \eqref{eq:continuous intersection bound}.
\end{proof}

For vertical cycles of codimension \inlineformula$$1\le p\le n+1$$ on the model we apply Proposition~\ref{prop:vertical supremum norm} in dimension \inlineformula$$n+1-p$$ on the special fibre.

Let \inlineformula$$\pi:\CX'\to\CX$$ be an \inlineformula$$R$$-morphism of regular projective models with \inlineformula$$\pi_\eta=\id_X$$.
Suppose the models are equipped with morphisms \inlineformula$$\rho_\CX:\CX\to\CX_0$$ and \inlineformula$$\rho_{\CX'}:\CX'\to\CX_0$$ satisfying \inlineformula$$\rho_{\CX'}=\rho_\CX\circ\pi$$.

Fix \inlineformula$$z\in\Ch_{n+1-p}(\CX_s)$$ and \inlineformula$$w\in\CE^{n+1-p}(X)$$.
Let \inlineformula$$\ol w$$ and \inlineformula$$\ol w'$$ denote the closures of \inlineformula$$w$$ on \inlineformula$$\CX$$ and \inlineformula$$\CX'$$, respectively.
By Lemma~\ref{lem:model change pairing},
$$\pi_{s,*}\bigl(\pi_s^!z\cdot\ol w'\bigr)=z\cdot\pi_*\ol w'=z\cdot\ol w\quad\text{in }\Ch_0(\CX_s).$$
Taking degrees and dividing by \inlineformula$$\deg_H(w)$$ gives
$$f_{\pi_s^!z,H}(w)=\frac{(\pi_s^!z\cdot\ol w')_{\CX'}}{\deg_H(w)}=\frac{(z\cdot\ol w)_{\CX}}{\deg_H(w)}=f_{z,H}(w).$$
Taking the supremum as in \eqref{eq:vertical supremum norm}, we get
\begin{equation}\label{eq:model change normalized function}
f_{\pi_s^!z,H}=f_{z,H},\qquad\norm{[\pi_s^!z]}_{\mathrm{ad}}=\norm{[z]}_{\mathrm{ad}}.
\end{equation}
In \eqref{eq:model change normalized function}, the two classes are
$$[z]\in V_{n+1-p}(\CX),\qquad[\pi_s^!z]\in V_{n+1-p}(\CX').$$
In particular, by Definition~\ref{def:vertical pairing quotient},
$$(\pi_s^!)^{-1}K_{V,n+1-p}(\CX')=K_{V,n+1-p}(\CX),\qquad\pi^*K_s^p(\CX)\subseteq K_s^p(\CX').$$

The model pairings therefore induce a \inlineformula$$\QQ$$-linear map
$$\Phi_p:\widehat Z_s^p(X)\longrightarrow B(\CE^{n+1-p}(X),\RR).$$
If \inlineformula$$v\in\widehat Z_s^p(X)$$ is represented by \inlineformula$$i_*z$$ on \inlineformula$$\CX$$, then for \inlineformula$$w\in Z^{n+1-p}(X)$$ we put
$$\Phi_p(v)(w):=(z\cdot\ol w)_{\CX}.$$
By Lemma~\ref{lem:model change pairing}, the value is independent of the model representing \inlineformula$$v$$.
In the notation of \eqref{eq:vertical isometric embedding},
$$\Phi_p(v)=\Phi_{n+1-p,\CX}([z]).$$

By Proposition~\ref{prop:vertical supremum norm}, we obtain a seminorm
$$\|v\|_{\mathrm{ad}}:=\|\Phi_p(v)\|_*=\|[z]\|_{\mathrm{ad}}.$$
Its kernel is
$$K_s^p(X):=\ker\Phi_p=\overline{\{0\}}=\varinjlim_{\CX}K_s^p(\CX)\subseteq\widehat Z_s^p(X).$$
Indeed, by Definition~\ref{def:vertical pairing quotient},
$$\Phi_p(v)=0\quad\Longleftrightarrow\quad z\in K_{V,n+1-p}(\CX)\quad\Longleftrightarrow\quad i_*z\in K_s^p(\CX).$$
The exactness of filtered direct limits gives the isomorphisms
\begin{equation}\label{eq:separated vertical direct limit}
\widehat Z_s^p(X)/K_s^p(X)\simeq\varinjlim_{\CX}\bigl(Z_s^p(\CX)/K_s^p(\CX)\bigr)\simeq\varinjlim_{\CX}V_{n+1-p}(\CX).
\end{equation}
Both isomorphisms in \eqref{eq:separated vertical direct limit} are isometries by Proposition~\ref{prop:vertical supremum norm}.
Moreover,
$$\operatorname{Im}\Phi_p=\bigcup_{\CX}\operatorname{Im}\Phi_{n+1-p,\CX}.$$

By \eqref{eq:model change normalized function}, we can compute the distance between two vertical classes on any common refinement.
Thus the terms of a Cauchy sequence in \eqref{eq:separated vertical direct limit} may be represented on different models.

\begin{definition}\label{def:completion over all models}
We define \inlineformula$$\widehat Z_s^p(X)_{\mathrm{ad}}$$ as the completion of the normed quotient \eqref{eq:separated vertical direct limit}.
By Lemma~\ref{lem:Banach space of linear functionals} we have
\begin{equation}\label{eq:completion as uniform closure}
\widehat Z_s^p(X)_{\mathrm{ad}}=\overline{\operatorname{Im}\Phi_p}^{\,\|\cdot\|_*}\subseteq B(\CE^{n+1-p}(X),\RR).
\end{equation}
Under this identification \inlineformula$$\|v\|_{\mathrm{ad}}=\|v\|_*$$.
The map \inlineformula$$\Phi_p:\widehat Z_s^p(X)\to\widehat Z_s^p(X)_{\mathrm{ad}}$$ has dense image and kernel \inlineformula$$K_s^p(X)$$.
\end{definition}

This completion is independent of \inlineformula$$\CX_0$$.
Indeed, for two choices of \inlineformula$$\CX_0$$, the regular models dominating both form a cofinal system by the diagonal construction, and the norms agree there by \eqref{eq:model change normalized function}.

Since \inlineformula$$\QQ$$ is dense in \inlineformula$$\RR$$, the closure in \eqref{eq:completion as uniform closure} is a real Banach space.
Evaluation at \inlineformula$$w\in Z^{n+1-p}(X)$$ is continuous by \eqref{eq:operator norm on cycles}.

\begin{definition}\label{def:total cycle pushout}
For \inlineformula$$1\le p\le n+1$$ we define the group \inlineformula$$\widehat Z^p(X)_{\mathrm{ad}}$$ of adelic cycles as follows.
In \eqref{eq:direct limit model sequence} we replace the vertical group by its completion, i.e., we take the pushout along \inlineformula$$\Phi_p$$ of Definition~\ref{def:completion over all models}.
$$\begin{array}{ccccccccc}
0&\longrightarrow&\widehat Z_s^p(X)&\xrightarrow{i_*}&\widehat Z^p(X)&\xrightarrow{j^*}&Z^p(X)&\longrightarrow&0\\[3pt]
&&\big\downarrow{\scriptstyle\Phi_p}&&\big\downarrow{\scriptstyle q}&&\big\Vert&&\\[3pt]
0&\longrightarrow&\widehat Z_s^p(X)_{\mathrm{ad}}&\xrightarrow{i_{*,\mathrm{ad}}}&\widehat Z^p(X)_{\mathrm{ad}}&\xrightarrow{j_{\mathrm{ad}}^*}&Z^p(X)&\longrightarrow&0.
\end{array}$$
In other words, put
$$\Delta_p:\widehat Z_s^p(X)\longrightarrow\widehat Z_s^p(X)_{\mathrm{ad}}\oplus_{\QQ}\widehat Z^p(X),\qquad v\longmapsto(\Phi_p(v),-i_*(v)),$$
$$\widehat Z^p(X)_{\mathrm{ad}}:=\bigl(\widehat Z_s^p(X)_{\mathrm{ad}}\oplus_{\QQ}\widehat Z^p(X)\bigr)\big/\Delta_p\bigl(\widehat Z_s^p(X)\bigr).$$
If \inlineformula$$[u,b]$$ denotes the class of \inlineformula$$(u,b)$$ modulo \inlineformula$$\operatorname{Im}\Delta_p$$, the maps in the diagram are
$$i_{*,\mathrm{ad}}(u):=[u,0],\qquad q(b):=[0,b],\qquad j_{\mathrm{ad}}^*[u,b]:=j^*b.$$
The last map is well defined since \inlineformula$$j^*i_*=0$$.
For each regular model \inlineformula$$\CX$$, composing \inlineformula$$Z^p(\CX)\to\widehat Z^p(X)$$ with \inlineformula$$q$$ gives a map
$$q_\CX:Z^p(\CX)\longrightarrow\widehat Z^p(X)_{\mathrm{ad}}.$$
\end{definition}

In Definition~\ref{def:total cycle pushout} a vertical model cycle and its image in the completion represent the same adelic cycle,
$$q\circ i_*=i_{*,\mathrm{ad}}\circ\Phi_p.$$
To put a norm on \inlineformula$$\widehat Z^p(X)_{\mathrm{ad}}$$ we first split \inlineformula$$j^*$$.
We do this on \inlineformula$$\CX_0$$ and pull back the section.
In fact, for each \inlineformula$$\rho_\CX:\CX\to\CX_0$$ we have a commutative diagram with exact rows
$$\begin{array}{ccccccccc}
0&\longrightarrow&Z_s^p(\CX_0)&\incl&Z^p(\CX_0)&\xrightarrow{j^*}&Z^p(X)&\longrightarrow&0\\
&&\big\downarrow{\scriptstyle\rho_\CX^*}&&\big\downarrow{\scriptstyle\rho_\CX^*}&&\big\Vert&&\\
0&\longrightarrow&Z_s^p(\CX)&\incl&Z^p(\CX)&\xrightarrow{j^*}&Z^p(X)&\longrightarrow&0.
\end{array}$$
As in Remark~\ref{rem:closure and model pullback}, denote by \inlineformula$$c_0:Z^p(X)\to Z^p(\CX_0)$$ the \inlineformula$$\QQ$$-linear map given by closure and put
\begin{equation}\label{eq:reference compatible section}
s_\CX:Z^p(X)\longrightarrow Z^p(\CX),\qquad s_\CX(w):=\rho_\CX^*c_0(w).
\end{equation}
Proposition~\ref{prop:model cycle pullback} gives
$$j^*s_\CX=\id,\qquad\pi^*s_\CX=s_{\CX'}\quad\bigl(\pi:\CX'\to\CX\bigr).$$
Thus \eqref{eq:reference compatible section} defines a \inlineformula$$\QQ$$-linear section in the direct limit,
$$s:Z^p(X)\longrightarrow\widehat Z^p(X),\qquad j^*s=\id.$$
On \inlineformula$$\CX$$, the exact sequence \eqref{eq:model cycle sequence} splits via \inlineformula$$s_\CX$$.
Thus each \inlineformula$$b\in Z^p(\CX)$$ has a unique expression
\begin{equation}\label{eq:reference model decomposition}
b=i_*z+s_\CX(w),\qquad z\in\Ch_{n+1-p}(\CX_s),\quad w=j^*b\in Z^p(X).
\end{equation}
This splitting passes to the direct limit and then to the pushout, giving an isomorphism of \inlineformula$$\QQ$$-vector spaces
$$\widehat Z_s^p(X)_{\mathrm{ad}}\oplus_{\QQ}Z^p(X)\xrightarrow{\sim}\widehat Z^p(X)_{\mathrm{ad}},\qquad (u,w)\longmapsto[u,s(w)].$$
Indeed, given \inlineformula$$[u,b]$$, there is a unique \inlineformula$$v$$ with \inlineformula$$b-s(j^*b)=i_*v$$ by \eqref{eq:direct limit model sequence}.
The inverse is
$$[u,b]\longmapsto\bigl(u+\Phi_p(v),j^*b\bigr),\qquad b=i_*v+s(j^*b),\quad v\in\widehat Z_s^p(X).$$
Adding \inlineformula$$\Delta_p(a)$$ to the representative leaves the first coordinate unchanged, as
$$(u+\Phi_p(a))+\Phi_p(v-a)=u+\Phi_p(v),\qquad a\in\widehat Z_s^p(X).$$
The second is unchanged because \inlineformula$$j^*i_*=0$$.
Now \inlineformula$$[0,i_*v]=[\Phi_p(v),0]$$ shows that the maps are inverse to each other.

\begin{definition}\label{def:total adelic norm}
Let \inlineformula$$\widehat Z\in\widehat Z^p(X)_{\mathrm{ad}}$$ and \inlineformula$$Z=j_{\mathrm{ad}}^*\widehat Z$$.
Using the splitting \inlineformula$$q\circ s$$, we define the adelic norm by
$$\widehat Z=i_{*,\mathrm{ad}}u+q(s(Z)),\qquad \|\widehat Z\|_{\mathrm{ad}}:=\|u\|_{\mathrm{ad}}+\|Z\|.$$
For \inlineformula$$b=i_*z+s_\CX(w)$$ as in \eqref{eq:reference model decomposition}, this reads
\begin{equation}\label{eq:total model norm}
\norm{q_\CX(b)}_{\mathrm{ad}}=\norm{[z]}_{\mathrm{ad}}+\norm{w},\qquad[z]\in V_{n+1-p}(\CX),\quad w=j^*b.
\end{equation}
\end{definition}

In particular, the kernel \inlineformula$$\ker q_\CX$$ is determined by \eqref{eq:vertical left kernel}.

\begin{proposition}\label{prop:total completed exact sequence}
For each regular model \inlineformula$$\CX$$, the maps
$$q:\widehat Z^p(X)\longrightarrow\widehat Z^p(X)_{\mathrm{ad}},\qquad q_\CX:Z^p(\CX)\longrightarrow\widehat Z^p(X)_{\mathrm{ad}}$$
satisfy
$$\ker q=i_*(\ker\Phi_p)=i_*K_s^p(X),\qquad\ker q_\CX=K_s^p(\CX),$$
$$q_\CX\bigl(Z^p(\CX)\bigr)\simeq Z^p(\CX)/K_s^p(\CX).$$
For the image of \inlineformula$$Z^p(\CX)$$ we have an exact sequence of normed rational vector spaces
\begin{equation}\label{eq:fixed model completed exact sequence}
0\longrightarrow V_{n+1-p}(\CX)\longrightarrow q_\CX\bigl(Z^p(\CX)\bigr)\xrightarrow{j_{\mathrm{ad}}^*}Z^p(X)\longrightarrow0.
\end{equation}
Here the first map takes \inlineformula$$[z]$$ to \inlineformula$$q_\CX(i_*z)$$.
For arbitrary adelic cycles the corresponding exact sequence is
\begin{equation}\label{eq:limit completed exact sequence}
0\longrightarrow\widehat Z_s^p(X)_{\mathrm{ad}}\xrightarrow{i_{*,\mathrm{ad}}}\widehat Z^p(X)_{\mathrm{ad}}\xrightarrow{j_{\mathrm{ad}}^*}Z^p(X)\longrightarrow0.
\end{equation}
Both inclusions are isometric.
The quotient norm on \inlineformula$$Z^p(X)$$ agrees with the mass norm \eqref{eq:generic cycle mass norm} in \eqref{eq:limit completed exact sequence}.
This also holds in \eqref{eq:fixed model completed exact sequence} if \inlineformula$$\CX$$ dominates \inlineformula$$\CX_0$$.

The fibres of \inlineformula$$j_{\mathrm{ad}}^*$$ in \eqref{eq:limit completed exact sequence} are complete for \inlineformula$$\|\cdot\|_{\mathrm{ad}}$$.
Pullback embeds each model image isometrically in that of any refinement, and the union \inlineformula$$\bigcup_\CX q_\CX(Z^p(\CX))$$ is dense in \inlineformula$$\widehat Z^p(X)_{\mathrm{ad}}$$.
\end{proposition}

\begin{proof}
The splitting used in Definition~\ref{def:total adelic norm} proves the exactness of \eqref{eq:limit completed exact sequence}.
From \inlineformula$$[0,i_*v]=[\Phi_p(v),0]$$ we have \inlineformula$$\ker q=i_*(\ker\Phi_p)$$.
As \inlineformula$$j_{\mathrm{ad}}^*q_\CX=j^*$$, we need only compute \inlineformula$$\ker q_\CX$$ on vertical cycles.
For \inlineformula$$z\in\Ch_{n+1-p}(\CX_s)$$ we have, by \eqref{eq:vertical isometric embedding} and Definition~\ref{def:total adelic norm},
$$\|q_\CX(i_*z)\|_{\mathrm{ad}}=\|\Phi_{n+1-p,\CX}([z])\|_*=\|[z]\|_{\mathrm{ad}}.$$
If necessary, compute on a common regular refinement of \inlineformula$$\CX$$ and \inlineformula$$\CX_0$$, which leaves the norm unchanged by Lemma~\ref{lem:model change pairing}.
Thus \inlineformula$$\ker q_\CX=K_s^p(\CX)$$, and \eqref{eq:fixed model completed exact sequence} is the quotient of \eqref{eq:model cycle sequence} by this kernel.

By Definition~\ref{def:total adelic norm}, the inclusion \inlineformula$$i_{*,\mathrm{ad}}$$ is isometric and
$$\|j_{\mathrm{ad}}^*\widehat Z\|\le\|\widehat Z\|_{\mathrm{ad}},\qquad\|q(s(w))\|_{\mathrm{ad}}=\|w\|.$$
Thus the section realizes the quotient norm in \eqref{eq:limit completed exact sequence}.
If \inlineformula$$\CX$$ dominates \inlineformula$$\CX_0$$, then \inlineformula$$q(s(w))=q_\CX(s_\CX(w))$$ by \eqref{eq:reference compatible section}, so the same lift realizes the quotient norm in \eqref{eq:fixed model completed exact sequence}.

The fibre over \inlineformula$$w$$ in \eqref{eq:limit completed exact sequence} is the translate by \inlineformula$$q(s(w))$$ of the Banach space \inlineformula$$i_{*,\mathrm{ad}}(\widehat Z_s^p(X)_{\mathrm{ad}})$$, hence complete.
The model images satisfy
$$\bigcup_\CX q_\CX(Z^p(\CX))=q\bigl(\widehat Z^p(X)\bigr)\simeq\operatorname{Im}\Phi_p\oplus_{\QQ}Z^p(X).$$
This proves density by Definition~\ref{def:completion over all models}.
For any refinement \inlineformula$$\pi:\CX'\to\CX$$, the definition of the direct limit gives
$$q_{\CX'}(\pi^*b)=q_\CX(b),\qquad\norm{q_{\CX'}(\pi^*b)}_{\mathrm{ad}}=\norm{q_\CX(b)}_{\mathrm{ad}}.$$
\end{proof}

\begin{remark}[Independence of the ample polarization]\label{rem:polarization independence}
Let \inlineformula$$A$$ be another ample line bundle on \inlineformula$$X$$.
For \inlineformula$$0\le p\le n$$ we apply Lemma~\ref{lem:comparison of ample degrees} twice, interchanging the two polarizations.
There are constants \inlineformula$$c,C>0$$ depending only on \inlineformula$$H,A,p$$ such that
$$c\deg_H(w)\le\deg_A(w)\le C\deg_H(w)\qquad(w\in\CE^p(X)).$$
For the new norms \inlineformula$$\|w\|_A$$ and \inlineformula$$\|[z]\|_{\mathrm{ad}}^{A}$$, the definitions \eqref{eq:generic cycle mass norm} and \eqref{eq:vertical supremum norm} give
$$c\norm{w}\le\norm{w}_A\le C\norm{w},\qquad C^{-1}\norm{[z]}_{\mathrm{ad}}\le\norm{[z]}_{\mathrm{ad}}^{A}\le c^{-1}\norm{[z]}_{\mathrm{ad}}.$$
These inequalities hold for \inlineformula$$w\in Z^p(X)$$ and \inlineformula$$[z]\in V_p(\CX)$$ independently of \inlineformula$$\CX$$.
The same constants compare the operator norms on \inlineformula$$B(\CE^p(X),\RR)$$ by \eqref{eq:bounded linear functional norm}.
In particular, the three topologies are unchanged.

For a vertical cycle of codimension \inlineformula$$p$$ on the model, \inlineformula$$1\le p\le n+1$$, take the second inequality in dimension \inlineformula$$n+1-p$$.
It follows that the identity on \eqref{eq:separated vertical direct limit} extends uniquely to a topological isomorphism between the completions, compatible with \inlineformula$$\Phi_p$$ and pullback.

By \eqref{eq:vertical left kernel} neither \inlineformula$$K_s^p(\CX)$$ nor \inlineformula$$Z^p(\CX)/K_s^p(\CX)$$ involves a choice of polarization.
Keep \inlineformula$$\CX_0$$ and \inlineformula$$c_0$$ fixed in Definition~\ref{def:total adelic norm}.
The two summands of \eqref{eq:total model norm} have equivalent norms by the comparisons in dimensions \inlineformula$$n+1-p$$ and \inlineformula$$n-p$$, respectively, uniformly in the model.
If \inlineformula$$p=n+1$$, there is only the vertical summand.

The isomorphism of vertical completions and the identity on \inlineformula$$\widehat Z^p(X)$$ induce a homeomorphism of pushouts.
It commutes with \inlineformula$$q$$, \inlineformula$$i_{*,\mathrm{ad}}$$ and \inlineformula$$j_{\mathrm{ad}}^*$$, identifying \eqref{eq:fixed model completed exact sequence} and \eqref{eq:limit completed exact sequence} for the two polarizations.
\end{remark}

\begin{definition}[The nef cone and integrable adelic cycles]\label{def:total positive integrable cycles}
Let \inlineformula$$\CX$$ be a regular model and fix \inlineformula$$1\le p\le n+1$$.
By a Chern monomial of degree \inlineformula$$p$$ we mean
$$M=\prod_{j=1}^{\ell}c_{r_j}(E_j)\in\Ch^p(\CX),\qquad r_j\ge1,\qquad\sum_{j=1}^{\ell}r_j=p,$$
with \inlineformula$$E_j$$ globally generated vector bundles on \inlineformula$$\CX$$.
The empty product has degree zero.
We say that \inlineformula$$b\in Z^p(\CX)$$ is \emph{positive} if its Chow class is a finite sum of Chern monomials with nonnegative rational coefficients.
We denote the cone of such cycles by
$$Z^p(\CX)_+:=\left\{b\in Z^p(\CX):[b]=\sum_\nu a_\nu M_\nu,\quad a_\nu\in\QQ_{\ge0}\right\},$$
where each \inlineformula$$M_\nu$$ is a Chern monomial of degree \inlineformula$$p$$.
The coefficients of \inlineformula$$b$$ itself may be negative.

We define the nef cone by taking the closure in the norm of Definition~\ref{def:total adelic norm},
\begin{equation}\label{eq:Chern positive total adelic cone}
\widehat Z^p(X)_{\mathrm{nef}}:=\overline{\bigcup_\CX q_\CX\bigl(Z^p(\CX)_+\bigr)}^{\,\|\cdot\|_{\mathrm{ad}}}\ \subseteq\ \widehat Z^p(X)_{\mathrm{ad}}.
\end{equation}
A difference of two nef cycles is called integrable.
We put
\begin{equation}\label{eq:Chern total integrable cycles}
\widehat Z^p(X)_{\mathrm{int}}:=\widehat Z^p(X)_{\mathrm{nef}}-\widehat Z^p(X)_{\mathrm{nef}},
\end{equation}
\begin{equation}\label{eq:Chern total integrable decomposition norm}
\|\widehat Z\|_{\mathrm{int}}:=\inf_{\widehat Z=\widehat Z_+-\widehat Z_-,\ \widehat Z_\pm\in\widehat Z^p(X)_{\mathrm{nef}}}\bigl(\|\widehat Z_+\|_{\mathrm{ad}}+\|\widehat Z_-\|_{\mathrm{ad}}\bigr).
\end{equation}
\end{definition}

Pullback preserves global generation and commutes with Chern classes, so \inlineformula$$\pi^*Z^p(\CX)_+\subseteq Z^p(\CX')_+$$.
Adding positive cycles on a common refinement shows that the union in \eqref{eq:Chern positive total adelic cone} and its closure are convex cones over \inlineformula$$\QQ$$.

Adding decompositions gives the triangle inequality for \eqref{eq:Chern total integrable decomposition norm}.
For homogeneity over \inlineformula$$\QQ$$ multiply both terms by the absolute value of the scalar and interchange them if it is negative.
The adelic triangle inequality gives
$$\|\widehat Z\|_{\mathrm{ad}}\le\|\widehat Z\|_{\mathrm{int}}.$$
Equality holds for nef cycles by taking \inlineformula$$\widehat Z=\widehat Z-0$$.

To see that every model cycle is integrable, it suffices to decompose its Chow class.

\begin{lemma}\label{lem:signed Chern presentation}
On a regular projective model, the Chern monomials of Definition~\ref{def:total positive integrable cycles} span the rational Chow group in each codimension.
\end{lemma}

\begin{proof}
By \eqref{eq:cycle dimension and codimension} and \cite[Lemma~42.58.1]{StacksProject}, Chern classes of vector bundles generate the rational Chow ring.

Fix an ample globally generated line bundle \inlineformula$$A$$ on \inlineformula$$\CX$$.
Given a vector bundle \inlineformula$$E$$ on \inlineformula$$\CX$$, we can choose \inlineformula$$m$$ sufficiently large so that \inlineformula$$F=E\otimes A^{\otimes m}$$ is globally generated.
The formula for tensoring with a line bundle \cite[Example~3.2.2 and \S20.1]{Fulton1998IntersectionTheory}, applied to \inlineformula$$E=F\otimes A^{\otimes(-m)}$$, gives
$$c_j(E)=\sum_{i=0}^j\binom{\rank(E)-i}{j-i}c_i(F)(-m c_1(A))^{j-i},\qquad 0\le j\le\rank E.$$
\end{proof}

Given \inlineformula$$b\in Z^q(\CX)$$, separate the positive and negative coefficients in Lemma~\ref{lem:signed Chern presentation} and write \inlineformula$$[b]=x_+-x_-$$.
Choose any representative \inlineformula$$b_+$$ of \inlineformula$$x_+$$.
If we put \inlineformula$$b_-=b_+-b$$, then \inlineformula$$[b_-]=x_-$$ and
$$b_\pm\in Z^q(\CX)_+,\qquad b=b_+-b_-\ \text{in } Z^q(\CX),\qquad j^*b=j^*b_+-j^*b_-.$$
Hence \inlineformula$$q_\CX(b)=q_\CX(b_+)-q_\CX(b_-)$$ is integrable.

\begin{definition}\label{def:vertical integrable adelic cycles}
For \inlineformula$$1\le p\le n+1$$, a vertical cycle is integrable if its image belongs to \inlineformula$$\widehat Z^p(X)_{\mathrm{int}}$$ under the inclusion in \eqref{eq:limit completed exact sequence}.
Thus
\begin{equation}\label{eq:completed integrable vertical classes}
\widehat Z_s^p(X)_{\mathrm{int}}:=i_{*,\mathrm{ad}}^{-1}\!\left(\widehat Z^p(X)_{\mathrm{int}}\right).
\end{equation}
Under \inlineformula$$i_{*,\mathrm{ad}}$$ this is the kernel of \inlineformula$$j_{\mathrm{ad}}^*$$ on integrable cycles.
We give it the norm induced by \eqref{eq:Chern total integrable decomposition norm},
\begin{equation}\label{eq:integrable decomposition norm}
\|v\|_{\mathrm{int}}:=\|i_{*,\mathrm{ad}}v\|_{\mathrm{int}}.
\end{equation}
In computing this norm we take all nef decompositions \inlineformula$$i_{*,\mathrm{ad}}v=\widehat Z_+-\widehat Z_-$$.
The two terms necessarily have the same generic cycle, since \inlineformula$$j_{\mathrm{ad}}^*i_{*,\mathrm{ad}}=0$$.
\end{definition}

Since cycles on \inlineformula$$X$$ have rational coefficients, we cannot in general multiply the two nef terms separately by a real scalar.
Instead, we vary the difference within a fixed fibre.

\begin{proposition}\label{prop:integrable decomposition norm}
For \inlineformula$$1\le p\le n+1$$ the group \inlineformula$$\widehat Z_s^p(X)_{\mathrm{int}}$$ is a real normed vector space with respect to \eqref{eq:integrable decomposition norm}, and
$$\|v\|_{\mathrm{ad}}\le\|v\|_{\mathrm{int}}.$$
We have an exact sequence of rational vector spaces
\begin{equation}\label{eq:integrable kernel exact sequence}
0\longrightarrow\widehat Z_s^p(X)_{\mathrm{int}}\xrightarrow{i_{*,\mathrm{ad}}}\widehat Z^p(X)_{\mathrm{int}}\xrightarrow{j_{\mathrm{ad}}^*}Z^p(X)\longrightarrow0.
\end{equation}
Every vertical model cycle has image in \inlineformula$$\widehat Z_s^p(X)_{\mathrm{int}}$$.
In top degree we have
\begin{equation}\label{eq:top degree inherited kernel}
\widehat Z^{n+1}(X)_{\mathrm{nef}}=\widehat Z^{n+1}(X)_{\mathrm{int}}=\widehat Z^{n+1}(X)_{\mathrm{ad}}.
\end{equation}
In particular, all cycles in this degree are vertical and form a real Banach space with
$$\widehat Z_s^{n+1}(X)_{\mathrm{int}}=\widehat Z_s^{n+1}(X)_{\mathrm{ad}},\qquad\|v\|_{\mathrm{int}}=\|v\|_{\mathrm{ad}}.$$
\end{proposition}

\begin{proof}
Since \inlineformula$$i_{*,\mathrm{ad}}$$ is an isometry, the asserted inequality is just \inlineformula$$\|\widehat Z\|_{\mathrm{ad}}\le\|\widehat Z\|_{\mathrm{int}}$$ for a vertical cycle.
The norm is already homogeneous over \inlineformula$$\QQ$$.

To prove homogeneity over the reals, write
$$i_{*,\mathrm{ad}}v=\widehat Z_+-\widehat Z_-,\qquad j_{\mathrm{ad}}^*\widehat Z_+=j_{\mathrm{ad}}^*\widehat Z_-=w.$$
Given \inlineformula$$\lambda\ge0$$ real, fix a rational number \inlineformula$$r>\lambda$$.
In the fibre over \inlineformula$$rw$$ consider the two cycles
$$\widehat W_\pm:=\frac r2(\widehat Z_++\widehat Z_-)\pm\frac\lambda2 i_{*,\mathrm{ad}}v.$$
Replace \inlineformula$$\lambda$$ by a rational number \inlineformula$$0\le t<r$$.
The coefficients of \inlineformula$$\widehat Z_+$$ and \inlineformula$$\widehat Z_-$$ are then \inlineformula$$(r\pm t)/2$$ and \inlineformula$$(r\mp t)/2$$, both nonnegative.
These nef cycles lie over \inlineformula$$rw$$.
As \inlineformula$$t$$ tends to \inlineformula$$\lambda$$ through rational values, their limits in this fibre are \inlineformula$$\widehat W_+$$ and \inlineformula$$\widehat W_-$$.
Since the cone is closed,
$$\widehat W_\pm\in\widehat Z^p(X)_{\mathrm{nef}},\qquad \widehat W_+-\widehat W_-=\lambda i_{*,\mathrm{ad}}v.$$
Applying the triangle inequality before taking the limit gives
$$\|\widehat W_+\|_{\mathrm{ad}}+\|\widehat W_-\|_{\mathrm{ad}}\le r(\|\widehat Z_+\|_{\mathrm{ad}}+\|\widehat Z_-\|_{\mathrm{ad}}).$$
Take the infimum first over rational \inlineformula$$r>\lambda$$, then over all decompositions of \inlineformula$$i_{*,\mathrm{ad}}v$$.
This gives \inlineformula$$\|\lambda v\|_{\mathrm{int}}\le\lambda\|v\|_{\mathrm{int}}$$.
If \inlineformula$$\lambda>0$$, we get the opposite inequality by applying the same estimate to \inlineformula$$\lambda v$$ with scalar \inlineformula$$1/\lambda$$.
For \inlineformula$$\lambda=0$$ both sides vanish.
For negative scalars interchange the two terms.

By Definition~\ref{def:vertical integrable adelic cycles} and \eqref{eq:limit completed exact sequence} it remains to check surjectivity in \eqref{eq:integrable kernel exact sequence}.
Lemma~\ref{lem:signed Chern presentation} and the decomposition following it imply that all model cycles are integrable, including the vertical ones.
Thus taking closures gives an integrable lift of any cycle on \inlineformula$$X$$.

Suppose now that \inlineformula$$p=n+1$$ and let
$$\gamma:=\Phi_{n+1}\bigl(i_*(c_1(\CH|_{(\CX_0)_s})^n\cap[(\CX_0)_s])\bigr).$$
The special fibre \inlineformula$$(\CX_0)_s$$ is principal.
By the projection formula the cycle defining \inlineformula$$\gamma$$ has zero Chow class, so both it and its negative are positive by Definition~\ref{def:total positive integrable cycles}.
On the other hand, since \inlineformula$$\CX_0$$ is flat and projective over \inlineformula$$R$$, the degrees of the two fibres with respect to \inlineformula$$\CH$$ agree.
From \inlineformula$$\CH_\eta\simeq H^{\otimes e}$$ and \eqref{eq:vertical supremum norm} we get
$$\|\gamma\|_{\mathrm{ad}}=\frac{\deg_k\bigl(c_1(\CH|_{(\CX_0)_s})^n\cap[(\CX_0)_s]\bigr)}{\deg_H(X)}=e^n>0.$$
Since \inlineformula$$[X]$$ generates \inlineformula$$Z^0(X)$$, the completion is at most one-dimensional.
By \eqref{eq:completion as uniform closure} the nonzero class \inlineformula$$\gamma$$ thus spans \inlineformula$$\widehat Z_s^{n+1}(X)_{\mathrm{ad}}$$ over \inlineformula$$\RR$$.
The nef cone contains \inlineformula$$\pm i_{*,\mathrm{ad}}\gamma$$ and, by closure, all real multiples of \inlineformula$$i_{*,\mathrm{ad}}\gamma$$.
Moreover,
$$Z^{n+1}(X)=0.$$
Thus \eqref{eq:limit completed exact sequence} gives \eqref{eq:top degree inherited kernel}.
The norms agree since every cycle in this degree is nef.
\end{proof}

\begin{definition}\label{def:finite adelic Chow}
Let \inlineformula$$1\le p\le n+1$$.
For each regular model \inlineformula$$\CX$$ of \inlineformula$$X$$, let \inlineformula$$D$$ run through the integral closed subschemes of codimension \inlineformula$$p-1$$.
We denote by \inlineformula$$\widehat R^p(X)$$ the rational vector space generated by \inlineformula$$q_\CX(\div_D f)$$ for all \inlineformula$$\CX,D$$ and \inlineformula$$f\in K(D)^\times$$.
The adelic Chow groups are defined by
$$\widehat\Ch^p(X)_{\mathrm{int}}:=\widehat Z^p(X)_{\mathrm{int}}/\widehat R^p(X),\qquad \widehat\Ch^p(X)_{\mathrm{ad}}:=\widehat Z^p(X)_{\mathrm{ad}}/\widehat R^p(X).$$
\end{definition}

Since principal divisors on vertical subschemes already vanish in \inlineformula$$Z^p(\CX)$$, those on horizontal subschemes generate the kernel of \inlineformula$$Z^p(\CX)\to\Ch^p(\CX)$$.
Pull a finite sum of such divisors back to a common model.
Its Chow class is zero by \eqref{eq:ordinary class of partial pullback}, so the sum and its negative are positive by Definition~\ref{def:total positive integrable cycles}.
In particular \inlineformula$$\widehat R^p(X)\subseteq\widehat Z^p(X)_{\mathrm{int}}$$.
The quotient is by \inlineformula$$\widehat R^p(X)$$ itself, without taking the closure.

\Needspace{24\baselineskip}

\subsection{Intersection with integrable cycles}\label{sec:positivity}

It remains to extend the intersection of Proposition~\ref{prop:proper intersection in the model direct limit} from model cycles to adelic cycles.
For this we shall first consider the case where one factor is vertical.

\begin{thm}\label{prop:integrable intersection with fixed generic cycles}
Let \inlineformula$$p,q\ge1$$ and \inlineformula$$p+q\le n+1$$.
If \inlineformula$$Z=j_{\mathrm{ad}}^*\widehat Z$$ and \inlineformula$$W=j_{\mathrm{ad}}^*\widehat W$$ intersect properly on \inlineformula$$X$$, the intersection of model cycles extends to the pairings
$$\widehat Z^p(X)_{\mathrm{int}}\underset{\mathrm{proper}}{\times}\widehat Z^q(X)_{\mathrm{ad}}\longrightarrow\widehat Z^{p+q}(X)_{\mathrm{ad}},\qquad(\widehat Z,\widehat W)\longmapsto\widehat Z\cdot\widehat W,$$
$$\widehat Z^p(X)_{\mathrm{int}}\underset{\mathrm{proper}}{\times}\widehat Z^q(X)_{\mathrm{int}}\longrightarrow\widehat Z^{p+q}(X)_{\mathrm{int}}.$$
The pairings are \inlineformula$$\QQ$$-bilinear whenever defined, and \inlineformula$$j_{\mathrm{ad}}^*(\widehat Z\cdot\widehat W)=Z\cdot W$$.
On the fibres over \inlineformula$$Z,W$$ we have joint continuity for
$$(\|\cdot\|_{\mathrm{int}},\|\cdot\|_\lambda)\longrightarrow\|\cdot\|_\lambda,\qquad\lambda=\mathrm{ad},\mathrm{int},\ \text{respectively}.$$

If both cycles are integrable their product is commutative.
If only \inlineformula$$\widehat Z$$ is integrable we set \inlineformula$$\widehat W\cdot\widehat Z:=\widehat Z\cdot\widehat W$$.
Suppose that three generic cycles meet properly in pairs and all together, and that the sum of their codimensions is at most \inlineformula$$n+1$$.
The two orders of intersection give the same product whenever two of the three adelic lifts are integrable.

Modulo rational equivalence, \inlineformula$$\widehat\Ch^*(X)_{\mathrm{int}}$$ is a commutative graded \inlineformula$$\QQ$$-algebra and \inlineformula$$\widehat\Ch^*(X)_{\mathrm{ad}}$$ is a graded module over it.
These assertions hold also after extension of scalars to \inlineformula$$\RR$$.
\end{thm}

To see how the product depends on the lift of \inlineformula$$W$$, consider two lifts on a regular model \inlineformula$$\CX$$.
Their difference is of the form \inlineformula$$i_*z$$ with \inlineformula$$z\in\Ch_{n+1-q}(\CX_s)$$.
By Proposition~\ref{prop:intersection on a regular model} and \eqref{eq:Chow action grading},
$$b\cdot i_*z=i_*\bigl(i^*[b]\cap z\bigr),\qquad i^*[b]\cap z\in\Ch_{n+1-p-q}(\CX_s),\qquad b\in Z^p(\CX).$$
If \inlineformula$$p+q=n+1$$, the intersection on the special fibre is a zero cycle, and we may take its degree over \inlineformula$$k$$.
The restriction map
\begin{equation}\label{eq:model restriction operation}
i^*:Z^p(\CX)\longrightarrow\Ch^p(\CX_s),\qquad b\longmapsto i^*[b]
\end{equation}
commutes with pullback.
Indeed, for a morphism \inlineformula$$\pi:\CX'\to\CX$$ of regular models, \eqref{eq:ordinary class of partial pullback} gives
\begin{equation}\label{eq:model restriction compatibility}
i'^*[\pi^*b]=\pi_s^*(i^*[b])\quad\text{in }\Ch^p(\CX'_s).
\end{equation}
Thus \eqref{eq:model restriction operation} induces \inlineformula$$i^*:\widehat Z^p(X)\to\varinjlim_\CX\Ch^p(\CX_s)$$.

The seminorm in \eqref{eq:vertical supremum norm} is defined by intersection with horizontal closures.
To estimate the effect of intersecting with \inlineformula$$c_1(L)$$, we must therefore choose a divisor whose intersection with a given closure has no vertical component.

\begin{lemma}\label{lem:horizontal divisor representative}
Fix \inlineformula$$1\le p\le n$$ and a globally generated line bundle \inlineformula$$L$$ on \inlineformula$$\CX$$.
Let \inlineformula$$w\in\CE^{p-1}(X)$$.
There is an effective rational cycle \inlineformula$$u\in Z^p(X)$$ such that
$$[\ol u]=c_1(L)\cap[\ol w]\quad\text{in }\Ch^p(\CX),\qquad \deg_H(u)=\deg_K\bigl(c_1(L_\eta)c_1(H)^{n-p}\cap[w]\bigr).$$
\end{lemma}

\begin{proof}
Since closure and intersection with \inlineformula$$c_1(L)$$ are additive, it suffices to assume that \inlineformula$$w=[W]$$ for an integral closed subscheme \inlineformula$$W\subseteq X$$.
A surjection \inlineformula$$\CO_\CX^{\oplus(N+1)}\twoheadrightarrow L$$ defines a morphism \inlineformula$$f:\CX\to\BP_R^N$$ with \inlineformula$$L\simeq f^*\CO(1)$$.
Choose a closed point of \inlineformula$$f(B)$$ for each irreducible component \inlineformula$$B$$ of \inlineformula$$(\ol W)_s$$.
Denote by \inlineformula$$P$$ the reduced union of these points.
By Serre vanishing the restriction map to these points is surjective in sufficiently high degree over \inlineformula$$k$$.
Lifting the coefficients to \inlineformula$$R$$, we obtain for \inlineformula$$m\gg0$$ a surjection
$$H^0(\BP_R^N,\CO(m))\longrightarrow H^0(P,\CO(m)|_P).$$
Choose a section \inlineformula$$\widetilde s$$ of \inlineformula$$\CO(m)$$ which does not vanish at any point of \inlineformula$$P$$.
Then \inlineformula$$\sigma=(f^*\widetilde s)|_{\ol W}$$ is nonzero at the generic point of each \inlineformula$$B$$, so that \inlineformula$$\div_{\ol W}(\sigma)$$ is horizontal.

For \inlineformula$$\iota:\ol W\hookrightarrow\CX$$ put \inlineformula$$u=m^{-1}\iota_{\eta,*}\div_W(\sigma_\eta)$$.
The multiplicity of each horizontal component is unchanged on passage to the generic fibre, whence
$$\ol u=m^{-1}\iota_*\div_{\ol W}(\sigma).$$
By the projection formula, \inlineformula$$[\ol u]=m^{-1}c_1(L^{\otimes m})\cap[\ol w]=c_1(L)\cap[\ol w]$$.
Restriction to \inlineformula$$X$$ followed by intersection with \inlineformula$$c_1(H)^{n-p}$$ gives the degree formula.

The same argument applies to a globally generated line bundle on any flat projective integral \inlineformula$$R$$-scheme.
\end{proof}

\begin{lemma}\label{lem:horizontal Chern representatives}
Let \inlineformula$$M\in\Ch^p(\CX)$$ be a Chern monomial as in Definition~\ref{def:total positive integrable cycles}, where \inlineformula$$0\le p\le n$$, and let \inlineformula$$\rho:\CY\to\CX$$ be a morphism of regular models.
Let \inlineformula$$w\in Z^r(X)$$ be an effective cycle with \inlineformula$$r+p\le n$$.
Then there is an effective rational cycle \inlineformula$$u\in Z^{r+p}(X)$$ such that
$$[\overline u^{\,\CY}]=\rho^*M\cap[\overline w^{\,\CY}],\qquad\deg_H(u)=\deg_K\bigl(M_\eta c_1(H)^{n-r-p}\cap[w]\bigr).$$
More generally, write \inlineformula$$x\in\Ch^p(\CX)$$ as a signed sum \inlineformula$$x=\sum_\nu a_\nu M_\nu$$ of Chern monomials.
Let \inlineformula$$q=n+1-p$$ and take \inlineformula$$\alpha\in\Ch_{n+1-q}(\CY_s)=\Ch_p(\CY_s)$$.
Then \inlineformula$$(i_\CY^*\rho^*x)\cap\alpha$$ has dimension zero and satisfies
\begin{equation}\label{eq:uniform scalar Chern bound}
\left|\deg_k\bigl((i_\CY^*\rho^*x)\cap\alpha\bigr)\right|\le\left(\sum_\nu|a_\nu|\deg_H(M_{\nu,\eta})\right)\|[\alpha]\|_{\mathrm{ad}}.
\end{equation}
Here \inlineformula$$\deg_H(M_{\nu,\eta})=\deg_K\bigl(M_{\nu,\eta}c_1(H)^{n-p}\cap[X]\bigr)$$, so the bound is independent of \inlineformula$$\CY$$.
\end{lemma}

\begin{proof}
Let \inlineformula$$E$$ be a globally generated bundle on a flat projective integral \inlineformula$$R$$-scheme \inlineformula$$W$$.
Choose an exact sequence
$$0\longrightarrow G\longrightarrow\CO_W^{\oplus N}\longrightarrow E\longrightarrow0,\qquad t=\rank G>0.$$
Dualizing, we see that \inlineformula$$G^\vee$$ is globally generated.
The same holds for \inlineformula$$\CO(1)$$ on the projective bundle \inlineformula$$\varpi:\BP(G^\vee)\to W$$.
With \inlineformula$$\xi=c_1(\CO(1))$$, the projective bundle formula and the Whitney formula read
$$\varpi_*(\xi^{t-1+j}\cap[\BP(G^\vee)])=(c(G)^{-1})_j\cap[W]=c_j(E)\cap[W].$$

Let \inlineformula$$0\le j<\dim W$$.
Lemma~\ref{lem:horizontal divisor representative} allows us to cut \inlineformula$$t-1+j$$ times without introducing vertical components.
In fact, each component, taken with its reduced structure, is projective over \inlineformula$$R$$ and flat since its local rings are torsion free over \inlineformula$$R$$.
Moreover, \inlineformula$$\CO(1)$$ restricts to a globally generated line bundle on it.
We are left with an effective horizontal cycle of dimension \inlineformula$$(\dim W+t-1)-(t-1+j)=\dim W-j$$.
Components whose image has smaller dimension disappear under pushforward.
For each remaining component, \inlineformula$$\varpi_*$$ multiplies its coefficient by the degree of the extension of function fields.

On each component of \inlineformula$$\overline w^{\,\CY}$$ we repeat this construction for the successive factors of \inlineformula$$\rho^*M$$.
We obtain an effective horizontal cycle of dimension \inlineformula$$n+1-r-p\ge1$$, hence the closure of an effective cycle \inlineformula$$u$$ on the generic fibre.
Restricting to \inlineformula$$X$$ gives the asserted degree.

In particular, for \inlineformula$$w=[X]$$ and \inlineformula$$M=M_\nu$$ we obtain \inlineformula$$[\overline{u_\nu}^{\,\CY}]=\rho^*M_\nu$$ by \eqref{eq:cycle dimension and codimension}.
It follows from \eqref{eq:vertical supremum norm} that
$$\left|\deg_k\bigl((i_\CY^*\rho^*M_\nu)\cap\alpha\bigr)\right|=\left|(\alpha\cdot\overline{u_\nu}^{\,\CY})_\CY\right|\le\deg_H(M_{\nu,\eta})\|[\alpha]\|_{\mathrm{ad}}.$$
Multiplying by \inlineformula$$|a_\nu|$$ and summing gives \eqref{eq:uniform scalar Chern bound}.
\end{proof}

For the other degrees we need a bound for \inlineformula$$\deg_H(u)$$ which is uniform in the model and involves only \inlineformula$$\deg_H(M_\eta)$$ and \inlineformula$$\deg_H(w)$$.

Let \inlineformula$$N_j(X)_\RR$$ denote the space of real cycles of dimension \inlineformula$$j$$ modulo numerical equivalence, and let \inlineformula$$N^p(X)_\RR$$ be the dual of \inlineformula$$N_p(X)_\RR$$ under the intersection pairing.
Let \inlineformula$$\overline{\operatorname{Eff}}_j(X)\subseteq N_j(X)_\RR$$ be the closed cone generated by effective cycles.
Write \inlineformula$$\operatorname{Nef}^p(X)\subseteq N^p(X)_\RR$$ for the dual cone of \inlineformula$$\overline{\operatorname{Eff}}_p(X)$$.

\begin{lemma}\label{lem:uniform numerical cap degree}
Let \inlineformula$$1\le p\le n$$, \inlineformula$$1\le q\le n+1-p$$ and \inlineformula$$h=c_1(H)$$.
There is a constant \inlineformula$$C_{p,q,X,H}$$ such that for all \inlineformula$$\beta\in\operatorname{Nef}^p(X)$$ and \inlineformula$$\gamma\in\overline{\operatorname{Eff}}_{p+q-1}(X)$$,
\begin{equation}\label{eq:uniform numerical cap degree}
0\le\beta\cdot h^{q-1}\cdot\gamma\le C_{p,q,X,H}\bigl(\beta\cdot h^{n-p}\cap[X]\bigr)\bigl(h^{p+q-1}\cdot\gamma\bigr).
\end{equation}
\end{lemma}

\begin{proof}
Suppose first that \inlineformula$$K$$ is algebraically closed.
By \cite[Theorem~1.4(ii)]{FulgerLehmann2017PositiveCones}, the class \inlineformula$$h^{n-p}\cap[X]$$ belongs to the interior of \inlineformula$$\overline{\operatorname{Eff}}_p(X)$$.
Moreover, the degree with respect to an ample class agrees on the pseudoeffective cone with a norm~\cite[Corollary~3.16]{FulgerLehmann2017PositiveCones}.
Thus the two sets
$$\{\beta\in\operatorname{Nef}^p(X):\beta\cdot h^{n-p}\cap[X]=1\},\qquad\{\gamma\in\overline{\operatorname{Eff}}_{p+q-1}(X):h^{p+q-1}\cdot\gamma=1\}$$
are closed and bounded.
Since the product of these sets is compact, the pairing has a maximum on it.
By homogeneity this gives the upper bound in \eqref{eq:uniform numerical cap degree}.
The lower bound follows from the pseudoeffectivity of \inlineformula$$h^{q-1}\cdot\gamma$$.

For an arbitrary ground field \inlineformula$$K$$, we may suppose by linearity and continuity in \inlineformula$$\gamma$$ that \inlineformula$$\gamma=[W]$$ with \inlineformula$$W$$ integral.
Since extension of the ground field preserves intersection degrees, the rank of the intersection pairing is bounded by its rank over \inlineformula$$\overline K$$, which is finite by \cite[\S2.1.2]{FulgerLehmann2017PositiveCones}.
The classes of codimension \inlineformula$$p$$ separate points of \inlineformula$$N_p(X)_\RR$$ and therefore span its dual.
We may thus represent \inlineformula$$\beta$$ by a real cycle class.

Every integral \inlineformula$$p$$-dimensional \inlineformula$$V\subseteq X_{\overline K}$$ descends to \inlineformula$$V_L\subseteq X_L$$ over a finite extension \inlineformula$$L/K$$.
For \inlineformula$$\pi_L:X_L\to X$$ the projection formula gives
$$\beta_{\overline K}\cdot[V]=\deg_L(\beta_L\cap[V_L])=[L:K]^{-1}\beta\cdot(\pi_L)_*[V_L]\ge0.$$
Flat pullback counts the lengths at the generic points, so this equality holds also for an inseparable extension.

On the disjoint components \inlineformula$$X_i$$ of \inlineformula$$X_{\overline K}$$ denote the restrictions by \inlineformula$$h_i,\beta_i,\gamma_i$$.
Since \inlineformula$$\beta_i$$ is nef and \inlineformula$$\gamma_i$$ is effective, \inlineformula$$A_i=\beta_i\cdot h_i^{n-p}\cap[X_i]$$ and \inlineformula$$B_i=h_i^{p+q-1}\cdot\gamma_i$$ are nonnegative.
The algebraically closed case gives
$$0\le\beta\cdot h^{q-1}\cdot\gamma=\sum_i\beta_i\cdot h_i^{q-1}\cdot\gamma_i\le\sum_i C_i A_iB_i\le(\max_i C_i)\Bigl(\sum_i A_i\Bigr)\Bigl(\sum_i B_i\Bigr).$$
Since field extension preserves degrees, \inlineformula$$\sum_i A_i$$ and \inlineformula$$\sum_i B_i$$ are the two degrees in \eqref{eq:uniform numerical cap degree}.
\end{proof}

\begin{proposition}\label{prop:bounded model cap action}
Let \inlineformula$$x\in\Ch^p(\CX)$$ with \inlineformula$$1\le p\le n$$.
The product with \inlineformula$$x$$ leaves the kernel \eqref{eq:vertical left kernel} invariant on all regular models over \inlineformula$$\CX$$ and defines bounded linear maps
$$T_x:\widehat Z_s^q(X)_{\mathrm{ad}}\longrightarrow\widehat Z_s^{p+q}(X)_{\mathrm{ad}},\qquad1\le q\le n+1-p.$$
We let the unit act as the identity and put the maps equal to zero for \inlineformula$$p+q>n+1$$.
If \inlineformula$$x$$ belongs to the cone generated by Chern monomials, we have
\begin{equation}\label{eq:uniform Chern cap estimate}
\|T_xv\|_{\mathrm{ad}}\le C_{p,q,X,H}\deg_H(x_\eta)\|v\|_{\mathrm{ad}},\qquad x=\sum_\nu a_\nu M_\nu,\quad a_\nu\ge0.
\end{equation}
If \inlineformula$$p+q=n+1$$, we can take \inlineformula$$C_{p,q,X,H}=1/\deg_H(X)$$.
For a signed sum \inlineformula$$x=\sum_\nu a_\nu M_\nu$$, use \inlineformula$$\sum_\nu |a_\nu|\deg_H(M_{\nu,\eta})$$ in place of \inlineformula$$\deg_H(x_\eta)$$.
Neither estimate depends on the model dominating the given one.
Multiplication of Chow classes induces composition of the operators, which consequently commute.
If \inlineformula$$b\in Z^p(\CX)$$ and \inlineformula$$c\in Z^p(\CY)$$, then
$$q_\CX(b)=q_\CY(c)\quad\Longrightarrow\quad T_{[b]}=T_{[c]}.$$
\end{proposition}

\begin{proof}
We work on a regular model \inlineformula$$\rho:\CY\to\CX$$.
Let \inlineformula$$z\in\Ch_{n+1-q}(\CY_s)$$ and \inlineformula$$w\in\CE^{n+1-p-q}(X)$$.
For a Chern monomial \inlineformula$$M$$ we first intersect its pullback with the horizontal closure.
In fact, by Lemma~\ref{lem:horizontal Chern representatives} there exists an effective cycle \inlineformula$$u\in Z^{n+1-q}(X)$$ such that
$$[\overline u^{\,\CY}]=\rho^*M\cap[\overline w^{\,\CY}].$$
The same construction for any integral subvariety of dimension \inlineformula$$p$$ shows that \inlineformula$$M_\eta$$ is nef.
Since \inlineformula$$\dim w=p+q-1$$, by Lemma~\ref{lem:uniform numerical cap degree} we have
$$\deg_H(u)\le C_{p,q,X,H}\deg_H(M_\eta)\deg_H(w).$$
On the other hand, associativity of the intersection with supports and \eqref{eq:continuous intersection bound} give
$$\left|\bigl(((i_\CY^*\rho^*M)\cap z)\cdot\overline w^{\,\CY}\bigr)_\CY\right|=\left|(z\cdot\overline u^{\,\CY})_\CY\right|\le\|[z]\|_{\mathrm{ad}}\deg_H(u).$$
Taking the supremum after division by \inlineformula$$\deg_H(w)$$ gives the bound for a monomial by \eqref{eq:vertical supremum norm}.
When \inlineformula$$p+q=n+1$$, the only integral subvariety in the supremum is \inlineformula$$[X]$$.
In this case \eqref{eq:uniform scalar Chern bound} gives \inlineformula$$C_{p,q,X,H}=1/\deg_H(X)$$.
We multiply the respective estimates by \inlineformula$$|a_\nu|$$ and add to get the assertion for \inlineformula$$x$$ (Lemma~\ref{lem:signed Chern presentation}).

In particular the action of \inlineformula$$\rho^*x$$ sends \inlineformula$$K_{V,n+1-q}(\CY)$$ into \inlineformula$$K_{V,n+1-p-q}(\CY)$$.
For \inlineformula$$\pi:\CY'\to\CY$$ we have by \eqref{eq:cap pullback compatibility}
$$\pi_s^!\bigl((i_\CY^*\rho^*x)\cap z\bigr)=(i_{\CY'}^*(\rho\circ\pi)^*x)\cap\pi_s^!z.$$
Thus the product is defined on the direct limit \eqref{eq:separated vertical direct limit} and, by the uniform estimate, on its completion.
To check the formula for composition, it suffices by continuity to take a vertical model class.
We can then form both intersections on a common model, where the formula is just associativity.

To prove the last assertion, pull \inlineformula$$b$$ and \inlineformula$$c$$ back to one model and take the difference.
We need only prove that \inlineformula$$q_\CX(b)=0$$ implies \inlineformula$$T_{[b]}=0$$.
By Proposition~\ref{prop:total completed exact sequence}, we can write \inlineformula$$b=i_*k$$ with \inlineformula$$\Phi_p(i_*k)=0$$.
The symmetry of the vertical intersection \eqref{eq:symmetry of vertical supported products} gives, on any common refinement,
$$T_{[b]}\Phi_q(i_*z)=T_{[i_*z]}\Phi_p(i_*k)=0.$$
By density of \inlineformula$$\Im\Phi_q$$ and continuity of \inlineformula$$T_{[b]}$$ we conclude that \inlineformula$$T_{[b]}=0$$.
\end{proof}

For \inlineformula$$\rho:\CY\to\CX$$ the construction of \inlineformula$$T_x$$ gives the commutative diagram
$$\begin{array}{ccc}
\Ch_{n+1-q}(\CY_s)&\xrightarrow{(i_\CY^*\rho^*x)\cap}&\Ch_{n+1-p-q}(\CY_s)\\[3pt]
\big\downarrow&&\big\downarrow\\[3pt]
V_{n+1-q}(\CY)&\xrightarrow{T_x}&V_{n+1-p-q}(\CY)\\[3pt]
\big\downarrow&&\big\downarrow\\[3pt]
\widehat Z_s^q(X)_{\mathrm{ad}}&\xrightarrow{T_x}&\widehat Z_s^{p+q}(X)_{\mathrm{ad}}.
\end{array}$$
The upper vertical maps are quotients by the kernels in \eqref{eq:vertical left kernel}.
The lower ones are induced by \inlineformula$$\Phi_q\circ i_*$$ and \inlineformula$$\Phi_{p+q}\circ i_*$$, respectively.

An approximation by model cycles need not have the prescribed generic fibre.
If the difference on the generic fibre is \inlineformula$$w$$, we add the closure \inlineformula$$c_0(w)$$ on \inlineformula$$\CX_0$$ as in \eqref{eq:reference compatible section}.
We need to bound the resulting change in the operator.

\begin{lemma}\label{lem:reference lift cap control}
For each \inlineformula$$1\le p\le n$$, there is a constant \inlineformula$$C_{0,p}$$ depending only on \inlineformula$$p,\CX_0,H$$ such that
\begin{equation}\label{eq:reference lift cap control}
\|T_{[c_0(w)]}\|_{\mathrm{op}}\le C_{0,p}\|w\|,\qquad w\in Z^p(X).
\end{equation}
Here \inlineformula$$\|\cdot\|_{\mathrm{op}}$$ is the maximum of the operator norms over \inlineformula$$1\le q\le n+1-p$$.
\end{lemma}

\begin{proof}
For \inlineformula$$w\in Z^p(X)$$ define
$$L_w(z):=(z\cdot c_0(w))_{\CX_0},\qquad z\in\Ch_p((\CX_0)_s).$$
Let \inlineformula$$Y$$ be a component of \inlineformula$$(\CX_0)_s$$.
Since \inlineformula$$Y$$ is smooth and projective, the value of \inlineformula$$L_w$$ on a cycle in \inlineformula$$Y$$ depends only on the numerical class of \inlineformula$$[c_0(w)]|_Y$$.
Now the numerical groups of \inlineformula$$Y$$ have finite rank by \cite[\S2.1.2]{FulgerLehmann2017PositiveCones} over \inlineformula$$\bar k$$.
Extension of the ground field preserves degrees, so the rank over \inlineformula$$k$$ is at most the rank over \inlineformula$$\bar k$$.
Each integral subvariety of \inlineformula$$(\CX_0)_s$$ lies in some \inlineformula$$Y$$.
As there are finitely many components, the \inlineformula$$L_w$$ span a finite dimensional vector space over the rationals.

For \inlineformula$$\rho:\CY\to\CX_0$$, \inlineformula$$z\in\Ch_{n+1-q}(\CY_s)$$ and \inlineformula$$w'\in\CE^{n+1-p-q}(X)$$, the projection formula gives
$$\bigl(T_{[c_0(w)]}\Phi_q(i_*z)\bigr)(w')=L_w\!\left(\rho_{s,*}\bigl(i_\CY^*[\overline{w'}^{\,\CY}]\cap z\bigr)\right).$$
Here \inlineformula$$L_w$$ is evaluated on a cycle of dimension \inlineformula$$(n+1-q)-(n+1-p-q)=p$$.
In particular, \inlineformula$$L_w=0$$ implies that \inlineformula$$T_{[c_0(w)]}$$ vanishes on the model classes and hence on the completion.

Let \inlineformula$$L_{w_i}$$ be a basis, with \inlineformula$$w_i$$ integral.
Its common kernel is \inlineformula$$K_{V,p}(\CX_0)$$ by \eqref{eq:vertical left kernel}.
We can therefore take \inlineformula$$z_i\in\Ch_p((\CX_0)_s)$$ representing the dual basis in \inlineformula$$V_p(\CX_0)$$.
Since \inlineformula$$L_{w_i}(z_j)=\delta_{ij}$$, we have
$$T_{[c_0(w)]}=\sum_i L_w(z_i)T_{[c_0(w_i)]},\qquad |L_w(z_i)|\le\|[z_i]\|_{\mathrm{ad}}\|w\|$$
by \eqref{eq:operator norm on cycles}.
We can take \inlineformula$$C_{0,p}=\sum_i\|[z_i]\|_{\mathrm{ad}}\|T_{[c_0(w_i)]}\|_{\mathrm{op}}$$, a finite constant by Proposition~\ref{prop:bounded model cap action}.
\end{proof}

\begin{proposition}\label{prop:continuous model input orbit}\label{prop:scalar pairing on adelic model images}
Let \inlineformula$$p,q\ge1$$ and \inlineformula$$p+q\le n+1$$.
On a regular model \inlineformula$$\CZ$$ take \inlineformula$$z\in\Ch_{n+1-q}(\CZ_s)$$ and let \inlineformula$$v_z=\Phi_q(i_*z)$$.
Intersection with \inlineformula$$v_z$$ extends uniquely to a continuous \inlineformula$$\QQ$$-linear map
\begin{equation}\label{eq:continuous model input orbit}
F_z:\widehat Z^p(X)_{\mathrm{ad}}\longrightarrow\widehat Z_s^{p+q}(X)_{\mathrm{ad}},\qquad F_z(q_\CX(b))=T_{[b]}v_z.
\end{equation}
The map \inlineformula$$F_z$$ is determined by \inlineformula$$v_z$$ alone.
For \inlineformula$$p+q=n+1$$, we may further compose with the continuous extension of \inlineformula$$\deg_k$$ to obtain a real-valued functional.
\end{proposition}

\begin{proof}
Write \inlineformula$$\widehat Z=i_{*,\mathrm{ad}}u+q(s(w))$$ as in \eqref{eq:reference compatible section} for the image of a model cycle.
The vertical part in \eqref{eq:reference model decomposition} can be computed in either order by \eqref{eq:symmetry of vertical supported products}, so that
$$F_z(\widehat Z)=T_{[i_*z]}u+T_{[c_0(w)]}v_z.$$
For the vertical term we use Proposition~\ref{prop:bounded model cap action} and for the closure we use \eqref{eq:reference lift cap control}.
Thus
\begin{equation}\label{eq:continuous model input orbit bound}
\|F_z(\widehat Z)\|_{\mathrm{ad}}\le\|T_{[i_*z]}\|_{\mathrm{op}}\|u\|_{\mathrm{ad}}+C_{0,p}\|v_z\|_{\mathrm{ad}}\|w\|\le D_z\|\widehat Z\|_{\mathrm{ad}},
\end{equation}
where \inlineformula$$D_z=\max\{\|T_{[i_*z]}\|_{\mathrm{op}},C_{0,p}\|v_z\|_{\mathrm{ad}}\}$$.
Proposition~\ref{prop:total completed exact sequence} gives density of the model classes.
Consequently \inlineformula$$F_z$$ extends uniquely and depends only on \inlineformula$$v_z$$.

Since evaluation at \inlineformula$$[X]$$ induces the degree \inlineformula$$\deg_k$$ by \eqref{eq:both factors numerical pullback}, we have by \eqref{eq:vertical supremum norm}
$$\delta:\widehat Z_s^{n+1}(X)_{\mathrm{ad}}\longrightarrow\RR,\qquad \delta(\Phi_{n+1}(i_*\alpha))=\deg_k\alpha,\qquad |\delta(v)|=\deg_H(X)\|v\|_{\mathrm{ad}}.$$
Composing with \inlineformula$$F_z$$ gives the continuous functional
\begin{equation}\label{eq:fixed vertical total evaluation}
\delta\circ F_z:\widehat Z^p(X)_{\mathrm{ad}}\longrightarrow\RR,\qquad q=n+1-p.
\end{equation}
\end{proof}

The constant \inlineformula$$D_z$$ in \eqref{eq:continuous model input orbit bound} was obtained with \inlineformula$$z$$ fixed.
For positive \inlineformula$$b\in Z^p(\CX)_+$$, however, \eqref{eq:uniform Chern cap estimate} gives the following estimate in vertical degree \inlineformula$$q$$,
\begin{equation}\label{eq:positive model total cap bound}
\|T_{[b]}\|_{\mathrm{op}}\le C_{p,q,X,H}\deg_H(j^*b)\le C_{p,q,X,H}\|q_\CX(b)\|_{\mathrm{ad}}.
\end{equation}

\begin{proposition}\label{prop:strong positive adelic cap}
Let \inlineformula$$p,q\ge1$$ with \inlineformula$$p+q\le n+1$$.
For every \inlineformula$$\widehat Z\in\widehat Z^p(X)_{\mathrm{nef}}$$ there is a unique bounded real linear operator
$$\omega(\widehat Z):\widehat Z_s^q(X)_{\mathrm{ad}}\longrightarrow\widehat Z_s^{p+q}(X)_{\mathrm{ad}},\qquad \omega(\widehat Z)v_z=F_z(\widehat Z).$$
On the nef cone \inlineformula$$\omega$$ is additive and homogeneous over \inlineformula$$\QQ_{\ge0}$$, and
\begin{equation}\label{eq:positive completed cap bound}
\|\omega(\widehat Z)v\|_{\mathrm{ad}}\le C_{p,q,X,H}\|\widehat Z\|_{\mathrm{ad}}\|v\|_{\mathrm{ad}}.
\end{equation}
If \inlineformula$$b_j\in Z^p(\CX_j)_+$$ and \inlineformula$$q_{\CX_j}(b_j)\to\widehat Z$$ in the adelic norm, then \inlineformula$$T_{[b_j]}\to\omega(\widehat Z)$$ strongly.
\end{proposition}

\begin{proof}
Choose \inlineformula$$\widehat Z_j=q_{\CX_j}(b_j)\to\widehat Z$$ as in \eqref{eq:Chern positive total adelic cone}.
For each vertical model class we have by \eqref{eq:continuous model input orbit}
$$T_{[b_j]}v_z=F_z(\widehat Z_j)\longrightarrow F_z(\widehat Z).$$
By \eqref{eq:positive model total cap bound}, \inlineformula$$\sup_j\|T_{[b_j]}\|_{\mathrm{op}}<\infty$$ in degree \inlineformula$$q$$.
The operators therefore converge strongly since they converge on a dense subspace.
The limit must agree with \inlineformula$$v_z\mapsto F_z(\widehat Z)$$ on this subspace.
Passing to the limit gives \eqref{eq:positive completed cap bound}, as \inlineformula$$\|\widehat Z_j\|_{\mathrm{ad}}\to\|\widehat Z\|_{\mathrm{ad}}$$.
Rational homogeneity and additivity on the cone follow from the linearity of \inlineformula$$F_z$$.
\end{proof}

\begin{definition}[The curvature map]\label{def:intersection with an integrable class}
The curvature map at a finite place is the composite
$$\widehat Z^*(X)_{\mathrm{int}}\longrightarrow\widehat\Ch^*(X)_{\mathrm{int}}\xrightarrow{\ \omega\ }\End_{\RR}\!\left(\bigoplus_{q=1}^{n+1}\widehat Z_s^q(X)_{\mathrm{ad}}\right).$$
Given \inlineformula$$\widehat Z\in\widehat Z^p(X)_{\mathrm{int}}$$ of positive codimension, choose a decomposition \inlineformula$$\widehat Z=\widehat Z_+-\widehat Z_-$$ with \inlineformula$$\widehat Z_\pm$$ nef.
Using the operators \inlineformula$$\omega(\widehat Z_\pm)$$ of Proposition~\ref{prop:strong positive adelic cap}, we put
$$\omega([\widehat Z])v=\omega(\widehat Z)v:=\omega(\widehat Z_+)v-\omega(\widehat Z_-)v,\qquad v\in\widehat Z_s^q(X)_{\mathrm{ad}}.$$
In particular, for a model cycle \inlineformula$$b\in Z^p(\CX)$$ we have \inlineformula$$\omega(q_\CX(b))=T_{[b]}$$.
More explicitly, let \inlineformula$$\rho:\CY\to\CX$$ be a morphism of regular models and let \inlineformula$$i_\CY:\CY_s\hookrightarrow\CY$$ be the inclusion of the special fibre.
For \inlineformula$$1\le q\le n+1-p$$ and \inlineformula$$z\in\Ch_{n+1-q}(\CY_s)$$ the formula is
$$\omega(q_\CX(b))\,\Phi_q(i_{\CY,*}z)=\Phi_{p+q}\!\left(i_{\CY,*}\bigl((i_\CY^*\rho^*[b])\cap z\bigr)\right).$$
\end{definition}

By the linearity of \inlineformula$$F_z$$ we have \inlineformula$$\omega(\widehat Z)v_z=F_z(\widehat Z)$$ for every nef decomposition.
Since the classes \inlineformula$$v_z$$ are dense, the operator is independent of the decomposition.
For \inlineformula$$\widehat Z=q_\CX(b)$$ we deduce from \eqref{eq:continuous model input orbit} that \inlineformula$$\omega(\widehat Z)=T_{[b]}$$.
In particular, if \inlineformula$$[b]=0$$, then \inlineformula$$\omega(q_\CX(b))=0$$.
Thus the curvature factors through the quotient of Definition~\ref{def:finite adelic Chow}.

Suppose that \inlineformula$$\widehat Z_j\to\widehat Z$$ in the adelic norm and that \inlineformula$$v_\ell\to v$$ in \inlineformula$$\widehat Z_s^q(X)_{\mathrm{ad}}$$.
Let \inlineformula$$M$$ be a common bound for the operator norms of the curvatures of the integrable cycles \inlineformula$$\widehat Z_j,\widehat Z$$ in degree \inlineformula$$q$$.
For any vertical model class \inlineformula$$v_z$$ we obtain from \eqref{eq:continuous model input orbit bound}
\begin{equation}\label{eq:strong cap Cauchy estimate}
\|\omega(\widehat Z_j)v_\ell-\omega(\widehat Z)v\|_{\mathrm{ad}}\le M\bigl(\|v_\ell-v_z\|_{\mathrm{ad}}+\|v-v_z\|_{\mathrm{ad}}\bigr)+D_z\|\widehat Z_j-\widehat Z\|_{\mathrm{ad}}.
\end{equation}
The upper limit of the left hand side is at most \inlineformula$$2M\|v-v_z\|_{\mathrm{ad}}$$.
Taking \inlineformula$$v_z$$ arbitrarily close to \inlineformula$$v$$, we obtain \inlineformula$$\omega(\widehat Z_j)v_\ell\to\omega(\widehat Z)v$$.

An integrable vertical class is a difference of two nef cycles with the same generic fibre.
To bound the mass of this common fibre, we first push the vertical class forward to \inlineformula$$(\CX_0)_s$$.
On this model it suffices to work modulo the kernel of \eqref{eq:vertical left kernel}.

In Lemmas~\ref{lem:cap correction on the reference model}--\ref{lem:positive cap lifts on the closed cone} we assume \inlineformula$$p,q\ge1$$ and \inlineformula$$r=p+q\le n$$.
Put \inlineformula$$d=n+1-r$$ and write \inlineformula$$i_0:(\CX_0)_s\hookrightarrow\CX_0$$ for the inclusion of the special fibre.
The constants \inlineformula$$C$$ depend only on \inlineformula$$p,q,\CX_0,H$$.

\begin{lemma}\label{lem:cap correction on the reference model}
Let \inlineformula$$\rho:\CY\to\CX_0$$ be a morphism of regular models and let \inlineformula$$z\in\Ch_d(\CY_s)$$.
There exists \inlineformula$$t_z\in Z^r(X)$$ with
$$[c_0(t_z)]\equiv[i_{0,*}\rho_{s,*}z]\pmod{i_{0,*}K_{V,d}(\CX_0)},\qquad \|t_z\|\le C\|\Phi_r(i_*z)\|_{\mathrm{ad}}.$$
Here \inlineformula$$i_{0,*}K_{V,d}(\CX_0)\subseteq\Ch^r(\CX_0)$$ is the pushforward of the kernel defined by \eqref{eq:vertical left kernel} on \inlineformula$$\Ch_d((\CX_0)_s)$$.
\end{lemma}

\begin{proof}
In degree \inlineformula$$d$$ choose the dual bases \inlineformula$$L_{w_i},[z_i]$$ of the proof of Lemma~\ref{lem:reference lift cap control}.
The projection formula gives in \inlineformula$$V_d(\CX_0)$$
$$[\rho_{s,*}z]=\sum_i\lambda_i[z_i],\qquad \lambda_i=L_{w_i}(\rho_{s,*}z)=\delta\bigl(T_{[c_0(w_i)]}\Phi_r(i_*z)\bigr).$$
Since \inlineformula$$d+r=n+1$$, Proposition~\ref{prop:continuous model input orbit} and \eqref{eq:reference lift cap control} give
$$|\lambda_i|\le\deg_H(X)C_{0,d}\|w_i\|\|\Phi_r(i_*z)\|_{\mathrm{ad}}.$$

By Lemma~\ref{lem:signed Chern presentation} the pushforward of each basis representative is a signed sum of Chern monomials.
Applying Lemma~\ref{lem:horizontal Chern representatives} to these monomials and \inlineformula$$[X]$$, we find \inlineformula$$t_i$$ such that \inlineformula$$[c_0(t_i)]=[i_{0,*}z_i]$$.
For \inlineformula$$t_z=\sum_i\lambda_i t_i$$ we have
$$[c_0(t_z)]-[i_{0,*}\rho_{s,*}z]=i_{0,*}\Bigl(\sum_i\lambda_i z_i-\rho_{s,*}z\Bigr)\in i_{0,*}K_{V,d}(\CX_0).$$
Moreover, \inlineformula$$\|t_z\|\le\sum_i|\lambda_i|\|t_i\|\le C\|\Phi_r(i_*z)\|_{\mathrm{ad}}$$.
\end{proof}

Let \inlineformula$$\widehat Z,\widehat W$$ be nef cycles of codimensions \inlineformula$$p,q$$.
As in Definition~\ref{def:total adelic norm}, write
$$\widehat Z=q(s(Z))+i_{*,\mathrm{ad}}u,\qquad \widehat W=q(s(W))+i_{*,\mathrm{ad}}v.$$
Even when \inlineformula$$Z,W$$ do not meet properly, we can define the vertical class
$$\nu(\widehat Z,\widehat W):=\omega(\widehat Z)v+T_{[c_0(W)]}u.$$
By \eqref{eq:positive completed cap bound} and \eqref{eq:reference lift cap control},
$$\|\nu(\widehat Z,\widehat W)\|_{\mathrm{ad}}\le C\|\widehat Z\|_{\mathrm{ad}}\|\widehat W\|_{\mathrm{ad}}.$$
For a convergent sequence of nef cycles the curvature operators are uniformly bounded by \eqref{eq:positive completed cap bound}.
The two terms are therefore jointly continuous by \eqref{eq:strong cap Cauchy estimate} and \eqref{eq:reference lift cap control}, respectively.

\begin{lemma}\label{lem:positive cap lifts on a model}
Let \inlineformula$$\rho:\CY\to\CX_0$$ be a morphism of regular models.
Suppose that \inlineformula$$\widehat Z,\widehat W$$ have positive representatives on \inlineformula$$\CY$$.
There is a cycle \inlineformula$$h\in Z^r(X)$$ such that
$$[c_0(h)]\equiv[c_0(Z)][c_0(W)]\pmod{i_{0,*}K_{V,d}(\CX_0)},\qquad \|h\|\le C\|\widehat Z\|_{\mathrm{ad}}\|\widehat W\|_{\mathrm{ad}}.$$
For any \inlineformula$$h$$ satisfying the congruence, \inlineformula$$q(s(h))+i_{*,\mathrm{ad}}\nu(\widehat Z,\widehat W)$$ is represented by a positive cycle on \inlineformula$$\CY$$.
\end{lemma}

\begin{proof}
On \inlineformula$$\CY$$ write the positive representatives in the form \inlineformula$$A=\rho^*c_0(Z)+i_*z_A$$ and \inlineformula$$B=\rho^*c_0(W)+i_*z_B$$.
By \eqref{eq:Chow action grading} and Definition~\ref{def:intersection with an integrable class}, the class
$$z=(i^*[A])\cap z_B+(i^*\rho^*[c_0(W)])\cap z_A\in\Ch_d(\CY_s)$$
satisfies
$$[A][B]=\rho^*([c_0(Z)][c_0(W)])+[i_*z],\qquad \Phi_r(i_*z)=\nu(\widehat Z,\widehat W).$$

Applying Lemma~\ref{lem:horizontal Chern representatives} to \inlineformula$$[X]$$, we obtain \inlineformula$$[\overline{h_0}^{\,\CY}]=[A][B]$$ for some effective cycle \inlineformula$$h_0$$.
The same lemma gives an effective representative of \inlineformula$$[W]$$.
As in the proof of Proposition~\ref{prop:bounded model cap action}, the class \inlineformula$$[Z]$$ is nef.
We may therefore apply \eqref{eq:uniform numerical cap degree} with second index \inlineformula$$n+1-r$$ to obtain
$$\|h_0\|=\deg_H(h_0)\le C\deg_H(Z)\deg_H(W)\le C\|Z\|\|W\|.$$
We push the equality for \inlineformula$$[A][B]$$ forward to \inlineformula$$\CX_0$$.
Since \inlineformula$$\rho_\eta=\id_X$$, the projection formula gives
$$[c_0(h_0)]=[c_0(Z)][c_0(W)]+[i_{0,*}\rho_{s,*}z].$$
Hence \inlineformula$$h=h_0-t_z$$ satisfies the congruence by Lemma~\ref{lem:cap correction on the reference model}.
The estimate for its mass follows from \inlineformula$$\|t_z\|\le C\|\nu(\widehat Z,\widehat W)\|_{\mathrm{ad}}$$.

Now let \inlineformula$$h$$ be any cycle satisfying the congruence.
Write \inlineformula$$[c_0(h)]-[c_0(Z)][c_0(W)]=[i_{0,*}k]$$ with \inlineformula$$k\in K_{V,d}(\CX_0)$$.
By \eqref{eq:vertical part of partial pullback} and \eqref{eq:model change normalized function},
$$D:=\rho^*c_0(h)+i_*(z-\rho_s^!k),\qquad [D]=[A][B],\qquad\Phi_r(i_*\rho_s^!k)=0.$$
Thus \inlineformula$$D$$ is positive and \inlineformula$$q_\CY(D)=q(s(h))+i_{*,\mathrm{ad}}\nu(\widehat Z,\widehat W)$$.
\end{proof}

To pass to the closure of the cone we must account for the variation of the generic cycles in the congruence on \inlineformula$$\CX_0$$.

\begin{lemma}\label{lem:positive cap lifts on the closed cone}
Let \inlineformula$$\widehat Z,\widehat W$$ be nef adelic cycles of codimensions \inlineformula$$p,q$$ with generic cycles \inlineformula$$Z,W$$.
For each \inlineformula$$\varepsilon>0$$ we can choose \inlineformula$$h\in Z^r(X)$$ as in Lemma~\ref{lem:positive cap lifts on a model} with \inlineformula$$\|h\|\le C\|\widehat Z\|_{\mathrm{ad}}\|\widehat W\|_{\mathrm{ad}}+\varepsilon$$.
For every \inlineformula$$h$$ satisfying the congruence we have
$$q(s(h))+i_{*,\mathrm{ad}}\nu(\widehat Z,\widehat W)\in\widehat Z^r(X)_{\mathrm{nef}}.$$
\end{lemma}

\begin{proof}
Fix \inlineformula$$W$$ and write \inlineformula$$[c_0(W)]$$ as a signed sum of Chern monomials by Lemma~\ref{lem:signed Chern presentation}.
For each integral cycle, apply Lemma~\ref{lem:horizontal Chern representatives} to the monomials in this sum.
Extending by linearity, we obtain a map \inlineformula$$U_W:Z^p(X)\to Z^r(X)$$ satisfying
$$[c_0(U_W(Z'))]=[c_0(Z')][c_0(W)],\qquad\|U_W(Z')\|\le C_W\|Z'\|$$
where the estimate follows from \eqref{eq:uniform numerical cap degree}.
Interchanging the factors gives \inlineformula$$U_{Z'}:Z^q(X)\to Z^r(X)$$ for fixed \inlineformula$$Z'$$.

Choose approximations \inlineformula$$\widehat Z_j\to\widehat Z$$ and \inlineformula$$\widehat W_k\to\widehat W$$ by positive model cycles in the adelic norm.
For each \inlineformula$$j$$ the map \inlineformula$$U_{Z_j}$$ is bounded, but the bound may depend on \inlineformula$$j$$.
Since \inlineformula$$W_k\to W$$ in the mass norm, we may choose \inlineformula$$k=k(j)\ge j$$ so that \inlineformula$$\|U_{Z_j}(W-W_k)\|\le1/j$$.
As \inlineformula$$Z_j\to Z$$ in the same norm and \inlineformula$$U_W$$ is fixed, we have
$$e_j:=U_W(Z-Z_j)+U_{Z_j}(W-W_k)\longrightarrow0,\qquad [c_0(e_j)]=[c_0(Z)][c_0(W)]-[c_0(Z_j)][c_0(W_k)].$$
Choose \inlineformula$$h_j$$ for \inlineformula$$Z_j,W_k$$ on a common model as in Lemma~\ref{lem:positive cap lifts on a model}.
Then \inlineformula$$h_j+e_j$$ satisfies the congruence for \inlineformula$$Z,W$$, and for \inlineformula$$j$$ sufficiently large we have
$$\|h_j+e_j\|\le C\|\widehat Z_j\|_{\mathrm{ad}}\|\widehat W_k\|_{\mathrm{ad}}+\|e_j\|\le C\|\widehat Z\|_{\mathrm{ad}}\|\widehat W\|_{\mathrm{ad}}+\varepsilon.$$

Conversely, let \inlineformula$$h$$ satisfy the congruence for \inlineformula$$Z,W$$.
Then \inlineformula$$h-e_j$$ satisfies the congruence for \inlineformula$$Z_j,W_k$$.
By Lemma~\ref{lem:positive cap lifts on a model} and the continuity of \inlineformula$$\nu$$ we have
$$q(s(h-e_j))+i_{*,\mathrm{ad}}\nu(\widehat Z_j,\widehat W_k)\longrightarrow q(s(h))+i_{*,\mathrm{ad}}\nu(\widehat Z,\widehat W).$$
The terms on the left are images of positive model cycles, so their limit is nef by \eqref{eq:Chern positive total adelic cone}.
\end{proof}

\begin{proposition}\label{thm:continuous vertical adelic module}\label{prop:positive continuous vertical module}
Let \inlineformula$$p,q\ge1$$ with \inlineformula$$p+q\le n+1$$.
For \inlineformula$$\lambda\in\{\mathrm{ad},\mathrm{int}\}$$, evaluation of the curvature operator gives a jointly continuous pairing
\begin{equation}\label{eq:continuous integrable adelic cap}
\widehat Z^p(X)_{\mathrm{int}}\times\widehat Z_s^q(X)_\lambda\longrightarrow\widehat Z_s^{p+q}(X)_\lambda,\qquad(\widehat Z,v)\longmapsto\omega(\widehat Z)v.
\end{equation}
The pairing is \inlineformula$$\QQ$$-linear in \inlineformula$$\widehat Z$$ and \inlineformula$$\RR$$-linear in \inlineformula$$v$$ and satisfies
\begin{equation}\label{eq:continuous integrable adelic cap bound}
\|\omega(\widehat Z)v\|_\lambda\le C_\lambda\|\widehat Z\|_{\mathrm{int}}\|v\|_\lambda.
\end{equation}
We can take \inlineformula$$C_{\mathrm{ad}}=C_{p,q,X,H}$$ as in \eqref{eq:uniform Chern cap estimate}.
The constant \inlineformula$$C_{\mathrm{int}}$$ may depend on \inlineformula$$\CX_0$$ as well.
On passing to \inlineformula$$\widehat\Ch^p(X)_{\mathrm{int}}$$ the estimate holds for the quotient seminorm.
\end{proposition}

\begin{proof}
Let \inlineformula$$\widehat Z$$ be nef.
As \inlineformula$$\|\widehat Z\|_{\mathrm{int}}=\|\widehat Z\|_{\mathrm{ad}}$$, the assertion for the adelic norm is precisely \eqref{eq:positive completed cap bound}.
If \inlineformula$$p+q=n+1$$, this also proves the assertion for the decomposition norm, since the two norms agree in top degree and \inlineformula$$\|v\|_{\mathrm{ad}}\le\|v\|_{\mathrm{int}}$$ by Proposition~\ref{prop:integrable decomposition norm}.

Let \inlineformula$$p+q\le n$$, and write \inlineformula$$\widehat Z=q(s(Z))+i_{*,\mathrm{ad}}u$$.
In any nef decomposition \inlineformula$$i_{*,\mathrm{ad}}v=\widehat W_+-\widehat W_-$$ the two summands have the same generic fibre by Definition~\ref{def:vertical integrable adelic cycles}, namely \inlineformula$$W:=j_{\mathrm{ad}}^*\widehat W_+=j_{\mathrm{ad}}^*\widehat W_-$$.
Given \inlineformula$$\varepsilon>0$$, choose \inlineformula$$h$$ by applying Lemma~\ref{lem:positive cap lifts on the closed cone} to the smaller of the two summands in adelic norm.
As the required congruence involves only \inlineformula$$Z,W$$, this one choice of \inlineformula$$h$$ gives two nef cycles
$$\widehat D_\pm:=q(s(h))+i_{*,\mathrm{ad}}\nu(\widehat Z,\widehat W_\pm)\in\widehat Z^{p+q}(X)_{\mathrm{nef}},\qquad \widehat D_+-\widehat D_-=i_{*,\mathrm{ad}}\omega(\widehat Z)v.$$
The terms \inlineformula$$q(s(h))$$ and \inlineformula$$i_{*,\mathrm{ad}}T_{[c_0(W)]}u$$ are common to both summands.
It follows from \eqref{eq:integrable decomposition norm} and the estimates for \inlineformula$$h,\nu$$ that
$$\|\omega(\widehat Z)v\|_{\mathrm{int}}\le\sum_\pm\|\widehat D_\pm\|_{\mathrm{ad}}\le C\|\widehat Z\|_{\mathrm{ad}}\sum_\pm\|\widehat W_\pm\|_{\mathrm{ad}}+2\varepsilon.$$
Taking the infimum first over \inlineformula$$\varepsilon>0$$ and then over the decompositions of \inlineformula$$i_{*,\mathrm{ad}}v$$ proves the assertion for a nef cycle.
For \inlineformula$$\widehat Z$$ integrable, use Definition~\ref{def:intersection with an integrable class} and take the infimum over the decompositions of \inlineformula$$\widehat Z$$.
Finally, as \inlineformula$$\omega$$ is constant on each rational equivalence class, we may also take the infimum over representatives.
\end{proof}

We now keep the two generic cycles fixed and approximate their lifts by model cycles.

\begin{lemma}\label{lem:finite mixed product limit}
Let \inlineformula$$\widehat Z\in\widehat Z^p(X)_{\mathrm{int}}$$ and \inlineformula$$\widehat W\in\widehat Z^q(X)_{\mathrm{ad}}$$, where \inlineformula$$p,q\ge1$$ and \inlineformula$$p+q\le n+1$$.
Put \inlineformula$$Z=j_{\mathrm{ad}}^*\widehat Z$$ and \inlineformula$$W=j_{\mathrm{ad}}^*\widehat W$$.
There exist sequences of model cycles \inlineformula$$\widehat Z_j\to\widehat Z$$ and \inlineformula$$\widehat W_\ell\to\widehat W$$ converging in the adelic norm, with generic fibres \inlineformula$$Z$$ and \inlineformula$$W$$, respectively.
We may choose the first sequence so that the operators \inlineformula$$\omega(\widehat Z_j)$$ are uniformly bounded in each degree \inlineformula$$1\le k\le n+1-p$$.

Suppose that \inlineformula$$Z,W$$ meet properly.
Then the products \inlineformula$$\widehat Z_j\cdot\widehat W_\ell$$ converge in the adelic norm to a lift of \inlineformula$$Z\cdot W$$ independent of both sequences.
For this assertion it suffices to have the uniform bound in degree \inlineformula$$q$$.
The limit is integrable if \inlineformula$$\widehat W$$ is integrable.
\end{lemma}

\begin{proof}
Write \inlineformula$$\widehat Z$$ as a difference of two nef cycles and approximate each by positive model cycles.
Taking differences, we obtain \inlineformula$$\widehat M_j\to\widehat Z$$.
To fix the generic fibre, put
$$w_j=Z-j_{\mathrm{ad}}^*\widehat M_j,\qquad \widehat Z_j=\widehat M_j+q(s(w_j)),\qquad \|q(s(w_j))\|_{\mathrm{ad}}=\|w_j\|\le\|\widehat Z-\widehat M_j\|_{\mathrm{ad}}.$$
Thus \inlineformula$$\widehat Z_j\to\widehat Z$$ with generic fibre \inlineformula$$Z$$.
The operators for the two sequences of positive cycles are uniformly bounded by \eqref{eq:positive model total cap bound}.
By \eqref{eq:reference lift cap control} the norm of the operator for the correction is at most \inlineformula$$C_{0,p}\|w_j\|\to0$$.
For the second factor take \inlineformula$$\widehat W_\ell=q(s(W))+i_{*,\mathrm{ad}}v_\ell'$$, where the vertical model classes \inlineformula$$v_\ell'$$ are chosen so that \inlineformula$$i_{*,\mathrm{ad}}v_\ell'\to\widehat W-q(s(W))$$.

Suppose that \inlineformula$$Z,W$$ meet properly.
By Proposition~\ref{prop:proper intersection in the model direct limit} we may compare any two representatives on a common model \inlineformula$$\CY$$.
Let \inlineformula$$A,B$$ be lifts of \inlineformula$$Z,W$$ on this model.
Any other representative of \inlineformula$$q_\CY(A)$$ is of the form \inlineformula$$A+i_*z$$ with \inlineformula$$\Phi_p(i_*z)=0$$ by Proposition~\ref{prop:total completed exact sequence}.
It follows from Definition~\ref{def:intersection with an integrable class} that
$$q_\CY((A+i_*z)\cdot B)-q_\CY(A\cdot B)=i_{*,\mathrm{ad}}T_{[B]}\Phi_p(i_*z)=0.$$
The equality \inlineformula$$A\cdot B=B\cdot A$$ gives independence of the representative of \inlineformula$$B$$ as well.

Fix \inlineformula$$\widehat Z_0=q_\CY(A)$$ and \inlineformula$$\widehat W_0=q_\CY(B)$$, and write
$$\widehat Z_j=\widehat Z_0+i_{*,\mathrm{ad}}u_j,\qquad \widehat W_\ell=\widehat W_0+i_{*,\mathrm{ad}}v_\ell.$$
By Proposition~\ref{prop:total completed exact sequence} the inclusion of the vertical space is isometric.
Hence \inlineformula$$u_j\to u$$ and \inlineformula$$v_\ell\to v$$, where \inlineformula$$\widehat Z=\widehat Z_0+i_{*,\mathrm{ad}}u$$ and \inlineformula$$\widehat W=\widehat W_0+i_{*,\mathrm{ad}}v$$.
On a common refinement,
$$\widehat Z_j\cdot\widehat W_\ell=q_\CY(A\cdot B)+i_{*,\mathrm{ad}}\bigl(\omega(\widehat Z_j)v_\ell+\omega(\widehat W_0)u_j\bigr).$$
Since \inlineformula$$\omega(\widehat W_0)=T_{[B]}$$ is bounded, we obtain from \eqref{eq:strong cap Cauchy estimate} in degree \inlineformula$$q$$
\begin{equation}\label{eq:finite mixed product}
\widehat Z\cdot\widehat W=q_\CY(A\cdot B)+i_{*,\mathrm{ad}}\bigl(\omega(\widehat Z)v+\omega(\widehat W_0)u\bigr).
\end{equation}
With \inlineformula$$A,B$$ fixed, the expression in \eqref{eq:finite mixed product} depends only on \inlineformula$$\widehat Z,\widehat W$$.
Conversely, the products \inlineformula$$\widehat Z_j\cdot\widehat W_\ell$$ of the approximating cycles are independent of \inlineformula$$A,B$$.
Their common limit is therefore independent of all choices.
Taking constant sequences gives the model product.
Since the last term of \eqref{eq:finite mixed product} is vertical, we have \inlineformula$$j_{\mathrm{ad}}^*(\widehat Z\cdot\widehat W)=Z\cdot W$$ by Proposition~\ref{prop:intersection on a regular model}.

The images of \inlineformula$$A,B,A\cdot B$$ are integrable by Lemma~\ref{lem:signed Chern presentation}.
If \inlineformula$$\widehat W$$ is integrable, \inlineformula$$u,v$$ belong to the integrable kernel by \eqref{eq:integrable kernel exact sequence}.
Applying \eqref{eq:continuous integrable adelic cap} to each of the two vertical terms finishes the proof.
\end{proof}

To iterate Lemma~\ref{lem:finite mixed product limit} we need a uniform bound for the curvature of the product of the first two factors.

\begin{proposition}\label{prop:successive integrable caps}
Let \inlineformula$$\widehat Z\in\widehat Z^p(X)_{\mathrm{int}}$$, \inlineformula$$\widehat W\in\widehat Z^q(X)_{\mathrm{int}}$$ and \inlineformula$$\widehat U\in\widehat Z^r(X)_{\mathrm{ad}}$$ have generic fibres \inlineformula$$Z,W,U$$, respectively.
Assume that \inlineformula$$p,q,r\ge1$$ and \inlineformula$$d=p+q+r\le n+1$$.
The two composites of \inlineformula$$\omega(\widehat Z)$$ and \inlineformula$$\omega(\widehat W)$$ agree on \inlineformula$$\widehat Z_s^r(X)_{\mathrm{ad}}$$.
If \inlineformula$$Z,W$$ meet properly, then
$$\omega(\widehat Z\cdot\widehat W)=\omega(\widehat Z)\circ\omega(\widehat W).$$
If, moreover, \inlineformula$$W,U$$ meet properly and \inlineformula$$\dim(|Z|\cap|W|\cap|U|)\le n-d$$, we have
$$(\widehat Z\cdot\widehat W)\cdot\widehat U=\widehat Z\cdot(\widehat W\cdot\widehat U).$$
For \inlineformula$$d=n+1$$ the last condition means that the three supports have no common point.
\end{proposition}

\begin{proof}
Take model cycles \inlineformula$$\widehat Z_j,\widehat W_j,\widehat U_j$$ with generic fibres \inlineformula$$Z,W,U$$ as in Lemma~\ref{lem:finite mixed product limit}.
We may assume that the curvature operators of the first two sequences are uniformly bounded in each relevant degree.
For \inlineformula$$t\in\widehat Z_s^r(X)_{\mathrm{ad}}$$ we use \eqref{eq:strong cap Cauchy estimate} twice, first in degree \inlineformula$$r$$ with fixed vertical class, then in degree \inlineformula$$q+r$$ with varying vertical class.
Thus
$$\omega(\widehat Z_j)\bigl(\omega(\widehat W_j)t\bigr)\longrightarrow\omega(\widehat Z)\bigl(\omega(\widehat W)t\bigr).$$
In the other order the degrees are \inlineformula$$r$$ and \inlineformula$$p+r$$.
Since the operators on a common model commute (Proposition~\ref{prop:bounded model cap action}), so do their limits.

Now suppose that \inlineformula$$Z,W$$ meet properly.
By Lemma~\ref{lem:finite mixed product limit} we have \inlineformula$$\widehat V_j:=\widehat Z_j\cdot\widehat W_j\to\widehat Z\cdot\widehat W$$ in the adelic norm.
The generic fibre is \inlineformula$$Z\cdot W$$ throughout, and the limit is integrable.
On each model we have by Proposition~\ref{prop:bounded model cap action}
$$\omega(\widehat V_j)=\omega(\widehat Z_j)\circ\omega(\widehat W_j).$$
Both factors on the right are bounded independently of the index in degrees \inlineformula$$q+r$$ and \inlineformula$$r$$ respectively.
Consequently \inlineformula$$\sup_j\|\omega(\widehat V_j)\|_{\mathrm{op}}<\infty$$ in degree \inlineformula$$r$$, and \eqref{eq:strong cap Cauchy estimate} identifies the strong limit on the left with \inlineformula$$\omega(\widehat Z\cdot\widehat W)$$.

For the last assertion, the hypothesis on the three supports ensures that \inlineformula$$Z\cdot W$$ meets \inlineformula$$U$$ properly and that \inlineformula$$Z$$ meets \inlineformula$$W\cdot U$$ properly.
For each \inlineformula$$j$$, let \inlineformula$$S_1,S_2,S_3$$ be the supports on a common model and put \inlineformula$$T=S_1\cap S_2\cap S_3$$.
By Proposition~\ref{prop:intersection on a regular model} we can represent \inlineformula$$\widehat Z_j\cdot\widehat W_j$$ on \inlineformula$$S_1\cap S_2$$, and \inlineformula$$\widehat W_j\cdot\widehat U_j$$ on \inlineformula$$S_2\cap S_3$$.
By associativity of intersection with supports, both products give the same class in \inlineformula$$\Ch_{n+1-d}(T)$$~\cite[\S4.1.1]{GilletSoule1990ArithmeticIntersection}.
Since \inlineformula$$\dim T_\eta\le n-d$$, applying \eqref{eq:cycles from supports} to this class gives
$$\widehat V_j\cdot\widehat U_j=\widehat Z_j\cdot(\widehat W_j\cdot\widehat U_j).$$
In particular, restriction to \inlineformula$$X$$ gives \inlineformula$$(Z\cdot W)\cdot U=Z\cdot(W\cdot U)$$ in the cycle group \inlineformula$$Z^d(X)$$.

We have already checked that \inlineformula$$\widehat V_j$$ has fixed generic fibre \inlineformula$$Z\cdot W$$ and uniformly bounded curvature in degree \inlineformula$$r$$.
We can therefore apply Lemma~\ref{lem:finite mixed product limit} to the left hand side.
On the right the same lemma gives \inlineformula$$\widehat W_j\cdot\widehat U_j\to\widehat W\cdot\widehat U$$ with generic fibre \inlineformula$$W\cdot U$$.
We apply it once more with this sequence as second factor, since the operators \inlineformula$$\omega(\widehat Z_j)$$ are uniformly bounded in degree \inlineformula$$q+r$$.
\end{proof}

\Needspace{24\baselineskip}
\phantomsection\label{proof:nonarch total intersection}
\begin{proof}[Proof of Theorem~\ref{prop:integrable intersection with fixed generic cycles}]
Lemma~\ref{lem:finite mixed product limit} gives a product over \inlineformula$$Z\cdot W$$.
The bounds on the approximations are preserved under addition and rational scaling.
Bilinearity therefore follows from the model case.
If both factors are integrable, choose both sequences with uniformly bounded curvatures and use commutativity on models.
Proposition~\ref{prop:successive integrable caps} gives associativity.

\emph{Joint continuity.}
Fix \inlineformula$$A,B$$ over \inlineformula$$Z,W$$ in \eqref{eq:finite mixed product} and let \inlineformula$$u,v$$ and \inlineformula$$u',v'$$ be the vertical components of two pairs of lifts.
By Proposition~\ref{prop:total completed exact sequence} and \eqref{eq:integrable decomposition norm} we measure their differences by \inlineformula$$\|u-u'\|_{\mathrm{int}}$$ and \inlineformula$$\|v-v'\|_\lambda$$.
It suffices to consider the two vertical terms in the product.
By \eqref{eq:continuous integrable adelic cap bound} the map \inlineformula$$(\widehat Z,v)\mapsto\omega(\widehat Z)v$$ is jointly continuous, and \inlineformula$$u\mapsto\omega(\widehat W_0)u$$ is bounded for either choice of \inlineformula$$\lambda$$.
Here we use, for \inlineformula$$\lambda=\mathrm{ad}$$, the inequality \inlineformula$$\|u\|_{\mathrm{ad}}\le\|u\|_{\mathrm{int}}$$.

\emph{Rational equivalence.}
Let \inlineformula$$\widehat R=q_\CY(D)\in\widehat R^p(X)$$ with \inlineformula$$[D]=0$$ (Definition~\ref{def:finite adelic Chow}).
Suppose that \inlineformula$$j^*D$$ intersects \inlineformula$$W$$ properly.
With \inlineformula$$D$$ and a lift \inlineformula$$B$$ of \inlineformula$$W$$ as the two model cycles in \eqref{eq:finite mixed product}, the vertical correction vanishes because \inlineformula$$\omega(\widehat R)=0$$.
Since \inlineformula$$[D\cdot B]=[D][B]=0$$, we have
$$\widehat R\cdot\widehat W=q_\CY(D\cdot B)\in\widehat R^{p+q}(X).$$
The same calculation applies to a relation in the second factor.

Let a principal relation on \inlineformula$$X$$ be given by a function on a subvariety.
The divisor of the same function on the closure lifts this relation.
As in the \hyperref[proof:arch common moving representative]{proof of Theorem~\ref*{prop:arch positivity proper product}}, choose a cycle rationally equivalent to \inlineformula$$W$$ meeting both representatives of the first class properly.
We may now change one representative at a time without changing the product modulo \inlineformula$$\widehat R^{p+q}(X)$$.
For a sum we make this choice simultaneously for all the summands.
Having moved the first two cycles into proper position, we move the third to meet the first two and every component of their intersection properly.
The algebra and module identities thus obtained persist after extension of scalars to \inlineformula$$\RR$$.
\end{proof}

\begin{corollary}\label{thm:scalar integrable adelic intersection}\label{lem:cap in complementary degrees}
Let \inlineformula$$1\le p\le n$$ and let \inlineformula$$q=n+1-p$$.
Let \inlineformula$$\delta$$ be the degree map over \inlineformula$$k$$ extended as in Proposition~\ref{prop:continuous model input orbit}.
The intersection number is given by the continuous pairing
\begin{equation}\label{eq:scalar integrable intersection}
\widehat Z^p(X)_{\mathrm{int}}\times\widehat Z_s^q(X)_{\mathrm{ad}}\longrightarrow\RR,\qquad(\widehat Z,v)\longmapsto\langle \widehat Z,v\rangle:=\delta(\omega(\widehat Z)v).
\end{equation}
It is \inlineformula$$\QQ$$-linear in \inlineformula$$\widehat Z$$ and \inlineformula$$\RR$$-linear in \inlineformula$$v$$.
For an arbitrary \inlineformula$$v\in\widehat Z_s^q(X)_{\mathrm{ad}}$$, the class \inlineformula$$\omega(\widehat Z)v$$ is integrable and
\begin{equation}\label{eq:scalar integrable bound}
\deg_H(X)\|\omega(\widehat Z)v\|_{\mathrm{int}}=|\langle \widehat Z,v\rangle|\le\|\widehat Z\|_{\mathrm{int}}\|v\|_{\mathrm{ad}}.
\end{equation}
\end{corollary}

\begin{proof}
In top degree Proposition~\ref{prop:integrable decomposition norm} identifies the integrable space with the adelic space isometrically.
We have \inlineformula$$|\delta(t)|=\deg_H(X)\|t\|_{\mathrm{ad}}$$ by Proposition~\ref{prop:continuous model input orbit}.
Hence \eqref{eq:scalar integrable bound} follows from Proposition~\ref{thm:continuous vertical adelic module} on taking \inlineformula$$C_{\mathrm{ad}}=1/\deg_H(X)$$ by Proposition~\ref{prop:bounded model cap action}.
\end{proof}

\begin{remark}\label{rem:scalar pairing polarization independence}\label{rem:module polarization independence}
By Remark~\ref{rem:polarization independence} the adelic norms for two ample polarizations are equivalent.
They therefore give the same nef cone and equivalent decomposition norms.
The model operators are independent of the polarization, hence so are their limits and the pairing \eqref{eq:scalar integrable intersection}.
\end{remark}

\section{Global theory}\label{sec:global vertical cycles}
\begingroup

Let \inlineformula$$K$$ be a number field with ring of integers \inlineformula$$\CO_K$$ and let \inlineformula$$X$$ be a smooth projective geometrically integral variety of dimension \inlineformula$$n$$ over \inlineformula$$K$$.
We assume that \inlineformula$$X$$ has a regular flat projective model over \inlineformula$$\CO_K$$.
At each finite prime the hypotheses of Section~\ref{chap:nonarchimedean theory} are assumed to hold over \inlineformula$$R_{\mathfrak p}=\CO_{K,\mathfrak p}$$.
We denote the residue field at \inlineformula$$\mathfrak p$$ by \inlineformula$$k(\mathfrak p)$$.

For each embedding \inlineformula$$\sigma:K\hookrightarrow\BC$$ put \inlineformula$$X_\sigma=X\times_{K,\sigma}\BC$$.
Fix an ample line bundle \inlineformula$$H$$ on \inlineformula$$X$$.
On the complex fibres \inlineformula$$X_\sigma$$ choose smooth positive metrics on this bundle compatible with conjugation.

\subsection{Global adelic cycles and Chow groups}\label{subsec:global Chow groups}

Let \inlineformula$$Z\in Z^p(X)$$, where \inlineformula$$1\le p\le n+1$$.
At a finite prime \inlineformula$$\mathfrak p$$ we lift \inlineformula$$Z$$ over \inlineformula$$R_{\mathfrak p}$$.
At an embedding \inlineformula$$\sigma$$ we lift \inlineformula$$\sigma^*Z$$ on \inlineformula$$X_\sigma$$.
Recall from \eqref{eq:limit completed exact sequence} and \eqref{eq:arch period pushout exact sequence} the exact sequences
$$\begin{array}{@{}l@{\qquad}r@{}c@{}c@{}c@{}c@{}c@{}c@{}c@{}l@{}}
\text{Over }R_{\mathfrak p} & 0 & {}\longrightarrow{} & \widehat Z_s^p(X_{\mathfrak p})_{\mathrm{ad}} & {}\xrightarrow{i_{*,\mathrm{ad}}}{} & \widehat Z^p(X_{\mathfrak p})_{\mathrm{ad}} & {}\xrightarrow{j_{\mathrm{ad}}^*}{} & Z^p(X) & {}\longrightarrow{} & 0,\\[4pt]
\text{On }X_\sigma & 0 & {}\longrightarrow{} & \widehat Z_s^p(X_\sigma)_{\mathrm{ad}} & {}\xrightarrow{i_{*,\mathrm{ad}}}{} & \widehat Z^p(X_\sigma)_{\mathrm{ad}} & {}\xrightarrow{j_{\mathrm{ad}}^*}{} & Z^p(X_\sigma) & {}\longrightarrow{} & 0.
\end{array}$$

Write \inlineformula$$F_\infty:X_{\bar\sigma}(\BC)\to X_\sigma(\BC)$$ for complex conjugation.
For a form or current \inlineformula$$\eta$$ of bidegree \inlineformula$$(r,r)$$ and an integral subvariety \inlineformula$$W\subseteq X_\sigma$$ with conjugate \inlineformula$$\overline W$$, we put
$$J\eta=(-1)^r F_\infty^*\eta,\qquad J[W]=[\overline W].$$

In Zhang's definition of an adelic line bundle over \inlineformula$$\QQ$$~\cite{ZhangSmallPoints}, a single model induces the metrics at almost all primes.
We impose the same condition on the local lifts of \inlineformula$$Z$$.

\begin{definition}\label{def:global vertical cycles}
A \emph{global adelic cycle} of codimension \inlineformula$$p$$ is a family
$$\widehat Z=\bigl(Z,(\widehat Z_{\mathfrak p})_{\mathfrak p},(\widehat Z_\sigma)_\sigma\bigr)\in Z^p(X)\times\prod_{\mathfrak p}\widehat Z^p(X_{\mathfrak p})_{\mathrm{ad}}\times\prod_\sigma\widehat Z^p(X_\sigma)_{\mathrm{ad}}$$
satisfying the following conditions.
\begin{enumerate}
\item[(a)] For every \inlineformula$$\mathfrak p$$ and \inlineformula$$\sigma$$ we have
$$j_{\mathrm{ad}}^*\widehat Z_{\mathfrak p}=Z,\qquad j_{\mathrm{ad}}^*\widehat Z_\sigma=\sigma^*Z,\qquad \widehat Z_{\bar\sigma}=J\widehat Z_\sigma.$$
Here \inlineformula$$\sigma^*Z$$ denotes the base change of \inlineformula$$Z$$ to \inlineformula$$X_\sigma$$.
\item[(b)] There is a finite set \inlineformula$$S$$ of places of \inlineformula$$K$$ containing all infinite places such that the following holds over \inlineformula$$U=\Spec\CO_{K,S}$$.
We can find a regular flat projective model \inlineformula$$\CX$$ of \inlineformula$$X$$ and, on \inlineformula$$\CX$$, a cycle \inlineformula$$\widetilde Z$$ extending \inlineformula$$Z$$ such that
$$\widehat Z_{\mathfrak p}=q_{\CX_{\mathfrak p}}(\widetilde Z|_{\CX_{\mathfrak p}}),\qquad \CX_{\mathfrak p}=\CX\times_U\Spec R_{\mathfrak p}\quad(\mathfrak p\notin S).$$
\end{enumerate}
We denote by \inlineformula$$\widehat Z^p(X)_{\mathrm{ad}}$$ the group of global adelic cycles and by \inlineformula$$\widehat Z_v$$ the component of \inlineformula$$\widehat Z$$ at \inlineformula$$v$$.
\end{definition}

Here \inlineformula$$\CO_{K,S}$$ denotes the ring of \inlineformula$$S$$-integers.
On enlarging \inlineformula$$S$$, we may replace \inlineformula$$\widetilde Z$$ by the closure of \inlineformula$$Z$$, since their difference is supported on finitely many fibres.
A further enlargement allows us to change the model, since the identity on \inlineformula$$X$$ extends to an isomorphism of the two models after shrinking \inlineformula$$U$$ \cite[Lemma~32.10.1]{StacksProject}.

For \inlineformula$$v\mid\infty$$ choose one embedding \inlineformula$$\sigma$$ above \inlineformula$$v$$ and set \inlineformula$$X_v=X_\sigma$$.
At a complex place, condition (a) determines the other component by conjugation.
At a real place, the same condition reads \inlineformula$$J\widehat Z_\sigma=\widehat Z_\sigma$$ (Section~\ref{subsec:arch real places}).
For nefness and integrability we use Definitions~\ref{def:arch full positivity} and~\ref{def:total positive integrable cycles} at infinite and finite places, respectively.

\begin{definition}\label{def:global integrable cycles}
The space of integrable global adelic cycles of codimension \inlineformula$$p$$ is defined by
$$\widehat Z^p(X)_{\mathrm{int}}:=\{\widehat Z\in\widehat Z^p(X)_{\mathrm{ad}}:\widehat Z_v\text{ is integrable at every place }v\text{ of }K\}.$$
\end{definition}

\begin{definition}\label{def:global positive cycles}
The global nef cone in codimension \inlineformula$$p$$ is
$$\widehat Z^p(X)_{\mathrm{nef}}:=\{\widehat Z\in\widehat Z^p(X)_{\mathrm{ad}}:\widehat Z_v\text{ is nef at every place }v\text{ of }K\}.$$
\end{definition}

\begin{proposition}\label{prop:global nef decomposition}
For \inlineformula$$1\le p\le n+1$$ we have
$$\widehat Z^p(X)_{\mathrm{int}}=\widehat Z^p(X)_{\mathrm{nef}}-\widehat Z^p(X)_{\mathrm{nef}}.$$
\end{proposition}

\begin{proof}
A difference of two nef cycles is integrable at every place.
Conversely, let \inlineformula$$\widehat Z\in\widehat Z^p(X)_{\mathrm{int}}$$ lie over \inlineformula$$Z$$.
If \inlineformula$$p=n+1$$, all local cycles are nef by the proof of Proposition~\ref{lem:arch full kernel completion} and \eqref{eq:top degree inherited kernel}.
Thus we may take \inlineformula$$\widehat Z=\widehat Z-0$$.

Suppose \inlineformula$$p\le n$$.
The two generic cycles in a local decomposition may depend on the place.
It suffices to prescribe the same generic cycle for all the negative terms.
Fix a regular flat projective \inlineformula$$\CO_K$$-model \inlineformula$$\CX$$ with a very ample line bundle \inlineformula$$\CA$$ on \inlineformula$$\CX$$.
Let \inlineformula$$\widetilde P$$ represent \inlineformula$$c_1(\CA)^p$$ and put \inlineformula$$P=\widetilde P|_X$$.
We shall take \inlineformula$$mP$$ as the generic cycle of the negative term for a sufficiently large integer \inlineformula$$m$$.

Let \inlineformula$$(Y,A)$$ be either \inlineformula$$(\CX,\CA)$$ or \inlineformula$$(X_\sigma,\CA|_{X_\sigma})$$ and let \inlineformula$$D$$ be a cycle of codimension \inlineformula$$p$$ on \inlineformula$$Y$$.
We first show that \inlineformula$$m c_1(A)^p-[D]$$ is a nonnegative rational sum of Chern monomials in globally generated bundles for all sufficiently large \inlineformula$$m$$.
Since \inlineformula$$Y$$ is regular and projective over an affine base, the proof of Lemma~\ref{lem:signed Chern presentation} writes \inlineformula$$[D]$$ as a difference of two such sums.
For each bundle \inlineformula$$E$$ occurring in this sum, choose \inlineformula$$a>0$$ such that \inlineformula$$E^\vee\otimes A^{\otimes a}$$ is globally generated.
Dualizing a generating surjection and twisting gives
$$0\longrightarrow E\longrightarrow (A^{\otimes a})^{\oplus N}\longrightarrow F\longrightarrow0.$$
The quotient \inlineformula$$F$$ is globally generated, and the Whitney formula gives
$$\binom Nj a^j c_1(A)^j=c_j(E)+\sum_{b=0}^{j-1}c_b(E)c_{j-b}(F).$$
Multiply these identities for the factors of a monomial \inlineformula$$M$$.
The product of the first summands is the given monomial.
The remaining terms express \inlineformula$$b_M c_1(A)^p-M$$ as a nonnegative sum for some integer \inlineformula$$b_M>0$$.
Apply this to the positive terms of \inlineformula$$[D]$$ and use that \inlineformula$$c_1(A)^p$$ is itself a Chern monomial.

Enlarge \inlineformula$$S$$ in Definition~\ref{def:global vertical cycles} so that the closure \inlineformula$$\overline Z$$ on \inlineformula$$\CX$$ induces \inlineformula$$\widehat Z_v$$ for every \inlineformula$$v\notin S$$.
Applying the claim to \inlineformula$$D=-\overline Z$$, we see that the two cycles on \inlineformula$$\CX$$
$$\overline Z+m\widetilde P,\qquad m\widetilde P$$
induce positive model cycles at every such prime.

For \inlineformula$$v\in S$$, write \inlineformula$$\widehat Z_v=\widehat Z_{v,+}-\widehat Z_{v,-}$$ with both terms nef and put \inlineformula$$D_v=j_{\mathrm{ad}}^*\widehat Z_{v,-}$$.
At a finite place the claim with \inlineformula$$D=\overline{D_v}$$ gives a nef lift \inlineformula$$\widehat W_v$$ of \inlineformula$$mP-D_v$$, namely the class of \inlineformula$$m\widetilde P-\overline{D_v}$$ on \inlineformula$$\CX$$.

At \inlineformula$$\sigma$$ apply the claim to \inlineformula$$D_\sigma$$ on \inlineformula$$X_\sigma$$.
With quotient metrics on the bundles, the sum of the Chern forms represents the class of \inlineformula$$m\sigma^*P-D_\sigma$$.
By the \inlineformula$$dd^c$$ lemma this sum is the curvature of a positive lift \inlineformula$$\widehat W_\sigma$$ (Definition~\ref{def:arch full positivity}).
At real places we average the decomposition and the lift under \inlineformula$$J$$ as in Section~\ref{subsec:arch real places}.
At conjugate embeddings we choose conjugate lifts and decompositions.

As \inlineformula$$S$$ is finite, we can take the same \inlineformula$$m$$ at all places.
Adding the chosen lift to both terms at each \inlineformula$$v\in S$$, we have, after base change at infinity,
$$j_{\mathrm{ad}}^*(\widehat Z_{v,+}+\widehat W_v)=Z+mP,\qquad j_{\mathrm{ad}}^*(\widehat Z_{v,-}+\widehat W_v)=mP.$$
These are precisely the generic cycles of the two model cycles outside \inlineformula$$S$$.
Hence we have global nef cycles \inlineformula$$\widehat Z_+,\widehat Z_-$$ with \inlineformula$$\widehat Z_+-\widehat Z_-=\widehat Z$$.
\end{proof}

The map \inlineformula$$j_{\mathrm{ad}}^*:\widehat Z\mapsto Z$$ gives the exact sequence
\begin{equation}\label{eq:global total exact sequence}
0\longrightarrow\bigoplus_v\widehat Z_s^p(X_v)_{\mathrm{int}}
\xrightarrow{i_{*,\mathrm{ad}}}\widehat Z^p(X)_{\mathrm{int}}
\xrightarrow{j_{\mathrm{ad}}^*}Z^p(X)\longrightarrow0.
\end{equation}
Indeed, take the closure of \inlineformula$$Z$$ on a regular projective model and choose Green currents of smooth curvature compatibly with conjugation.
This lift is integrable by Lemma~\ref{lem:signed Chern presentation} and Proposition~\ref{lem:arch full kernel completion}.
Two lifts differ locally by vertical cycles, and these differences have finite support by Definition~\ref{def:global vertical cycles}(b).
Conversely, we may add any such integrable family by including its support in \inlineformula$$S$$.

Let \inlineformula$$D$$ be an integral closed subscheme of codimension \inlineformula$$p-1$$ on a regular projective \inlineformula$$\CO_K$$-model \inlineformula$$\CY$$ of \inlineformula$$X$$.
For \inlineformula$$f\in K(D)^\times$$ let \inlineformula$$\widehat{\div}_D(f)$$ be the adelic cycle over \inlineformula$$\div_D(f)|_X$$ defined as follows.
At \inlineformula$$\mathfrak p$$ its component is \inlineformula$$q_{\CY_{\mathfrak p}}(\div_D(f)|_{\CY_{\mathfrak p}})$$.
At \inlineformula$$\sigma$$ its component is the image of the principal pair \eqref{eq:arch principal cycle}.
Its Green current is the direct image of \inlineformula$$-\log|f|^2$$ from \inlineformula$$D_\sigma$$ if \inlineformula$$D$$ is horizontal, and zero otherwise.
Both \inlineformula$$\widehat{\div}_D(f)$$ and its negative are nef.
Indeed, the local Chow classes vanish at the finite places, and the curvature at infinity vanishes by the Poincar\'e--Lelong formula.

\begin{definition}\label{def:global adelic Chow}
Let \inlineformula$$\widehat R^p(X)\subseteq\widehat Z^p(X)_{\mathrm{int}}$$ be the \inlineformula$$\QQ$$-subspace spanned by the principal cycles \inlineformula$$\widehat{\div}_D(f)$$ as \inlineformula$$\CY,D,f$$ vary.
The adelic Chow groups are defined by
$$\widehat\Ch^p(X)_{\mathrm{int}}:=\widehat Z^p(X)_{\mathrm{int}}/\widehat R^p(X),\qquad \widehat\Ch^p(X)_{\mathrm{ad}}:=\widehat Z^p(X)_{\mathrm{ad}}/\widehat R^p(X).$$
\end{definition}

\Needspace{8\baselineskip}
As in \eqref{eq:global total exact sequence}, \inlineformula$$\ker j_{\mathrm{ad}}^*$$ on \inlineformula$$\widehat Z^p(X)_{\mathrm{ad}}$$ is \inlineformula$$\bigoplus_v\widehat Z_s^p(X_v)_{\mathrm{ad}}$$.
At a finite prime put \inlineformula$$\lambda_{\mathfrak p}=\log N\mathfrak p$$, where \inlineformula$$N\mathfrak p=\#k(\mathfrak p)$$.
Put \inlineformula$$\lambda_v=1$$ for \inlineformula$$v\mid\infty$$.
Denote by \inlineformula$$\widehat Z_s^p(X)_{\mathrm{ad}}$$ the completion of this direct sum for the norm
\begin{equation}\label{eq:global weighted vertical norm}
\|u\|_{\mathrm{ad}}:=\sum_v\lambda_v\|u_v\|_{\mathrm{ad}},\qquad u=(u_v)_v.
\end{equation}
The local norms are those of Definitions~\ref{def:completion over all models} and~\ref{def:arch vertical completion}.
Since \inlineformula$$J$$ is an isometry, the norm at a complex place is independent of the choice of embedding.
On the direct sum in \eqref{eq:global total exact sequence} put \inlineformula$$\|u\|_{\mathrm{int}}=\sum_v\lambda_v\|u_v\|_{\mathrm{int}}$$.

For a fixed generic cycle and fixed lifts outside \inlineformula$$S$$, convergence in either norm is equivalent to local convergence at the places in \inlineformula$$S$$.
If \inlineformula$$S$$ varies, the completion for \eqref{eq:global weighted vertical norm} may contain families of infinite support.

\begin{proposition}\label{prop:global vertical completion}
Let \inlineformula$$((z_{\mathfrak p})_{\mathfrak p},(z_\sigma)_\sigma)$$ be a family of vertical classes in the local adelic completions.
The family belongs to \inlineformula$$\widehat Z_s^p(X)_{\mathrm{ad}}$$ if and only if
$$\sum_{\mathfrak p}\log N\mathfrak p\,\|z_{\mathfrak p}\|_{\mathrm{ad}}<\infty,\qquad z_{\bar\sigma}=Jz_\sigma\quad\text{for every }\sigma.$$

Vertical cycles on regular projective \inlineformula$$\CO_K$$-models, with smooth forms at infinity compatible with conjugation, have dense image.
\end{proposition}

\begin{proof}
If \inlineformula$$(z_m)$$ is Cauchy for \eqref{eq:global weighted vertical norm}, then \inlineformula$$(z_{m,v})_m$$ converges to some \inlineformula$$z_v$$ in each local completion.
Continuity of \inlineformula$$J$$ implies \inlineformula$$z_{\bar\sigma}=Jz_\sigma$$, and for \inlineformula$$z=(z_v)_v$$ Fatou's lemma gives
$$\|z_m-z\|_{\mathrm{ad}}\le\liminf_{j\to\infty}\|z_m-z_j\|_{\mathrm{ad}}\longrightarrow0\qquad(m\to\infty).$$
Conversely, let \inlineformula$$z_F$$ be the restriction of a summable family \inlineformula$$z$$ satisfying the conjugation condition to the infinite places and a finite set \inlineformula$$F$$ of primes.
As \inlineformula$$F$$ increases,
$$\|z-z_F\|_{\mathrm{ad}}=\sum_{\mathfrak p\notin F}\log N\mathfrak p\,\|z_{\mathfrak p}\|_{\mathrm{ad}}\longrightarrow0.$$
For fixed \inlineformula$$F$$, local model cycles and smooth forms approximate \inlineformula$$z_F$$ by Definitions~\ref{def:completion over all models} and~\ref{def:arch vertical completion}.
Take conjugate forms at conjugate embeddings and average by \inlineformula$$(1+J)/2$$ at real places.

We now realize these finitely many local cycles on one model.
Fix a regular flat projective \inlineformula$$\CO_K$$-model \inlineformula$$\CX$$.
Taking regular refinements of the diagonal closures, we may represent the cycles on projective models \inlineformula$$\rho_{\mathfrak p}:\CY_{\mathfrak p}\to\CX_{R_{\mathfrak p}}$$ for \inlineformula$$\mathfrak p\in F$$.
Spread out each projective embedding over a neighbourhood of \inlineformula$$\mathfrak p$$ disjoint from \inlineformula$$F\setminus\{\mathfrak p\}$$.
Since \inlineformula$$\rho_{\mathfrak p}|_X=\mathrm{id}_X$$, after shrinking we may suppose that \inlineformula$$\rho_{\mathfrak p}$$ is an isomorphism off \inlineformula$$\mathfrak p$$ \cite[Lemma~32.10.1]{StacksProject}.
We can therefore glue the local models to \inlineformula$$\CX$$ outside \inlineformula$$F$$.
The resulting morphism \inlineformula$$\rho:\CY\to\CX$$ is proper and \inlineformula$$\CY$$ is regular and flat over \inlineformula$$\CO_K$$.

To see that \inlineformula$$\rho$$ is projective, let \inlineformula$$A_{\mathfrak p}$$ be a \inlineformula$$\rho_{\mathfrak p}$$-ample Cartier divisor.
Since \inlineformula$$\CX$$ is regular, the closure of \inlineformula$$(A_{\mathfrak p})_\eta$$ on \inlineformula$$\CX$$ is Cartier.
Thus the divisor
$$D_{\mathfrak p}=A_{\mathfrak p}-\rho_{\mathfrak p}^*\overline{(A_{\mathfrak p})_\eta}$$
is vertical and extends by zero to \inlineformula$$\CY$$.
Let \inlineformula$$x\in\CX$$ lie over \inlineformula$$\mathfrak p\in F$$.
On \inlineformula$$\rho^{-1}(x)$$ the pullback from \inlineformula$$\CX$$ is trivial and \inlineformula$$D_{\mathfrak q}$$ vanishes for \inlineformula$$\mathfrak q\ne\mathfrak p$$.
Hence \inlineformula$$\sum_{\mathfrak q\in F} D_{\mathfrak q}$$ restricts to the ample class of \inlineformula$$A_{\mathfrak p}$$.
All other fibres are points, so the sum is \inlineformula$$\rho$$-ample \cite[Lemmas~37.50.1--37.50.3]{StacksProject}.
In particular \inlineformula$$\CY$$ is projective over \inlineformula$$\CO_K$$.
The sum of the chosen vertical cycles has the required local components.
\end{proof}

\Needspace{11\baselineskip}
\subsection{Intersection of global adelic cycles}\label{subsec:global cycle products}\label{subsec:global vertical action degree}

Let \inlineformula$$\widehat Z\in\widehat Z^p(X)_{\mathrm{int}}$$ and \inlineformula$$\widehat W\in\widehat Z^q(X)_{\mathrm{ad}}$$, where \inlineformula$$p,q\ge1$$ and \inlineformula$$p+q\le n+1$$.
Suppose that their generic cycles \inlineformula$$Z$$ and \inlineformula$$W$$ meet properly on \inlineformula$$X$$.
Using the local products of Theorems~\ref{prop:arch positivity proper product} and~\ref{prop:integrable intersection with fixed generic cycles}, we put
$$\widehat Z\cdot\widehat W=\bigl(Z\cdot W,(\widehat Z_v\cdot\widehat W_v)_v\bigr).$$
Condition (b) of Definition~\ref{def:global vertical cycles} asks whether one extension of \inlineformula$$Z\cdot W$$ induces these products at almost all primes.

\begin{thm}\label{prop:global proper intersection}\label{thm:global adelic Chow product}
Intersection defines two \inlineformula$$\QQ$$-bilinear pairings
$$\widehat Z^p(X)_{\mathrm{int}}\underset{\mathrm{proper}}{\times}\widehat Z^q(X)_{\mathrm{ad}}\longrightarrow\widehat Z^{p+q}(X)_{\mathrm{ad}},\qquad \widehat Z^p(X)_{\mathrm{int}}\underset{\mathrm{proper}}{\times}\widehat Z^q(X)_{\mathrm{int}}\longrightarrow\widehat Z^{p+q}(X)_{\mathrm{int}}.$$
The second product is commutative, and we write \inlineformula$$\widehat W\cdot\widehat Z=\widehat Z\cdot\widehat W$$ for the mixed product.
Suppose three cycles have total codimension at most \inlineformula$$n+1$$ and at least two are integrable.
The product is associative if the three generic cycles meet properly in pairs and as a triple.

Fix \inlineformula$$Z,W$$.
The mixed pairing is jointly continuous for the weighted norms \inlineformula$$(\|\cdot\|_{\mathrm{int}},\|\cdot\|_{\mathrm{ad}})\to\|\cdot\|_{\mathrm{ad}}$$, with varying exceptional sets.
If we fix both lifts outside a finite set \inlineformula$$S$$ containing all infinite places, the second pairing is jointly continuous for the decomposition norms at \inlineformula$$v\in S$$.

Modulo rational equivalence, \inlineformula$$\widehat\Ch^*(X)_{\mathrm{int}}$$ is a commutative graded \inlineformula$$\QQ$$-algebra and \inlineformula$$\widehat\Ch^*(X)_{\mathrm{ad}}$$ is a graded module over it.
\end{thm}

\begin{lemma}\label{lem:global product common model}
The family \inlineformula$$\widehat Z\cdot\widehat W$$ is an adelic cycle over \inlineformula$$Z\cdot W$$.
For arithmetic cycles on a common regular projective model, the adelic product is induced by the product of Gillet and Soul\'e.
\end{lemma}

\begin{proof}
At infinity \inlineformula$$\sigma^*(Z\cdot W)=\sigma^*Z\cdot\sigma^*W$$, and the Green product commutes with \inlineformula$$J$$ by Section~\ref{subsec:arch real places}.

Enlarge the union \inlineformula$$S$$ of the exceptional sets so that the closures on a single model \inlineformula$$\CX/\CO_{K,S}$$ induce both lifts (Definition~\ref{def:global vertical cycles}).
We further enlarge \inlineformula$$S$$ by the images of the finitely many vertical components of \inlineformula$$|\overline Z|\cap|\overline W|$$.
The closures then meet properly, and the generic point of each component of their intersection lies over \inlineformula$$K$$.
The intersection multiplicities are therefore those of \inlineformula$$Z\cdot W$$.
Flat base change gives
$$\widehat Z_{\mathfrak p}\cdot\widehat W_{\mathfrak p}=q_{\CX_{\mathfrak p}}\bigl(\overline{Z\cdot W}^{\,\CX}|_{\CX_{\mathfrak p}}\bigr)\qquad(\mathfrak p\notin S).$$

Suppose now that both lifts are induced by arithmetic cycles on a regular projective model over \inlineformula$$\CO_K$$.
Denote the corresponding model cycles, including their vertical components, by \inlineformula$$\widetilde Z,\widetilde W$$.
Proposition~\ref{prop:intersection on a regular model} and \eqref{eq:arch integrable times adelic} give the Gillet--Soul\'e formula \cite[(4.2.2.1)]{GilletSoule1990ArithmeticIntersection}
$$(\widetilde Z,(g_\sigma)_\sigma)\cdot(\widetilde W,(h_\sigma)_\sigma)=(\widetilde Z\cdot\widetilde W,(g_\sigma*h_\sigma)_\sigma).$$
\end{proof}

For fixed \inlineformula$$Z,W$$ the lifts vary by vertical cycles.
Since their supports may vary, we need a curvature bound independent of the place.

\begin{lemma}\label{lem:global uniform curvature and continuity}
For \inlineformula$$\widehat Z\in\widehat Z^p(X)_{\mathrm{int}}$$, the curvature operators on \inlineformula$$\widehat Z_s^q(X_v)_{\mathrm{ad}}$$ satisfy
$$\sup_v\|\omega(\widehat Z_v)\|_{\mathrm{op}}<\infty.$$
For fixed \inlineformula$$Z,W$$ the first pairing of Theorem~\ref{prop:global proper intersection} is jointly continuous in the weighted norms even when the exceptional sets vary.
\end{lemma}

\begin{proof}
Let \inlineformula$$\widetilde Z$$ be a cycle on \inlineformula$$\CX/\CO_{K,S}$$ inducing \inlineformula$$\widehat Z_{\mathfrak p}$$ for \inlineformula$$\mathfrak p\notin S$$.
The base \inlineformula$$\Spec\CO_{K,S}$$ is affine, so the proof of Lemma~\ref{lem:signed Chern presentation} gives \inlineformula$$[\widetilde Z]=\sum_\nu a_\nu M_\nu$$ with \inlineformula$$a_\nu\in\QQ$$ and \inlineformula$$M_\nu$$ a Chern monomial in globally generated bundles.
Since the bundles remain globally generated after localization, \eqref{eq:uniform Chern cap estimate} gives
$$\sup_{\mathfrak p\notin S}\|\omega(\widehat Z_{\mathfrak p})\|_{\mathrm{op}}\le C_{p,q,X,H}\sum_\nu |a_\nu|\,\deg_H(M_\nu|_X).$$
At the remaining places in \inlineformula$$S$$, it suffices to apply Propositions~\ref{prop:arch sharp scalar pairing} and~\ref{thm:continuous vertical adelic module}.

By \eqref{eq:global total exact sequence} choose integrable lifts \inlineformula$$\widehat Z_0,\widehat W_0$$ of \inlineformula$$Z,W$$.
Write \inlineformula$$\widehat Z=\widehat Z_0+i_{*,\mathrm{ad}}u$$ and \inlineformula$$\widehat W=\widehat W_0+i_{*,\mathrm{ad}}t$$.
At each place \inlineformula$$v$$ we have
$$i_{*,\mathrm{ad}}^{-1}\bigl(\widehat Z_v\cdot\widehat W_v-\widehat Z_{0,v}\cdot\widehat W_{0,v}\bigr)=\omega(\widehat Z_{0,v})t_v+\omega(\widehat W_{0,v})u_v+\omega(i_{*,\mathrm{ad}}u_v)t_v.$$
The two linear terms are bounded by the first assertion and the inequality \inlineformula$$\|u\|_{\mathrm{ad}}\le\|u\|_{\mathrm{int}}$$.
Since the constant \inlineformula$$C_{\mathrm{ad}}$$ in \eqref{eq:continuous integrable adelic cap bound} is independent of \inlineformula$$\mathfrak p$$, we may take \inlineformula$$C$$ to be the maximum of this constant and the archimedean bounds.
For the last term, \inlineformula$$\lambda_v\ge\log 2$$ gives
$$\|(\omega(i_{*,\mathrm{ad}}u_v)t_v)_v\|_{\mathrm{ad}}\le C\sup_v\|u_v\|_{\mathrm{int}}\,\|t\|_{\mathrm{ad}}\le\frac{C}{\log 2}\|u\|_{\mathrm{int}}\|t\|_{\mathrm{ad}}.$$
\end{proof}

Suppose \inlineformula$$\widehat Z,\widehat Z'$$ represent the same Chow class and that \inlineformula$$Z$$ and \inlineformula$$Z'$$ both meet \inlineformula$$W$$ properly.
Since \inlineformula$$|Z'-Z|\subseteq|Z'|\cup|Z|$$, the difference \inlineformula$$Z'-Z$$ also meets \inlineformula$$W$$ properly.
Hence, by bilinearity,
$$\widehat Z'\cdot\widehat W-\widehat Z\cdot\widehat W=(\widehat Z'-\widehat Z)\cdot\widehat W.$$

\begin{lemma}\label{lem:global product principal relations}
Let \inlineformula$$\widehat R\in\widehat R^p(X)$$.
If its generic cycle meets \inlineformula$$W$$ properly, then \inlineformula$$\widehat R\cdot\widehat W\in\widehat R^{p+q}(X)$$.
\end{lemma}

\begin{proof}
Choose a common regular projective refinement \inlineformula$$\CX$$ of the finitely many models occurring in \inlineformula$$\widehat R$$ as in Proposition~\ref{prop:global vertical completion}.
Pull the cycles back to \inlineformula$$\CX$$ with supports.
The maps induce the identity on \inlineformula$$X$$ and hence leave the Green currents unchanged \cite[\S4.4.3, construction and Theorem~4.4.3(1)]{GilletSoule1990ArithmeticIntersection}.
The sum of the pullbacks is zero in the arithmetic Chow group of \inlineformula$$\CX$$.
We may therefore write
$$\widehat R=\widehat{\div}(\mathbf f),\qquad \mathbf f=\sum_i a_i(D_i,f_i),\quad a_i\in\QQ,\quad f_i\in K(D_i)^\times,$$
where \inlineformula$$\mathbf f$$ is a rational \inlineformula$$K_1$$-chain and each \inlineformula$$D_i$$ is integral of codimension \inlineformula$$p-1$$ on \inlineformula$$\CX$$.

Choose a model lift \inlineformula$$\widehat W_0$$ on \inlineformula$$\CX$$.
Then \inlineformula$$\widehat W-\widehat W_0$$ is vertical.
Since \inlineformula$$\widehat R$$ has trivial Chow class at each finite place and zero curvature at infinity, we have
$$\widehat R\cdot\widehat W=\widehat R\cdot\widehat W_0.$$
By hypothesis \inlineformula$$\div(\mathbf f|_X)$$ meets \inlineformula$$W$$ properly.
Clearing denominators, we may apply \cite[\S4.8 and Proposition~4.9]{Gubler2002Moving} to \inlineformula$$\mathbf f$$ and \inlineformula$$\widehat W_0$$.
Modulo principal arithmetic cycles on \inlineformula$$\CX$$, the finite components are vertical rational equivalences, and the currents at infinity belong to \inlineformula$$\operatorname{im}\partial+\operatorname{im}\bar\partial$$.
Thus all these components vanish in the local cycle groups.
Hence \inlineformula$$\widehat R\cdot\widehat W$$ belongs to \inlineformula$$\widehat R^{p+q}(X)$$ by Definition~\ref{def:global adelic Chow}.
\end{proof}

\begin{proof}[Proof of Theorem~\ref{prop:global proper intersection}]
Lemma~\ref{lem:global product common model} shows that the local products define an adelic cycle.
Integrability in Definition~\ref{def:global integrable cycles} is a local condition.
Thus the assertions on integrability, bilinearity, commutativity and associativity reduce to Theorems~\ref{prop:arch positivity proper product} and~\ref{prop:integrable intersection with fixed generic cycles}.
With both lifts fixed off \inlineformula$$S$$, joint continuity in the decomposition norms reduces to continuity at the finitely many places in \inlineformula$$S$$.
Lemma~\ref{lem:global uniform curvature and continuity} gives continuity of the mixed pairing even when \inlineformula$$S$$ varies.

To compare two products, let \inlineformula$$(\widehat Z,\widehat W)$$ and \inlineformula$$(\widehat Z',\widehat W')$$ represent the same two classes, each pair in proper position.
We need a common representative of the second class.
Chow's moving lemma~\cite[\S11.4]{Fulton1998IntersectionTheory} gives \inlineformula$$W''\sim W$$ meeting both \inlineformula$$Z$$ and \inlineformula$$Z'$$ properly.
Write
$$W''-W=\sum_i a_i\,\div_{D_i}(f_i),\qquad a_i\in\QQ,\quad f_i\in K(D_i)^\times.$$
Taking the closures \inlineformula$$\overline D_i$$ of \inlineformula$$D_i$$ on a common regular projective model, we lift this relation by putting
$$\widehat W''=\widehat W+\sum_i a_i\,\widehat{\div}_{\overline D_i}(f_i)\equiv\widehat W\pmod{\widehat R^q(X)}.$$
Three applications of Lemma~\ref{lem:global product principal relations} give
$$\widehat Z\cdot\widehat W\equiv\widehat Z\cdot\widehat W''\equiv\widehat Z'\cdot\widehat W''\equiv\widehat Z'\cdot\widehat W'\pmod{\widehat R^{p+q}(X)}.$$
For associativity, choose the first two generic cycles \inlineformula$$Z,W$$ in proper position.
By the moving lemma we can choose the third cycle to meet both of them and every component of \inlineformula$$|Z|\cap|W|$$ properly.
Associativity on cycles now gives the algebra and module laws, which persist after extension of scalars to \inlineformula$$\RR$$.
\end{proof}

When \inlineformula$$p+q=n+1$$, two cycles on \inlineformula$$X$$ meet properly if and only if their supports are disjoint.
Their adelic product is then vertical.
Let \inlineformula$$\delta_{\mathfrak p}$$ and \inlineformula$$\delta_\sigma$$ denote the continuous extensions of the degree over \inlineformula$$k(\mathfrak p)$$ and of integration over \inlineformula$$X_\sigma$$, respectively.
For \inlineformula$$w=(w_v)_v\in\widehat Z_s^{n+1}(X)_{\mathrm{ad}}$$ the arithmetic degree is defined by
\begin{equation}\label{eq:global arithmetic degree}
\widehat{\deg}(w):=\sum_{\mathfrak p}\log N\mathfrak p\,\delta_{\mathfrak p}(w_{\mathfrak p})+\frac12\sum_{\sigma:K\hookrightarrow\BC}\delta_\sigma(w_\sigma).
\end{equation}
Proposition~\ref{prop:continuous model input orbit} at the finite places and Definition~\ref{def:arch vertical completion} at infinity give
$$|\delta_{\mathfrak p}(w_{\mathfrak p})|=\deg_H(X)\|w_{\mathfrak p}\|_{\mathrm{ad}},\qquad |\delta_\sigma(w_\sigma)|=\deg_H(X)\|w_\sigma\|_{\mathrm{ad}}.$$

Conjugate embeddings give equal integrals by \eqref{eq:integral under signed conjugation}, so a complex place contributes with weight one and a real place with weight \inlineformula$$1/2$$.
Proposition~\ref{prop:global vertical completion} now implies absolute convergence in \eqref{eq:global arithmetic degree} and the bound \inlineformula$$|\widehat{\deg}(w)|\le\deg_H(X)\|w\|_{\mathrm{ad}}$$.

The arithmetic degree of a principal divisor is zero.
For a vertical curve this is the degree formula over the residue field.
For a horizontal curve it is the product formula on the normalization.
Thus the degree is defined on \inlineformula$$\widehat\Ch^{n+1}(X)_{\mathrm{ad}}$$.

\begin{corollary}\label{cor:global complementary intersection}
Suppose \inlineformula$$p,q\ge1$$ and \inlineformula$$p+q=n+1$$.
Let \inlineformula$$\widehat Z\in\widehat Z^p(X)_{\mathrm{int}}$$ and \inlineformula$$\widehat W\in\widehat Z^q(X)_{\mathrm{ad}}$$ have disjoint generic supports.
Then the pairing
$$(\widehat Z,\widehat W)\longmapsto\widehat{\deg}\bigl(i_{*,\mathrm{ad}}^{-1}(\widehat Z\cdot\widehat W)\bigr)\in\RR$$
is \inlineformula$$\QQ$$-bilinear wherever defined and symmetric on integrable cycles.
\end{corollary}

\begin{proof}
Since \inlineformula$$Z\cdot W=0$$, it suffices to compose the vertical product of Theorem~\ref{prop:global proper intersection} with \eqref{eq:global arithmetic degree}.
\end{proof}

\Needspace{8\baselineskip}
\begin{proposition}\label{thm:global integrable vertical pairing}
Let \inlineformula$$p,q\ge1$$ with \inlineformula$$p+q\le n+1$$.
The local curvature maps induce a pairing
$$\widehat\Ch^p(X)_{\mathrm{int}}\times\widehat Z_s^q(X)_{\mathrm{ad}}\longrightarrow\widehat Z_s^{p+q}(X)_{\mathrm{ad}},\qquad ([\widehat Z],u)\longmapsto\omega([\widehat Z])u.$$
For \inlineformula$$u=(u_v)_v$$, Definitions~\ref{def:arch curvature by star product} and~\ref{def:intersection with an integrable class} give
$$\bigl(\omega([\widehat Z])u\bigr)_v=\omega([\widehat Z_v])u_v=\omega(\widehat Z_v)u_v.$$

The pairing is linear over \inlineformula$$\QQ$$ in the first variable and over \inlineformula$$\RR$$ in the second.
For fixed \inlineformula$$[\widehat Z]$$ it is bounded with respect to \eqref{eq:global weighted vertical norm}.
\end{proposition}

\begin{proof}
On families \inlineformula$$u$$ of finite support the pairing is characterized by
$$i_{*,\mathrm{ad}}\bigl(\omega(\widehat Z)u\bigr)=\widehat Z\cdot i_{*,\mathrm{ad}}u.$$
The local pairings are independent of representatives, linear in each variable and compatible with \inlineformula$$J$$ (Section~\ref{subsec:arch real places}).
Summing the local estimates with the weights in \eqref{eq:global weighted vertical norm} gives
$$\|\omega([\widehat Z])u\|_{\mathrm{ad}}\le\bigl(\sup_v\|\omega(\widehat Z_v)\|_{\mathrm{op}}\bigr)\|u\|_{\mathrm{ad}}.$$
By Lemma~\ref{lem:global uniform curvature and continuity} the supremum is bounded independently of the support of the family.
This proves the asserted continuity and gives the unique extension to the completion.
\end{proof}

For two integrable classes take representatives in proper position as in Theorem~\ref{prop:global proper intersection}.
Applying Theorem~\ref{prop:arch positivity proper product} and Proposition~\ref{prop:successive integrable caps} at the respective places gives
$$\omega([\widehat Z]\cdot[\widehat W])=\omega([\widehat Z])\circ\omega([\widehat W]).$$
Thus \inlineformula$$\widehat Z_s^*(X)_{\mathrm{ad}}$$ is a graded module over \inlineformula$$\widehat\Ch^*(X)_{\mathrm{int}}$$.

\Needspace{10\baselineskip}
\subsection{Tautological Chern classes of adelic vector bundles}\label{subsec:global Chern classes}

\begin{definition}[Adelic vector bundle]\label{def:global adelic vector bundle}
Let \inlineformula$$E$$ be a vector bundle of rank \inlineformula$$r\ge1$$ on \inlineformula$$X$$.
At each place \inlineformula$$v$$ let \inlineformula$$\|\cdot\|_v$$ be a continuous metric on \inlineformula$$E$$.
We require ultrametric norms at the finite places and Hermitian norms compatible with conjugation at infinity.
Let
$$\pi:P=\BP_X(E)\longrightarrow X,\qquad \xi=\CO_P(1)$$
be the projective bundle of one-dimensional quotients of \inlineformula$$E$$ and the tautological quotient line bundle, respectively.
For \inlineformula$$x\in P_v^{\mathrm{an}}$$, the quotient map \inlineformula$$\phi_x:(\pi^*E)_x\twoheadrightarrow\xi_x$$ induces the norm
$$\|\ell\|_{v,x}=\inf\bigl\{\|e\|_{\pi^*E,v,x}\bigm| e\in(\pi^*E)_x,\ \phi_x(e)=\ell\bigr\}.$$
At a finite prime \inlineformula$$\mathfrak p$$, choose a model of \inlineformula$$\xi^{\otimes a}$$ over \inlineformula$$R_{\mathfrak p}$$ for some \inlineformula$$a\ge1$$.
Taking the \inlineformula$$a$$-th root of the induced metric gives a rational model metric on \inlineformula$$\xi$$.
Following~\cite{GaoAdelicVectorBundles}, we call \inlineformula$$\overline E$$ \emph{adelic} if the following conditions hold.
At each finite place the quotient metric is a uniform limit of rational model metrics.
For some finite set \inlineformula$$S$$ containing all infinite places, one model over \inlineformula$$\Spec\CO_{K,S}$$ induces both the approximations and their limit outside \inlineformula$$S$$.

We call \inlineformula$$\overline E$$ \emph{integrable} if there is an isometry \inlineformula$$\overline\xi\simeq\overline A-\overline B$$ with \inlineformula$$\overline A,\overline B$$ nef adelic rational line bundles on \inlineformula$$P$$.
Choose \inlineformula$$A_\ell,B_\ell$$ converging uniformly at each place to the metrics on \inlineformula$$A,B\in\Pic(P)_\QQ$$.
After enlarging \inlineformula$$S$$ we take the approximations constant off \inlineformula$$S$$.
At finite places we use relatively nef models and at infinity smooth semipositive metrics compatible with conjugation.
\end{definition}

Recall that if \inlineformula$$s_j(E)=\pi_*c_1(\xi)^{r-1+j}$$, then \inlineformula$$c_t(E)=(\sum_{j\ge0}(-t)^js_j(E))^{-1}$$.
Thus \inlineformula$$c_i(E)$$ is an alternating sum of products of Segre classes.
To define each term in \inlineformula$$\widehat\Ch^i(X)_{\mathrm{ad}}$$, we take the product on a fibre power of \inlineformula$$P$$ and push it forward.

\Needspace{8\baselineskip}
\begin{definition}[Tautological Chern classes]\label{def:adelic vector Chern classes}
Let \inlineformula$$\overline E$$ be an integrable adelic vector bundle of rank \inlineformula$$r$$ and fix \inlineformula$$1\le i\le\min(r,n+1)$$.
For an ordered composition \inlineformula$$\lambda=(\lambda_1,\ldots,\lambda_k)$$ of \inlineformula$$i$$ put
$$f:Y=P^{\times_X k}\longrightarrow X,\qquad d=k(r-1),\qquad m=\sum_{a=1}^k(r-1+\lambda_a)=d+i.$$
Denote by \inlineformula$$\overline\xi_a$$ the pullback of \inlineformula$$\overline\xi$$ from the \inlineformula$$a$$-th factor.
Taking \inlineformula$$r-1+\lambda_a$$ copies of \inlineformula$$\xi_a$$ for each factor gives \inlineformula$$m$$ line bundles on \inlineformula$$Y$$.
Choose rational sections \inlineformula$$s_1,\ldots,s_m$$ in succession so that every subfamily of their divisors meets properly on \inlineformula$$Y$$.

Let \inlineformula$$\overline{\CE}_0$$ be a smooth Hermitian model of \inlineformula$$E$$ and \inlineformula$$M^0$$ the induced metrics.
Intersect the \inlineformula$$m$$ arithmetic divisors on the fibre product of the projective bundles of \inlineformula$$\CE_0$$.
Their direct image \inlineformula$$\widehat Z^0$$ has codimension \inlineformula$$m-d=i$$.
Replacing the metrics by those of \inlineformula$$A_\ell-B_\ell$$ in Definition~\ref{def:global adelic vector bundle} changes only the vertical part.
For the induced metrics \inlineformula$$M^{(\ell)}$$ define the lift \inlineformula$$\widehat Z(M^{(\ell)})$$ of \inlineformula$$j_{\mathrm{ad}}^*\widehat Z^0$$ by
$$\widehat Z_v(M^{(\ell)})=\widehat Z^0_v+i_{*,\mathrm{ad}}\Delta_v(M^{(\ell)},M^0),$$
where \inlineformula$$\Delta_v$$ is defined below.
Taking the limit in the adelic norm over the fixed cycle, we put
\begin{equation}\label{eq:adelic Segre monomial}
\widehat S_\lambda(\overline E)=f_*\left(\prod_{a=1}^k\widehat c_1(\overline\xi_a)^{r-1+\lambda_a}\right):=\left[\lim_{\ell\to\infty}\widehat Z(M^{(\ell)})\right].
\end{equation}
Write \inlineformula$$\widehat s_i(\overline E):=\widehat S_{(i)}(\overline E)$$.
We define the \inlineformula$$i$$-th \emph{tautological Chern class} of \inlineformula$$\overline E$$ by
\begin{equation}\label{eq:adelic Chern all degrees}
\overline E\longmapsto\widehat c_i(\overline E):=\sum_{\substack{\lambda_1+\cdots+\lambda_k=i\\k\ge1,\ \lambda_a\ge1}}(-1)^{i-k}\widehat S_\lambda(\overline E)\in\widehat\Ch^i(X)_{\mathrm{ad}}.
\end{equation}
Set \inlineformula$$\widehat c_0(\overline E)=1$$ and \inlineformula$$\widehat c_i(\overline E)=0$$ for \inlineformula$$i>\min(r,n+1)$$.
\end{definition}

\Needspace{6\baselineskip}
\begin{thm}\label{thm:adelic vector Chern classes}
For fixed rational sections the limit in \eqref{eq:adelic Segre monomial} exists.
It is independent of the Hermitian model, the nef decomposition and the approximations.
Its class modulo rational equivalence is independent of the sections.
In particular \inlineformula$$\widehat c_i(\overline E)$$ depends only on the isometry class of \inlineformula$$\overline E$$ and restricts to \inlineformula$$c_i(E)\in\Ch^i(X)_\QQ$$ on \inlineformula$$X$$.
\end{thm}

In defining \inlineformula$$\Delta_v(M,M')$$ we fix \inlineformula$$\lambda$$ and the generic identifications of the \inlineformula$$m$$ line bundles on \inlineformula$$Y$$.
Let \inlineformula$$M,M'$$ be two sets of metrics, rational model metrics at finite places and smooth metrics at infinity.
We change \inlineformula$$M'$$ to \inlineformula$$M$$ one factor at a time, in the order \inlineformula$$1,\ldots,m$$.
Put
$$g_b=-\log\frac{\|\cdot\|_{M_b}}{\|\cdot\|_{M'_b}},\qquad \Theta_b=\prod_{a<b}c_1(M_a)\prod_{a>b}c_1(M'_a).$$

At \inlineformula$$v=\mathfrak p$$ take the product of the models of \inlineformula$$Y$$ defining \inlineformula$$M,M'$$ with a model of \inlineformula$$X$$.
In this product take the closure of the graph of \inlineformula$$f$$.
Since \inlineformula$$f$$ is flat, we may blow up the base off the generic fibre so that the strict transform is flat \cite[Lemma~38.31.1]{StacksProject}.
After base change to a regular refinement as in Section~\ref{sec:setting} we have a flat projective morphism \inlineformula$$g:\CY\to\CX$$ with special fibre \inlineformula$$g_s:\CY_s\to\CX_s$$.
Write \inlineformula$$i_\CX:\CX_s\hookrightarrow\CX$$ for the inclusion.

The generic trivialization of \inlineformula$$M_b-M'_b$$ defines a vertical rational Cartier divisor \inlineformula$$D_b$$ on \inlineformula$$\CY$$.
We restrict \inlineformula$$\Theta_b$$ to \inlineformula$$\CY_s$$ and define, with \inlineformula$$\Phi_i$$ as in Definition~\ref{def:completion over all models},
$$\Delta_v(M,M'):=\Phi_i\left(i_{\CX,*}\,g_{s,*}\left(\sum_{b=1}^m\Theta_b\cap[D_b]\right)\right)\in\widehat Z_s^i(X_v)_{\mathrm{ad}}.$$
At infinity \inlineformula$$-\log\|s_b\|^2$$ changes by \inlineformula$$2g_b$$.
Taking wedge products of curvature forms in \inlineformula$$\Theta_b$$, we put
$$\Delta_v(M,M')=\Phi_i\left[\,2 f_*\left(\sum_{b=1}^m g_b\,\Theta_b\right)\right].$$
Here \inlineformula$$f_*$$ denotes integration over the full complex fibre, so the resulting form has bidegree \inlineformula$$(m-1-d,m-1-d)=(i-1,i-1)$$.

For two approximations \inlineformula$$M^{(\ell)},M^{(h)}$$ of the same metrics we have \inlineformula$$\max_b\|g_b\|_\infty\to0$$ as \inlineformula$$\ell,h\to\infty$$.
We need an estimate for the difference of the lifts independent of the models.

\begin{lemma}\label{lem:adelic Segre variation}
The class \inlineformula$$\Delta_v(M,M')$$ depends only on the metrics and satisfies
$$\Delta_v(M,M'')=\Delta_v(M,M')+\Delta_v(M',M'').$$
Fix a finite subset of \inlineformula$$\Pic(Y)_\QQ$$.
Write each factor of \inlineformula$$M$$ and \inlineformula$$M'$$ as a difference of two metrized rational line bundles whose classes belong to this set.
Assume that both summands have relatively nef models at finite places and smooth semipositive metrics at infinity.
For the weights \inlineformula$$\lambda_v$$ of Section~\ref{subsec:global Chow groups} we have
\begin{equation}\label{eq:adelic Segre variation}
\lambda_v\|\Delta_v(M,M')\|_{\mathrm{ad}}\le C\max_{1\le b\le m}\|g_b\|_\infty,
\end{equation}
where \inlineformula$$C$$ depends only on \inlineformula$$f,H,m$$ and the chosen finite subset.
Each supremum norm is taken on \inlineformula$$Y_v^{\mathrm{an}}$$.
\end{lemma}

\begin{proof}
Let \inlineformula$$W$$ be an integral subvariety of dimension \inlineformula$$i-1$$ in \inlineformula$$X$$ or \inlineformula$$X_\sigma$$.
We compute the pairing on \inlineformula$$Y_W=f^{-1}W$$, which has dimension \inlineformula$$d+i-1=m-1$$.
At a finite place the flatness of \inlineformula$$g$$ gives \inlineformula$$g^{-1}\overline W=\overline{Y_W}$$.
Thus for \inlineformula$$\theta=[\overline W]$$ as in \eqref{eq:cycle dimension and codimension} we have
$$g^*\theta\cap[\CY]=[\overline{Y_W}],\qquad (\delta_W)_\CX\cap g_{s,*}(\Theta_b\cap[D_b])=g_{s,*}\bigl(\Theta_b\cap[D_b|_{\overline{Y_W}}]\bigr).$$
For the second equality apply the projection formula with supports \cite[Definition~42.33.1 and Lemma~42.33.3]{StacksProject}.
Indeed, after clearing denominators we can write \inlineformula$$D_b=(D_b+a\CY_s)-a\CY_s$$ with \inlineformula$$a\gg0$$ and apply the formula to each effective divisor.

On the normalization of \inlineformula$$\overline{Y_W}$$ let \inlineformula$$\Gamma$$ be a component of the special fibre.
For a uniformizer \inlineformula$$\varpi$$ its multiplicity is \inlineformula$$e_\Gamma=\ord_\Gamma(\varpi)$$.
Let \inlineformula$$x_\Gamma$$ be the point corresponding to the valuation \inlineformula$$\ord_\Gamma/e_\Gamma$$.
By definition of the model metric,
$$|\varpi|_v=(N\mathfrak p)^{-1},\qquad \lambda_v\ord_\Gamma D_b=e_\Gamma g_b(x_\Gamma).$$
For equal metrics the same computation on a common normal model of \inlineformula$$Y$$ gives \inlineformula$$\ord_\Gamma D_b=0$$ at every vertical prime.
Since \inlineformula$$D_b$$ is vertical, the generic isomorphism extends.
For two flattenings the closure of \inlineformula$$Y_W$$ on a common refinement maps properly and birationally to either closure.
The projection formula gives equal degrees for each \inlineformula$$W$$, hence equal classes by \eqref{eq:vertical supremum norm}.

For additivity under \inlineformula$$M''\to M'\to M$$ it suffices to interchange two successive changes in different factors.
At the finite and infinite places respectively this amounts to the identities
$$c_1(\CO(D))\cap[D']=c_1(\CO(D'))\cap[D]\quad\text{in }\Ch_*(\CY_s),\qquad [u\,dd^ch]=[h\,dd^cu].$$
For vertical Cartier divisors \inlineformula$$D,D'$$ the first equality holds by commutativity of intersection with supports \cite[Theorem~2.4 and \S20.1]{Fulton1998IntersectionTheory}.
At infinity we use \inlineformula$$c_1(M_b)-c_1(M'_b)=2dd^cg_b$$ and integrate by parts for smooth functions \inlineformula$$u,h$$ modulo \inlineformula$$\operatorname{im}\partial+\operatorname{im}\bar\partial$$.
We can now group the changes in each factor and add the divisors or the logarithms of the metric ratios.

To prove \eqref{eq:adelic Segre variation} expand \inlineformula$$\Theta_b$$ as a signed sum of at most \inlineformula$$2^{m-1}$$ products of nef classes.
For such a product \inlineformula$$\Psi$$ write \inlineformula$$d_\Psi(W)$$ for its degree on \inlineformula$$Y_W$$.
At a finite place the factors of \inlineformula$$\Psi$$ remain relatively nef on the normalization.
Since the degree is constant under specialization, we have
$$\deg_{k(\mathfrak p)}(\Psi\cap[\Gamma])\ge0,\qquad \sum_\Gamma e_\Gamma\deg_{k(\mathfrak p)}(\Psi\cap[\Gamma])=d_\Psi(W).$$
Multiply \inlineformula$$\lambda_v\ord_\Gamma D_b=e_\Gamma g_b(x_\Gamma)$$ by \inlineformula$$\deg_{k(\mathfrak p)}(\Psi\cap[\Gamma])$$ and sum over \inlineformula$$\Gamma$$.
At infinity use the semipositivity of \inlineformula$$\Psi$$ on \inlineformula$$Y_W$$.
The two bounds are
$$\lambda_v\bigl|\deg_{k(\mathfrak p)}(\Psi\cap[D_b|_{\overline{Y_W}}])\bigr|\le\|g_b\|_\infty d_\Psi(W),\qquad 2\left|\int_W f_*(g_b\Psi)\right|\le2\|g_b\|_\infty d_\Psi(W).$$

By the projection formula \inlineformula$$d_\Psi(W)=\beta\cdot[W]$$, where \inlineformula$$\beta=f_*\Psi$$.
The nonnegativity of these degrees means that \inlineformula$$\beta$$ is nef of codimension \inlineformula$$m-1-d=i-1$$.
For \inlineformula$$i=1$$ we have \inlineformula$$\beta=a[X]$$ with \inlineformula$$a$$ the degree on a fibre.
For \inlineformula$$i>1$$ Lemma~\ref{lem:uniform numerical cap degree} with \inlineformula$$(p,q)=(i-1,1)$$ gives the required bound.
Thus
$$d_\Psi(W)\le C_{i-1,1,X,H}\deg_H(\beta)\deg_H(W)\quad(i>1),\qquad d_\Psi(W)=a\deg_H(W)\quad(i=1).$$
The possible numerical classes \inlineformula$$\beta$$ form a finite set since the classes on \inlineformula$$Y$$ and the embeddings range over finite sets.
Thus \inlineformula$$d_\Psi(W)\le C_0\deg_H(W)$$ with \inlineformula$$C_0$$ independent of the models.
Divide the local bounds by \inlineformula$$\deg_H(W)$$ and take the suprema in \eqref{eq:vertical supremum norm} and \eqref{eq:arch cycle integration norm}.
We obtain \eqref{eq:adelic Segre variation} with \inlineformula$$C=2^m m C_0$$ on summing over \inlineformula$$b,\Psi$$.
\end{proof}

\begin{proof}[Proof of Theorem~\ref{thm:adelic vector Chern classes}]
First we extend the bundle to a model.
Let \inlineformula$$\CX'$$ be a regular projective model of \inlineformula$$X$$ and \inlineformula$$\CL$$ an ample line bundle on \inlineformula$$\CX'$$.
For \inlineformula$$t\gg0$$ a surjection \inlineformula$$\CO_X^{\oplus N}\twoheadrightarrow E\otimes\CL_\eta^{\otimes t}$$ defines a morphism \inlineformula$$\varphi:X\to\operatorname{Gr}_K(r,N)$$.
On a regular refinement \inlineformula$$\CX_0$$ of the graph closure of \inlineformula$$\varphi$$ (Proposition~\ref{prop:global vertical completion}) put
$$(\rho,\widetilde\varphi):\CX_0\longrightarrow\CX'\times_{\CO_K}\operatorname{Gr}_{\CO_K}(r,N),\qquad \CE_0=\widetilde\varphi^*\CQ\otimes\rho^*\CL^{\otimes(-t)}.$$
Since \inlineformula$$\CQ$$ is the universal quotient, \inlineformula$$\CE_0|_X\simeq E$$.
Give \inlineformula$$\CE_0$$ smooth Hermitian metrics compatible with conjugation.

Write each tautological factor on \inlineformula$$Y$$ as a difference of two very ample line bundles.
For \inlineformula$$s_b$$ take the ratio of two general sections.
At each step choose both divisors to meet every component of the preceding intersections properly.

Let \inlineformula$$\overline{\CE}_1$$ be a second model of \inlineformula$$E$$ and fix the same rational sections \inlineformula$$s_b$$ on both models.
Write \inlineformula$$f_j:\CY_j=\BP(\CE_j)^{\times_{\CX_j} k}\to\CX_j$$ and denote the induced metrics by \inlineformula$$M^j$$.
Put
$$\CD_b^j=\div_{\CY_j}(s_b),\qquad G_b^j=-\log\|s_b\|_{M_b^j}^2,\qquad \widehat Z^j=f_{j,*}\left(\prod_{b=1}^m(\CD_b^j,G_b^j)\right)\quad(j=0,1).$$
The product is taken with supports \cite[(4.2.2.1)]{GilletSoule1990ArithmeticIntersection}.
Each \inlineformula$$f_j$$ is a smooth projective morphism between equidimensional models.

First consider \inlineformula$$v=\mathfrak p$$.
Over \inlineformula$$R_{\mathfrak p}$$ enlarge the support of each \inlineformula$$\CD_b^j$$ by the special fibre.
With these supports we can compute the finite part of the Gillet--Soul\'e product by successive Cartier intersections.
Indeed, let \inlineformula$$V\subseteq\CY_j$$ be an integral subscheme of codimension \inlineformula$$b-1$$ contained in the first \inlineformula$$b-1$$ supports.
For \inlineformula$$V$$ horizontal, proper intersection on \inlineformula$$Y$$ gives \inlineformula$$V\not\subseteq|\CD_b^j|$$.
Local equations for the positive and negative parts of \inlineformula$$\CD_b^j$$ are then nonzerodivisors on \inlineformula$$V$$.
The higher \inlineformula$$\operatorname{Tor}$$ groups vanish and Serre's formula gives \inlineformula$$\div_V(s_b|_V)$$ \cite[\S4.1.1]{GilletSoule1990ArithmeticIntersection}.
For \inlineformula$$V$$ vertical both products are \inlineformula$$c_1(\CO_{\CY_j}(\CD_b^j))\cap[V]$$ on the special fibre by \eqref{eq:Chow action grading}.
This holds also when \inlineformula$$V\subseteq|\CD_b^j|$$.

We compare the two products on the model used to compute \inlineformula$$\Delta_v(M^1,M^0)$$.
Over a common model dominating both \inlineformula$$\CX_j$$, flatten the closure of the diagonal copy of \inlineformula$$Y$$.
Passing to a regular refinement of the modified base gives \inlineformula$$\rho_j:\CX\to\CX_j$$ and proper birational maps
$$h_j:\CY\longrightarrow\CY_j\times_{\CX_j}\CX,\qquad h_{j,*}[\CY]=[\CY_j\times_{\CX_j}\CX]=\rho_j^![\CY_j].$$
The last equality holds since \inlineformula$$f_j$$ is flat.
On \inlineformula$$\CY$$ we use the same notation \inlineformula$$\CD_b^j$$ for the pullbacks.
For both values of \inlineformula$$j$$ we take \inlineformula$$\CY_s\cup\overline{|\div_Y(s_b)|}$$ as support of the \inlineformula$$b$$-th divisor.
The direct images under \inlineformula$$g$$ are then supported on
$$T=\CX_s\cup\overline{f\left(\bigcap_b|\div_Y(s_b)|\right)},\qquad \dim T_\eta\le n+d-m=n-i.$$
For \inlineformula$$i=n+1$$ the generic support is empty.
Refined pullback commutes with proper pushforward and with Cartier intersection \cite[Definitions~42.33.1 and~42.59.4, Lemma~42.33.3]{StacksProject}.
Applying the projection formula to \inlineformula$$h_j$$ we have
$$\rho_j^!f_{j,*}\left(\prod_b\CD_b^j\cap[\CY_j]\right)=g_*\left(\prod_b\CD_b^j\cap[\CY]\right)\quad\text{in }\Ch_{n+1-i}(T).$$
Proposition~\ref{prop:model cycle pullback} identifies the image of this class under \eqref{eq:cycles from supports} with \inlineformula$$\rho_j^*Z^j$$, where \inlineformula$$Z^j$$ denotes the finite part of \inlineformula$$\widehat Z^j$$.

Replace \inlineformula$$\CD_b^0$$ by \inlineformula$$\CD_b^1$$ successively for \inlineformula$$b=1,\ldots,m$$.
The sections agree on the generic fibre, so \inlineformula$$\CD_b^1-\CD_b^0=D_b$$ is vertical.
In the \inlineformula$$b$$-th difference we can intersect first with \inlineformula$$D_b$$ by commutativity with supports \cite[Theorem~2.4 and \S20.1]{Fulton1998IntersectionTheory}.
Since each support contains \inlineformula$$\CY_s$$, the other divisors act on \inlineformula$$[D_b]$$ by \inlineformula$$\Theta_b|_{\CY_s}$$.
Pushing forward by \inlineformula$$g_s$$ and applying \eqref{eq:cycles from supports} we obtain
$$\rho_1^*Z^1-\rho_0^*Z^0=i_{\CX,*}\,g_{s,*}\left(\sum_b\Theta_b\cap[D_b]\right)\quad\text{in }Z^i(\CX).$$

At infinity put \inlineformula$$G^j=G_1^j*\cdots*G_m^j$$.
In the \inlineformula$$b$$-th difference we can take \inlineformula$$G_b^j$$ as the last factor of the Green product \cite[Corollaries~2.2.9--2.2.11 and Theorem~2.2.14]{GilletSoule1990ArithmeticIntersection}.
The terms involving the current of integration over the common divisor cancel.
Thus modulo \inlineformula$$\operatorname{im}\partial+\operatorname{im}\bar\partial$$ we have
$$G_b^1-G_b^0=-\log\bigl(\|s_b\|_{M_b^1}^2/\|s_b\|_{M_b^0}^2\bigr)=2g_b,\qquad G^1-G^0\equiv2\sum_b g_b\Theta_b.$$
Fibre integration commutes with \inlineformula$$\partial,\bar\partial$$.
It commutes also with \inlineformula$$J$$ since the sign in \inlineformula$$F_\infty^*f_*=(-1)^df_*F_\infty^*$$ is cancelled by the change of degree \inlineformula$$m-i=d$$.

Applying \inlineformula$$q_\CX$$ at finite places and \inlineformula$$i_{*,\mathrm{ad}}\Phi_i$$ to \inlineformula$$[f_*(G^1-G^0)]$$ at infinity gives the first equality by Definition~\ref{def:arch total cycle pushout}.
The second expresses additivity of \inlineformula$$\Delta_v$$ (Lemma~\ref{lem:adelic Segre variation}).
$$\widehat Z_v^1-\widehat Z_v^0=i_{*,\mathrm{ad}}\Delta_v(M^1,M^0),\qquad \widehat Z_v^1+i_{*,\mathrm{ad}}\Delta_v(M^{(\ell)},M^1)=\widehat Z_v(M^{(\ell)}).$$

We may therefore fix \inlineformula$$\overline{\CE}_0$$.
Let \inlineformula$$M^{(\ell)}$$ and \inlineformula$$N^{(h)}$$ approximate the same metrics, possibly with different nef decompositions.
Enlarge \inlineformula$$S$$ so that both sequences induce the metric of \inlineformula$$\CO_{\BP(\CE_0)}(1)$$ outside \inlineformula$$S$$.
Only the places in this finite set contribute to the difference.
Let \inlineformula$$g_{b,v}$$ be the negative logarithm of the ratio of the two metrics on the \inlineformula$$b$$-th factor.
Applying \eqref{eq:adelic Segre variation} with the nef summands of both decompositions, we get
$$\|\widehat Z(M^{(\ell)})-\widehat Z(N^{(h)})\|_{\mathrm{ad}}\le C\sum_{v\in S}\max_b\|g_{b,v}\|_\infty\longrightarrow0\qquad(\ell,h\to\infty),$$
since both sequences converge uniformly to the same metric on each factor at each \inlineformula$$v\in S$$.
For \inlineformula$$N^{(h)}=M^{(h)}$$ the lifts form a Cauchy sequence in a fixed fibre at each \inlineformula$$v\in S$$.
These fibres are complete by Proposition~\ref{prop:total completed exact sequence} and \eqref{eq:arch total period norm}.
For any two approximations the same inequality shows that the limits coincide.

Replacing \inlineformula$$s_b$$ by \inlineformula$$s'_b$$ adds \inlineformula$$\widehat{\div}(s'_b/s_b)$$ to the corresponding divisor.
The correction \inlineformula$$\Delta_v$$ is unchanged.
Thus \cite[Theorems~3.6.1(ii) and 4.2.3(i)]{GilletSoule1990ArithmeticIntersection} and Definition~\ref{def:global adelic Chow} give
$$\widehat Z'(M^{(\ell)})-\widehat Z(M^{(\ell)})=\widehat Z^{0\prime}-\widehat Z^0\in\widehat R^i(X).$$
This difference is independent of \inlineformula$$\ell$$ and hence is the difference of the limits.
An isometry induces an isometry of the tautological quotients, so the classes depend only on the isometry class of the bundle.

On the generic fibre, applying the projective bundle formula to each factor of \inlineformula$$Y$$ gives
$$\widehat S_\lambda(\overline E)|_X=\prod_a s_{\lambda_a}(E),\qquad \widehat c_i(\overline E)|_X=[t^i]\left(1+\sum_{j\ge1}(-t)^js_j(E)\right)^{-1}=c_i(E).$$
\end{proof}

For \inlineformula$$0\le p\le n+1-i$$, Theorem~\ref{prop:global proper intersection} gives the action (scalar multiplication if \inlineformula$$p=0$$)
$$\widehat\Ch^p(X)_{\mathrm{int}}\longrightarrow\widehat\Ch^{p+i}(X)_{\mathrm{ad}},\qquad \alpha\longmapsto\alpha\cdot\widehat c_i(\overline E).$$

\Needspace{9\baselineskip}
Suppose now that \inlineformula$$\overline E$$ comes from a smooth Hermitian bundle \inlineformula$$\overline{\CE}$$ on a regular flat projective \inlineformula$$\CO_K$$-model \inlineformula$$\CX$$.
We compare the tautological Chern class \inlineformula$$\widehat c_i(\overline E)$$ with the arithmetic Chern class \inlineformula$$\widehat c_i(\overline{\CE})$$ of Gillet and Soul\'e~\cite{GilletSoule1990CharacteristicI} via the localization map
$$\widehat\Ch^i(\CX)_\QQ\longrightarrow\widehat\Ch^i(X)_{\mathrm{int}}$$
given by Lemma~\ref{lem:signed Chern presentation}, Proposition~\ref{lem:arch full kernel completion} and Definition~\ref{def:global adelic Chow}.
We use the same notation for a class and its image.

Let \inlineformula$$\pi:\CP=\BP_\CX(\CE)\to\CX$$ and endow \inlineformula$$\xi=\CO_\CP(1)$$ with the quotient metric.
Write \inlineformula$$a(\eta)$$ for the class of \inlineformula$$(0,(\eta_\sigma)_\sigma)$$.
Consider the relative Euler sequence
$$\overline\Sigma:\quad 0\longrightarrow\overline{\CO}_\CP\longrightarrow\pi^*\overline{\CE}^{\vee}\otimes\overline\xi\longrightarrow\overline T_{\CP/\CX}\longrightarrow0.$$
The tautological quotient has norm one as a section of the middle term.
We give \inlineformula$$T_{\CP/\CX}$$ the quotient metric.
Let \inlineformula$$\widetilde c_r(\overline\Sigma)$$ denote the top Bott--Chern class of this sequence.
At each embedding we write \inlineformula$$c_k=c_k(\overline{\CE}_\sigma)$$, \inlineformula$$c_0=1$$, and put
$$B_j=\pi_*\bigl(\widetilde c_r(\overline\Sigma)\wedge c_1(\overline\xi)^{j-1}\bigr),\qquad j\ge1.$$

\begin{proposition}\label{prop:integrability of smooth model Chern classes}\label{thm:global model Chern action}\label{prop:global Chern degree}
For \inlineformula$$1\le i\le\min(r,n+1)$$, the tautological Chern class of Definition~\ref{def:adelic vector Chern classes} satisfies
$$\widehat c_i(\overline E)-\widehat c_i(\overline{\CE})=a\left(\sum_{j=1}^i(-1)^j c_{i-j}\wedge B_j\right)\quad\text{in }\widehat\Ch^i(X)_{\mathrm{int}}.$$
For \inlineformula$$p\ge1$$ with \inlineformula$$p+i\le n+1$$, the two classes induce the same bounded operator
$$\omega\bigl(\widehat c_i(\overline E)\bigr)=\omega\bigl(\widehat c_i(\overline{\CE})\bigr):\widehat Z_s^p(X)_{\mathrm{ad}}\longrightarrow\widehat Z_s^{p+i}(X)_{\mathrm{ad}}.$$
At \inlineformula$$\mathfrak p$$ it extends intersection with \inlineformula$$c_i(\CE|_{\CX_{k(\mathfrak p)}})$$.
At \inlineformula$$\sigma$$ it extends wedge multiplication by \inlineformula$$c_i(\overline{\CE}_\sigma)$$.
Suppose \inlineformula$$p+i=n+1$$ and let \inlineformula$$z$$ be induced by a vertical arithmetic cycle \inlineformula$$y$$ on \inlineformula$$\CX$$ with smooth Green forms.
Then
$$\widehat{\deg}\bigl(\omega(\widehat c_i(\overline E))z\bigr)=\widehat{\deg}_{\mathrm{GS}}\bigl(\widehat c_i(\overline{\CE})\cdot y\bigr).$$
\end{proposition}

\begin{proof}
Choose a sufficiently high power \inlineformula$$\overline L$$ of a positively curved ample line bundle on \inlineformula$$\CP$$.
Then both \inlineformula$$\overline L$$ and \inlineformula$$\overline\xi+\overline L$$ are globally generated and positively curved.
Rescale the two metrics by the same constant so that the generating sections have sup norm at most one.
With \inlineformula$$\overline{\CE}$$ as model we may take the constant approximation \inlineformula$$\overline\xi=(\overline\xi+\overline L)-\overline L$$.
Thus \inlineformula$$\Delta_v=0$$ at every \inlineformula$$v$$.

In \inlineformula$$\widehat\Ch^*(\CX)_\QQ$$ put
$$\widehat s_j=\pi_*\bigl(\widehat c_1(\overline\xi)^{r-1+j}\bigr),\qquad \widehat s(t)=\sum_{j\ge0}\widehat s_jt^j,\qquad \widehat c(t)=\sum_{k=0}^r\widehat c_k(\overline{\CE})t^k.$$
The degree on the fibres gives \inlineformula$$\widehat s_0=1$$.
On the fibre product apply flat base change to cycles and Fubini's theorem to currents.
By the projection formula \cite[Theorem~4.4.3(7)]{GilletSoule1990ArithmeticIntersection} the definitions \eqref{eq:adelic Segre monomial} and \eqref{eq:adelic Chern all degrees} reduce to
$$\widehat S_\lambda(\overline E)=\prod_a\widehat s_{\lambda_a},\qquad \widehat c_i(\overline E)=[t^i]\,\widehat s(-t)^{-1}.$$

Since the subbundle in \inlineformula$$\overline\Sigma$$ is metrically trivial, the arithmetic Whitney formula \cite[(8.1)]{Mourougane2004} gives
$$\widehat c_r(\pi^*\overline{\CE}^{\vee}\otimes\overline\xi)=-a\bigl(\widetilde c_r(\overline\Sigma)\bigr).$$
By the twisting formula~\cite[(8.2)]{Mourougane2004}, the left hand side is
$$\sum_{k=0}^r(-1)^k\pi^*\widehat c_k(\overline{\CE})\,\widehat c_1(\overline\xi)^{r-k}.$$
Multiply by \inlineformula$$\widehat c_1(\overline\xi)^{j-1}$$ and apply \inlineformula$$\pi_*$$.
Since \inlineformula$$\pi_*\widehat c_1(\overline\xi)^a=0$$ for \inlineformula$$0\le a<r-1$$, the projection formula gives
$$\sum_{k=0}^{\min(j,r)}(-1)^k\widehat c_k(\overline{\CE})\,\widehat s_{j-k}=-a(B_j)\qquad(j\ge1).$$
Put \inlineformula$$B(t)=\sum_{j\ge1}B_jt^j$$ and \inlineformula$$c(t)=\sum_{k=0}^r c_k t^k$$.
The recurrence gives the first identity below and Mourougane's formula for Segre forms~\cite[Proposition~6]{Mourougane2004} gives the second.
$$\widehat c(-t)\widehat s(t)=1-a(B(t)),\qquad c(-t)\sum_{j\ge0}t^j\pi_*c_1(\overline\xi)^{r-1+j}=1.$$
Comparing the curvature of the first equality with the second gives \inlineformula$$dd^cB_j=0$$ for all \inlineformula$$j$$.
In particular \inlineformula$$a(B(t))^2=0$$ by \eqref{eq:arch inserted form products}.
We can therefore invert the first equality to obtain
$$\widehat s(-t)^{-1}=\widehat c(t)\bigl(1+a(B(-t))\bigr)=\widehat c(t)+a\bigl(c(t)B(-t)\bigr).$$
The coefficient of \inlineformula$$t^i$$ is the asserted formula.

We now compute the action of the correction terms.
Since \inlineformula$$c_{i-j}$$ is closed, the form \inlineformula$$\eta_\sigma=c_{i-j}\wedge B_j$$ satisfies \inlineformula$$dd^c\eta_\sigma=c_{i-j}\wedge dd^c B_j=0$$.
For a smooth real \inlineformula$$(p-1,p-1)$$ form \inlineformula$$u$$, Definition~\ref{def:arch vertical star product} gives
$$\omega(i_{*,\mathrm{ad}}\Phi_i[\eta_\sigma])\,\Phi_p[u]=\Phi_{p+i}[dd^c\eta_\sigma\wedge u]=0.$$
Since \inlineformula$$\Im\Phi_p$$ is dense, the operator vanishes on the completion and hence on its signed invariants.
At finite places \inlineformula$$a(\eta)$$ vanishes.
Thus \inlineformula$$\omega(a(\eta))=0$$ by Proposition~\ref{thm:global integrable vertical pairing}.
For \inlineformula$$p+i=n+1$$ apply Lemma~\ref{lem:global product common model} and \eqref{eq:global arithmetic degree}.
\end{proof}

Put \inlineformula$$\kappa_r=\sum_{k=1}^{r-1}\sum_{\ell=1}^k1/\ell$$.
By Mourougane's formula \cite[Theorem~3 and (8.3)]{Mourougane2004} we have \inlineformula$$B_1=-\kappa_r$$.
Moreover \inlineformula$$B_2$$ is linear in the curvature and invariant under unitary changes of frame, hence a multiple of \inlineformula$$c_1$$.
For \inlineformula$$r\ge2$$ and \inlineformula$$n\ge1$$ we can determine the multiple by taking \inlineformula$$\overline{\CE}_\sigma=\overline M^{\oplus r}$$ with \inlineformula$$\overline M$$ positive.
On \inlineformula$$X_\sigma\times\BP^{r-1}$$ the Euler sequence is pulled back from the second factor and \inlineformula$$\overline\xi=\pi^*\overline M\otimes\overline{\CO}(1)$$.
Since \inlineformula$$\widetilde c_r(\overline\Sigma)$$ already has top degree on the fibre, \inlineformula$$B_2=B_1c_1(\overline M)=-\kappa_r c_1/r$$.
The corrections in degrees one and two are therefore
$$a(-B_1)=a(\kappa_r),\qquad a(B_2-c_1B_1)=a\left(\frac{r-1}{r}\kappa_r c_1\right).$$

\Needspace{7\baselineskip}
\begin{corollary}\label{cor:Zhang intersection number}
Let \inlineformula$$K=\QQ$$ and let \inlineformula$$\overline L_0,\ldots,\overline L_n$$ be integrable adelic line bundles on \inlineformula$$X$$.
Then \inlineformula$$\widehat c_1(\overline L_j)\in\widehat\Ch^1(X)_{\mathrm{int}}$$ for each \inlineformula$$j$$.
The intersection number defined by Zhang~\cite{ZhangSmallPoints} is
$$\widehat{\deg}\bigl(\widehat c_1(\overline L_0)\cdots\widehat c_1(\overline L_n)\bigr).$$
\end{corollary}

\begin{proof}
In rank one \inlineformula$$P=X$$ and \inlineformula$$\overline\xi=\overline L$$.
The pushforward in \eqref{eq:adelic Segre monomial} is the identity, and Definition~\ref{def:adelic vector Chern classes} recovers the arithmetic divisor class.
By multilinearity we may clear denominators and assume each \inlineformula$$\overline L_j$$ is semipositive \cite[(1.5)]{ZhangSmallPoints}.

Choose rational sections \inlineformula$$s_j$$ with divisors in proper position.
Take relatively semipositive approximations \inlineformula$$\overline{\CL}_{j,m}$$ as in Definition~\ref{def:global adelic vector bundle}, fixed outside a common finite set \inlineformula$$S\ni\infty$$.
Write
$$\CL_{j,m}|_X\simeq L_j^{\otimes e_{j,m}},\qquad \widehat D_{j,m}:=e_{j,m}^{-1}\widehat{\div}_{\overline{\CL}_{j,m}}(s_j^{\otimes e_{j,m}}),\qquad e_{j,m}\ge1.$$
At a finite place pull back the relatively nef divisor to a regular model.
For an ample divisor \inlineformula$$A$$ and rational \inlineformula$$\varepsilon>0$$, the sum with \inlineformula$$\varepsilon A$$ is ample and has a globally generated multiple.
At infinity add \inlineformula$$\varepsilon$$ times a smooth pair of curvature \inlineformula$$\kappa$$.
The resulting metric is a limit of quotient metrics by the proof of Proposition~\ref{lem:arch full kernel completion}.
Letting \inlineformula$$\varepsilon\to0$$ in the local adelic norms shows that \inlineformula$$\widehat D_{j,m}$$ is nef.
By \eqref{eq:adelic Segre variation} the sequence \inlineformula$$\widehat D_{j,m}$$ converges in the adelic norm to a nef representative \inlineformula$$\widehat D_j$$ of \inlineformula$$\widehat c_1(\overline L_j)$$.

For each section the lifts have generic divisor \inlineformula$$\div(s_j)$$ and coincide off \inlineformula$$S$$.
Their differences are therefore vertical and supported on this finite set.
At each \inlineformula$$v\in S$$ nefness gives \inlineformula$$\|\widehat D_{j,m,v}\|_{\mathrm{int}}=\|\widehat D_{j,m,v}\|_{\mathrm{ad}}$$, and convergence bounds the latter norm.
Since \inlineformula$$S$$ is finite, Propositions~\ref{prop:arch sharp scalar pairing} and~\ref{thm:continuous vertical adelic module} give a common bound in vertical degrees \inlineformula$$1,\ldots,n$$,
$$\max_{v\in S,\,0\le j\le n}\bigl\{\|\omega(\widehat D_{j,m,v})\|_{\mathrm{op}},\|\omega(\widehat D_{j,v})\|_{\mathrm{op}}\bigr\}\le B\qquad(m\ge1).$$
Replacing \inlineformula$$\widehat D_{j,m_j}$$ by \inlineformula$$\widehat D_j$$ in turn gives the successive differences
$$\left(\prod_{k<j}\widehat D_k\right)(\widehat D_{j,m_j}-\widehat D_j)\left(\prod_{k>j}\widehat D_{k,m_k}\right).$$
By Proposition~\ref{thm:global integrable vertical pairing}, the adelic norm of the \inlineformula$$j$$th difference is at most \inlineformula$$B^n\|\widehat D_{j,m_j}-\widehat D_j\|_{\mathrm{ad}}$$.

By the projection formula we may compute the degree on a regular refinement of Zhang's diagonal closure (Proposition~\ref{prop:global vertical completion}).
In \eqref{eq:global arithmetic degree} the weight at \inlineformula$$p$$ is \inlineformula$$\log p$$.
At infinity the normalization gives \inlineformula$$-\tfrac12\log\|s_j\|^2=-\log\|s_j\|$$.
Summing over \inlineformula$$j$$ and applying Lemma~\ref{lem:global product common model} and the bound following \eqref{eq:global arithmetic degree} we get
$$\left|\frac{\widehat{\deg}_{\mathrm{GS}}\bigl(\prod_{j=0}^n\widehat c_1(\overline{\CL}_{j,m_j})\bigr)}{\prod_{j=0}^n e_{j,m_j}}-\widehat{\deg}\Bigl(\prod_{j=0}^n\widehat D_j\Bigr)\right|\le\deg_H(X)B^n\sum_{j=0}^n\|\widehat D_{j,m_j}-\widehat D_j\|_{\mathrm{ad}}\longrightarrow0.$$
The fraction tends to Zhang's intersection number as \inlineformula$$\min_j m_j\to\infty$$ by \cite[Theorem~(1.4)]{ZhangSmallPoints}.
\end{proof}

\endgroup


\begin{thebibliography}{99}
\setlength{\itemsep}{4pt}
\setlength{\parsep}{0pt}

\bibitem{BlochGilletSoule1995}
S.~Bloch, H.~Gillet, and C.~Soul\'e, \href{https://doi.org/10.1090/jag/1325788}{\emph{Non-Archimedean Arakelov theory}}, J. Algebraic Geom. \textbf{4} (1995), no.~3, 427--485.

\bibitem{deJong1996Alterations}
A.~J.~de Jong, \href{https://doi.org/10.1007/BF02698644}{\emph{Smoothness, semi-stability and alterations}}, Publ. Math. Inst. Hautes \'Etudes Sci. \textbf{83} (1996), 51--93.

\bibitem{FulgerLehmann2017PositiveCones}
M.~Fulger and B.~Lehmann, \href{https://doi.org/10.14231/AG-2017-001}{\emph{Positive cones of dual cycle classes}}, Algebr. Geom. \textbf{4} (2017), no.~1, 1--28.

\bibitem{Fulton1998IntersectionTheory}
W.~Fulton, \href{https://doi.org/10.1007/978-1-4612-1700-8}{\emph{Intersection Theory}}, 2nd ed., Ergeb. Math. Grenzgeb. (3), vol.~2, Springer-Verlag, Berlin,~1998.

\bibitem{GaoAdelicVectorBundles}
J.~Gao, \emph{Characteristic classes of adelic vector bundles and applications}, \href{https://arxiv.org/abs/2609.12138}{arXiv:2609.12138}~(2026).

\bibitem{GilletSoule1990ArithmeticIntersection}
H.~Gillet and C.~Soul\'e, \href{https://doi.org/10.1007/BF02699132}{\emph{Arithmetic intersection theory}}, Publ. Math. Inst. Hautes \'Etudes Sci. \textbf{72} (1990), 93--174.

\bibitem{GilletSoule1990CharacteristicI}
H.~Gillet and C.~Soul\'e, \href{https://doi.org/10.2307/1971512}{\emph{Characteristic classes for algebraic vector bundles with Hermitian metric. I}}, Ann. of Math. (2) \textbf{131} (1990), no.~1, 163--203.

\bibitem{GilletSoule2000DirectImages}
H.~Gillet and C.~Soul\'e, \href{https://doi.org/10.5802/aif.1758}{\emph{Direct images in non-archimedean Arakelov theory}}, Ann. Inst. Fourier (Grenoble) \textbf{50} (2000), no.~2, 363--399.

\bibitem{Griffiths1978Crofton}
P.~A.~Griffiths, \href{https://doi.org/10.1215/S0012-7094-78-04522-2}{\emph{Complex differential and integral geometry and curvature integrals associated to singularities of complex analytic varieties}}, Duke Math. J. \textbf{45} (1978), no.~3, 427--512.

\bibitem{Gubler2002Moving}
W.~Gubler, \href{https://doi.org/10.1515/crll.2002.059}{\emph{Moving lemma for \inlineformula$$K_1$$-chains}}, J. Reine Angew. Math. \textbf{548} (2002), 1--19.

\bibitem{Mourougane2004}
C.~Mourougane, \href{https://doi.org/10.1215/S0012-7094-04-12425-X}{\emph{Computations of Bott--Chern classes on \inlineformula$$\BP(E)$$}}, Duke Math. J. \textbf{124} (2004), no.~2, 389\textendash 420. Numbering as in \href{https://arxiv.org/abs/math/0305236}{arXiv:math/0305236}.

\bibitem{Soule1992Lectures}
C.~Soul\'e, with D.~Abramovich, J.-F.~Burnol, and J.~Kramer, \href{https://doi.org/10.1017/CBO9780511623950}{\emph{Lectures on Arakelov Geometry}}, Cambridge Stud. Adv. Math., vol.~33, Cambridge University Press, Cambridge, 1992.

\bibitem{StacksProject}
The Stacks Project Authors, \emph{The Stacks Project}, 2026, \url{https://stacks.math.columbia.edu/}.

\bibitem{Tian1990PolarizedMetrics}
G.~Tian, \href{https://doi.org/10.4310/jdg/1214445039}{\emph{On a set of polarized K\"ahler metrics on algebraic manifolds}}, J. Differential Geom. \textbf{32} (1990), no.~1, 99--130.

\bibitem{Zelditch1998Szego}
S.~Zelditch, \href{https://doi.org/10.1155/S107379289800021X}{\emph{Szeg\"o kernels and a theorem of Tian}}, Int. Math. Res. Not. \textbf{1998}, no.~6, 317--331.

\bibitem{ZhangSmallPoints}
S.~Zhang, \href{https://doi.org/10.1090/jag/1311351}{\emph{Small points and adelic metrics}}, J. Algebraic Geom. \textbf{4} (1995), no.~2, 281--300.

\end{thebibliography}
\end{document}